\documentclass[11pt]{article}

\usepackage{libertinus}
\usepackage[T1]{fontenc}
\usepackage[utf8]{inputenc}
\usepackage{microtype}
\usepackage{amsmath}
\usepackage{amssymb}
\usepackage{amsthm}
\usepackage{mathtools}
\usepackage{dsfont}
\usepackage{bm}
\usepackage{physics}
\usepackage{enumitem}
\usepackage{caption}
\usepackage{subcaption}
\usepackage[normalem]{ulem}
\usepackage{graphicx}
\usepackage[dvipsnames]{xcolor}
\usepackage{hyperref}
\hypersetup{
  colorlinks,
  linkcolor={red!50!black},
  citecolor={blue!50!black},
  urlcolor={blue!80!black}
}
\usepackage[textsize=footnotesize]{todonotes}
\usepackage{cancel}
\usepackage[margin=4cm]{geometry}

 \theoremstyle{plain}
 \newtheorem{definition}{Definition}[section]
 \newtheorem{lemma}[definition]{Lemma}
 \newtheorem{prop}[definition]{Proposition}
 \newtheorem{theorem}[definition]{Theorem} 
 \newtheorem{conjecture}[definition]{Conjecture}
 \newtheorem{corol}[definition]{Corollary}

\theoremstyle{definition}
\newtheorem{assumptions}{Assumptions}

 \theoremstyle{remark}
 
 \newtheorem{ex}[definition]{Example}
 \newtheorem{remark}[definition]{Remark}

\usepackage{tikz}
\usetikzlibrary{calc, shapes, positioning, quotes, fit}
\usetikzlibrary{decorations.markings}

\newcommand{\ind}{\mathds{1}}
\newcommand{\N}{\mathbf{N}}
\newcommand{\Z}{\mathbf{Z}}
\newcommand{\Q}{\mathbf{Q}}
\newcommand{\E}{\mathbb{E}}
\newcommand{\Real}{\mathbb{R}}
\newcommand{\R}{\mathbb{R}}

\renewcommand{\P}{\mathbb{P}}

\newcommand{\Unit}{\mathbb{U}}
\newcommand{\ee}{\mathrm{e}}
\newcommand{\Sym}{\mathfrak{S}}
\newcommand{\Part}{\mathcal{P}}

\newcommand{\Weingarten}{{\rm Wg}}
\newcommand{\Moeb}{{\rm Moeb}}
\newcommand{\map}{\mathfrak{m}}

\newcommand{\Hermitian}{\mathcal{H}}
\newcommand{\SymmetricM}{\mathcal{S}}

\newcommand{\hurwitz}{\overrightarrow{h}}
\newcommand{\Graph}{\mathcal{G}}
\newcommand{\CombC}{\mathrm{LG}}

\newcommand{\LTrees}{\mathcal{LT}}

\newcommand{\Trees}{\mathrm{T}}

\newcommand{\Aut}{\mathrm{Aut}}

\newcommand{\Maps}{\mathfrak{M}}
\newcommand{\fcum}{\mathsf{k}}
\newcommand{\tree}{\mathfrak{t}}
\newcommand{\Black}{\mathcal{B}}
\newcommand{\White}{\mathcal{W}}
\newcommand{\Edge}{\mathcal{E}}
\newcommand{\PartMap}{\mathcal{PM}}
\newcommand{\Pm}{\mathcal{M}_1} 
\newcommand{\trans}{\mathsf{T}}
\newcommand{\edG}{\mathfrak{G}^e}
\newcommand{\Lap}{\mathcal{L}}
\newcommand{\VPot}{\mathcal{V}}
\newcommand{\DPot}{\mathcal{D}}
\newcommand{\intG}{\mathsf{G}}
\newcommand{\intW}{\mathsf{W}}
\newcommand{\intX}{\mathsf{X}}
\newcommand{\intY}{\mathsf{Y}}
\newcommand{\intU}{\mathsf{U}}
\newcommand{\intV}{\mathsf{V}}

\DeclareMathOperator{\Cyc}{Cycles}
\DeclareMathOperator{\Ker}{ker}
\DeclareMathOperator{\Cat}{Cat}

\DeclareMathOperator{\Supp}{Supp}

\newcommand{\mf}{\mathfrak}

\newcommand{\e}{\varepsilon}

\newcommand{\doffd}{\nu_{12}}
\newcommand{\dond}{\nu_{11}}

\usepackage{listofitems}
\newcommand\cycle[2][\,]{%
  \readlist\thecycle{#2}%
  (\foreachitem\i\in\thecycle{\ifnum\icnt=1\else#1\fi\i})%
}
\newcommand\opencycle[2][\,]{%
  \readlist\thecycle{#2}%
  (\foreachitem\i\in\thecycle{\ifnum\icnt=1\else#1\fi\i}%
}
\newcommand\closecycle[2][\,]{%
  \readlist\thecycle{#2}%
  \foreachitem\i\in\thecycle{\ifnum\icnt=1\else#1\fi\i})%
}

\newcommand{\pert}{s}

\title{Formal large deviation principle for sub-Gaussian Wigner matrices}
\author{
Thomas Buc--d'Alché\footnote{\texttt{thomas.bucdalche (at) math.unistra.fr}. ~ IRMA, Université de Strasbourg}
\and 
Ella Hiesmayr\footnote{\texttt{ella.hiesmayr (at) upf.edu}. ~  Universitat Pompeu Fabra}
}
\begin{document}

\maketitle

\begin{abstract}
  We formulate a conjecture on the existence of a large deviation
  principle for the empirical eigenvalue distribution of the
  combination of a Wigner matrix and a GUE matrix. We give a formal
  expression of the prospective rate function. Its coefficients are
  described in terms of the Laplace transform of the entries of the
  Wigner part, families of combinatorial objects such as non-separable
  planar maps, and the free cumulants of the deviation measure.
\end{abstract}

\section{Introduction}

\subsection{Background}

The motivation of this paper is to understand the sensitivity of the spectral properties of a random matrix to the distribution of its entries.
The specific random matrices we will be interested in are Wigner matrices, whose entries are identically distributed, independent and centered. 
While several aspects of the spectrum can be studied, in this paper we will focus on the empirical distribution of the eigenvalues. It is defined as follows: given a $N \times N$ Hermitian matrix $W$ with eigenvalues $(\lambda_i)_{i = 1, \ldots, N}$,  its empirical distribution of eigenvalues is 
    \begin{equation*}
        \hat{\mu}_W := \frac{1}{N} \sum_{i=1}^N \delta_{\lambda_i}.
    \end{equation*}

The first piece of the answer is given by Wigner's theorem \cite{Wigner1958}, which states that as long as the second moment of all entries of a Wigner matrix $W$ is finite, and the off-diagonal entries have unit variance, $\hat{\mu}_{W}$ converges to the semi-circle distribution, denoted by $\sigma_{\mathrm{sc}}$ (see \cite[Thm 2.1.21]{AndersonGZ2009} for a modern statement).
Wigner initially proved this result for matrices with Rademacher entries \cite{Wigner1955}, and shortly afterwards generalized it to all distributions satisfying some moment conditions \cite{Wigner1958} (see also \cite{pastur_spectrum_1972}). 
This universality result, which establishes that the precise distribution of the matrix entries does not affect a specific spectral property in the limit, can be seen as a matrix equivalent of the law of large numbers for sequences of random variables: If all $X_i$ are independent, identically distributed, and centered $m_X \coloneq \frac{1}{N} \sum_{i=1}^N X_i$ converges to 0.

Both of these results establish that the quantity of interest --- the empirical average $m_X$ in one case and the empirical distribution $\hat{\mu}_W$ in the other --- converges to a universal limit --- 0 in one case and $\sigma_{\mathrm{sc}}$ in the other --- which does not depend on the precise distribution of the entries. On the other hand both of these results are not informative with regards to the speed of this convergence, or in other words, how likely it is that the average is far away from its typical limit for some given $N$.

These are questions typically answered by large deviation theory. 
With regards to sequences of random variables, Cramér's theorem establishes, for distributions whose moment generating function is finite, that the probability that $m_X$ is larger than $\delta$ is approximately equal to $e^{-I(\delta) N}$, where $I$ is a function that depends on the moment generating function, and thus on the precise distribution, of the $X_i$. Heuristically, the reason for the appearance of this quantity is that the ``easiest'' way the sum can be atypically large is if all $X_i$ behave as if coming from a different, tilted version of the original distribution with mean $\delta$ (see \cite{denHollander00} for classical large deviation theory).

For the empirical distribution of random matrices, a large deviation event corresponds to $\hat{\mu}_W$ being close to a probability measure $\nu$ that is different from $\sigma_{sc}$ when $N$ is large. 
The first large deviation result for the empirical distribution was established for the Gaussian ensembles: Wigner matrices with real or complex Gaussian entries \cite{BenArousG1997}. The main advantage of these types of matrices is that the density of the eigenvalues is explicit. The arithmetical reason behind this is that the product of the Gaussian densities of the matrix entries can be written as the exponential of the trace, which is a function of the eigenvalues.
The deeper reason behind this fact is that the Gaussian ensembles are the only Wigner matrices that are rotationally invariant, and whose eigenvector matrix is thus Haar distributed on the space of orthogonal or unitary matrices.

The main obstacle to understanding the large deviations of other Wigner matrices is thus that we generally do not have an explicit expression for the density of their eigenvalues. 
The strategies applied so far to tackle this question for other types of Wigner matrices used specific features of the laws of the entries. 
For heavy-tailed matrices, Bordenave and Caputo \cite{BordenaveC2014} showed that the large deviations of the empirical distribution derive from a few atypically large entries, and derived the speed and the rate function, which are different from the Gaussian case. This result shows that while the typical limiting distribution of matrices with heavy tails is still the semicircle distribution, universality does not hold with regards to atypical events. 

Note that on the other hand, with even heavier tails, we leave the model of Wigner matrices, and universality does not even hold for the typical regime \cite{ben_arous_spectrum_2008}. 
Still out of the Wigner regime, in the case of sparse matrices, Augeri \cite{augeri_large_2025} proved a large deviation principles for the empirical eigenvalue distribution of matrices whose entries are of the form $B_{ij}W_{ij}$ where $B_{ij}$ are independent (up to the symmetry) Bernoulli variables with parameter $p = o(1)$. 
In another direction, Narayanan and Sheffield \cite{NarayananS24} studied the spectrum of the sum of two unitarily invariant random matrices, and find an explicit expression for the rate function of its large deviation principle. 

Our goal in this paper is somewhat different, as we want to understand matrices that resemble the Gaussian ones in some way. This is particularly interesting from the perspective of stability and robustness. As we know from \cite{BordenaveC2014} that the tails play an important role, we will restrict our attention to matrices with tails that are lighter than Gaussian tails, i.e.\ subgaussian distributions.

Rather than consider the full spectrum of a Wigner matrix, one may study the largest eigenvalue. In the Gaussian case its law and large deviation properties were studied in  \cite{BenArousDG01}. In the heavy tail case, Augeri \cite{Augeri16} proved a large deviation principle and showed how the speed and rate function differ from the Gaussian case depending on how heavy the tails of the entries are. Large deviations of the largest eigenvalue could recently also be tackled for matrices with sub-Gaussian entries. Guionnet and Husson \cite{guionnet_large_2020} showed that under a \emph{tight} sub-Gaussian assumption, the largest eigenvalue has the same large deviation behavior as a matrix from the Gaussian Orthogonal Ensemble (GOE), i.e.\ Wigner matrices with Gaussian entries. One of the main tool is this case is the use of a spherical integral  --- an integral over the $N$-sphere which corresponds to the possible values for the eigenvector associated to the leading eigenvalue. Such an approach already appeared in \cite{guionnet_fourier_2005}. 
Augeri, Guionnet, and Husson \cite{augeri_large_2021}, relaxed the tight sub-Gaussian assumption and showed a large deviation principle with a rate function that may differ from the one of matrices from the GOE.
Cook, Guionnet, and Husson \cite{cook_full_2026} extend this result: in particular they show that the tight sub-Gaussian assumption characterizes the cases in which the rate function is the one of the GOE.

Leaving the Wigner regime, large deviation principles have been
obtained in the case of the largest eigenvalue for a random matrix
with a variance profile by Husson \cite{husson_large_2022} and
Ducatez, Guionnet, and Husson \cite{ducatez_large_2024}. In the sparse regime, Basak and
Augeri \cite{augeri_large_2026} obtained the same kind of result with a different rate
function.

The aforementioned Rademacher distribution is a prime example of a simple sub-Gaussian distribution which may serve as a test for find large deviation principles for Wigner matrices. In fact, simple calculations show that large deviations cannot behave in the same way for Rademacher matrices as for Gaussian matrices. Indeed, with probability $2^{-\frac{(N+1)N}{2}} \approx e^{-N^2 \frac{\ln 2}{2}}$ the Wigner matrix with Rademacher entries $W$ is equal to 
$$
\begin{pmatrix}
\sqrt{2} & 1 & \dots & 1 & 1\\
1 & \sqrt{2} & & & 1\\
&\ddots & \ddots & \ddots &  \\
1 & & & \sqrt{2} & 1\\
1 & 1 & \dots & 1 & \sqrt{2}
\end{pmatrix}.
$$
This matrix has empirical eigenvalue distribution $\frac{N-1}{N}\delta_{\sqrt{2}-1} + \frac{1}{N} \delta_{N+\sqrt{2}-1}.$ After normalizing the matrix by $\frac{1}{\sqrt{N}}$, the empirical distribution will thus converge to $\delta_0$ as $N \to \infty$. The prospective rate function for a large deviation principle with speed $N^2$ for $\hat{\mu}_W$ should thus be
finite on $\delta_0$.  On the other hand, the rate function of the large deviation principle for a GOE matrix of Ben Arous and Guionnet \cite{BenArousG1997} is infinite for measures with atoms. This shows that we cannot expect the rate function for the empirical distribution of Wigner matrices to be a simple deformation of the rate function for the GOE matrices.

Finding a large deviation principle for general sub-Gaussian Wigner matrices is a difficult problem. To approach it, we propose a method inspired by the perturbation techniques found in physics: the Gaussian case being completely understood, we may try to see a Wigner matrix as a perturbation of the Gaussian case. A natural expectation is that in this case the rate function is a perturbation of the Gaussian rate function. Because of our earlier remark about Rademacher matrices, we cannot hope to obtain a result about general Wigner matrices this way. However, we may endeavor to find a large deviation principle for the empirical measure of a Wigner matrix of the form
\begin{equation}\label{eq:pert-Gau-intro}
    X_N = \sqrt{1 - s^2} G_N + s W_N,
\end{equation}
where $G_N$ is a matrix from the GOE or GUE (the complex Hermitian analogue of GOE), $W_N$ is a sub-Gaussian Wigner matrix, and $s$ is a small parameter. If $s$ is small enough, we may hope to find a large deviation principle for $X_N$ with a rate function which is a perturbation of the one in the Gaussian case. We do not manage to give this large deviation principle, but give a formal description of what the rate function should be. This involves extensive combinatorial computations. To make them as simple as possible, we take $G_N$ to be a GUE matrix and $W_N$ to be a real Wigner matrix. The reason for this is that the unitary group is simpler than the orthogonal group. 

We hence provide a first step in proving a large deviation principle for general Wigner matrices. We expect that our formal result, Theorem \ref{thm:formal-exp}, can be upgraded to a real large deviation principle for matrices of the form \eqref{eq:pert-Gau-intro}, and we explain what remains to be proved to do so.

\subsection{History of this model}
The broader motivation for our question is to understand limits to universality in random matrix theory. The reason why the Gaussian ensembles are more accessible, is their invariance with respect to conjugation by unitary matrices. This is why eigenvalues and eigenvectors are independent for the GUE, and consequently eigenvectors cannot play a role for large deviations of eigenvalues.
While the convergence to the semi-circular distribution was from the start shown to hold for a wide range of distributions \cite{Wigner1958}, it was much harder to exit the Gaussian world with regards to other properties. 
So, before moving on to stating our main results, let us give a short sketch of the history of universality results in random matrix theory.

After proving results about specific models, an important question, especially with view to applications, is how sensitive these results are to perturbations. Because of this,  the study of perturbation of an integrable model, such as the GOE or GUE, by a deterministic or random matrix has been well-studied. Let us discuss first the case of deterministic perturbing matrices.
For finite rank perturbations, P{\' e}ch{\' e} \cite{peche_largest_2006} showed  that these are only visible when the perturbation matrix has eigenvalues that are larger than the edge of the support of the semi-circle distribution (see also \cite{maida_large_2007,benaych-georges_large_2012}, and the review \cite{Maida14}, for the large deviations of such matrices). This followed the work of Baik, Ben Arous and P{\' e}ch{\' e} \cite{baik_phase_2005} on random covariance matrices.
For full rank perturbations, the limiting eigenvalue distribution is a free convolution, and Capitaine and P{\' e}ch{\' e} \cite{CapitaineP14} study several of its edge statistics and relate them to those of the GUE.
In their study of the HCIZ integral, Guionnet and Zeitouni \cite{guionnet_large_2002} gave a large deviation principle for the trajectory of empirical eigenvalue distributions of a Dyson Brownian motion started at a deterministic matrix. In particular, this gives the large deviations of the empirical eigenvalue distribution of a GUE matrix perturbed by a deterministic matrix.
When considering random perturbations, these results cannot directly tell us what happens. 

With regards to bulk local statistics of Wigner matrices with non-Gaussian entries, it was conjectured early on that they should become independent of the law of the entries in the large $N$ limit, as long as the entries cannot be too large \cite{Mehta91}. This was subsequently proven for less and less restrictive interpretations of what ``not too large means'', with the assumption of finite $2+\e$-th moments shown to be enough by Aggarwal \cite{aggarwal_bulk_2019}. There are many more statistics where universality has shown to hold, see for instance \cite{Erdos11, Schlein15}, for surveys of such results. 

The first step towards universality, as described by Deift in his account of the history of the problem of universality in random matrix theory \cite{Deift17}, was achieved by Johansson for matrices of the form $W + aV$, where $W$ is a Wigner matrix with some moment conditions, $a$ a constant, and $V$ a matrix from the GUE \cite{Johansson01}. Similarly to our approach, this Gaussian perturbation allows Johansson to introduce a Haar distributed unitary matrix in the expression of the density of the eigenvalues. In his case, the quantities that appear are 
HCIZ integrals. This initial result can also be seen as an inspiration for the use of Dyson Brownian motion to prove universality results for broader classes of matrices \cite{Deift17}. In this case, one essentially needs to argue that the Gaussian perturbation does not change the local statistics if it is sufficiently small. There are several methods for this ``removal of the Gaussian component'', which are for instance summarized in the survey paper on universality for Wigner matrices by Erd\H{o}s \cite{Erdos11} (see also the book \cite{ErdosYau17}).

This model, which was later coined \emph{Gaussian divisible ensemble}, also exhibits a non-universal behavior: the smallest singular value was shown to be dependent on the fourth moment of the distribution of the matrix $W$ by Edelman, Guionnet and Péché \cite{EdelmanGP16}. This fits the expectation that edge statistics should be more sensitive to the precise entry distribution than bulk statistics.

The empirical eigenvalue distribution, which is our quantity of interest, is a global statistics, and while it is known to not depend on the precise entry distribution typically, it is less clear if and how it should depend on the precise distribution of the entries in the large deviation regime. 
Considering matrices with a Gaussian part has the advantage that we can introduce a Haar distributed unitary matrix in the density, and thus seems like a good starting point.
A crucial difference between the Gaussian divisible ensemble and the matrices we consider is that we view the non-Gaussian part to be the small perturbation, rather than the other way round. We believe that our conjecture for the rate function could nonetheless potentially be an ingredient towards studying more general matrix models for questions where we want to take the Gaussian part to be very small.

\subsection{Wigner matrices and the definition of our model}

Before defining our model of perturbed Wigner matrices, let us give a precise definition of what a Wigner matrix is. The matrices we will consider are thus Hermitian matrices of dimension $N\times N$, a set we denote by $\Hermitian(N)$.
\begin{definition}[Wigner matrix]\label{def:wigner-matrix}
    A matrix $W_N = (w_{ij}/\sqrt{N})_{1 \leq i,j \leq N}$ is said to be a (real or complex) \emph{Wigner matrix} if
    \begin{itemize}
        \item $W_N$ is symmetric in the real case and Hermitian in the complex case,
        \item the families $(w_{ij})_{i < j}$ and $(w_{ii})_{i}$ are i.i.d with law $\doffd$ and $\dond$ respectively,
        \item the laws are centered ($\doffd(x) = \dond(x) = 0$), $\doffd$ has variance 1, and $\dond$ has variance 2 in the real case and $1$ in the complex case.
    \end{itemize}
\end{definition} 
A matrix is said to be from the \emph{Gaussian Unitary Ensemble} (GUE) if it is a complex Wigner matrix with $\doffd$ the standard complex Gaussian distribution and $\dond$ the standard real Gaussian distribution.

We consider a Wigner matrix of the form
\begin{equation}\label{eq:def-perturbed-G}
    X_N = \sqrt{1-s^2} G_N + s W_N, 
\end{equation}
where $s \in (0, 1)$, $G_N$ is a GUE matrix, and $W_N = (w_{ij}/\sqrt{N})$ is a Wigner matrix whose entries satisfy Assumptions \ref{ass:subG} below. We call such matrices \emph{perturbed Gaussian matrices}.

\begin{assumptions}\label{ass:subG}
    \begin{itemize}
        \item The distribution $\doffd$ of $w_{12}$ are sub-Gaussian, i.e.\ its log-Laplace transform $\Lap_{12}$ satisfies for all $t \in \Real$
        \begin{equation*}
            \Lap_{12}(t)\coloneq \ln\doffd\Bigl(\exp(tw_{12})\Bigr) \leq \frac{t^2}{2}.
        \end{equation*}
        \item The distribution $\dond$ of  $w_{11}$ is strongly sub-Gaussian, by this we mean that its log-Laplace transform $\Lap_{11}$ satisfies
        \begin{equation*}
            \Lap_{11}(t)\coloneq \ln\dond\Bigl(\exp(tw_{11})\Bigr) = o(t^2)\quad \text{ as } |t| \to \infty.
        \end{equation*}
    \end{itemize}
\end{assumptions}

\begin{remark}
Assumptions \ref{ass:subG} are satisfied by any distribution with compact support. It is the case of the Rademacher distribution and the uniform distribution. 

However, the Gaussian distribution does not satisfy the condition for the diagonal. We may however consider a Gaussian matrix with its diagonal set to another strongly sub-Gaussian distribution.
\end{remark}

\subsection{Large deviations of the empirical eigenvalue distribution}

To study the matrices $X_N$ given in \eqref{eq:def-perturbed-G}, we will look at their empirical eigenvalue distribution. Let us first define this matrix statistic.
\begin{definition}
The \emph{empirical} or \emph{spectral distribution} of a matrix $X_N \in \Hermitian(N)$ is the probability distribution $\hat{\mu}_{X_N}$, defined such that, with $(\lambda_1,  \dots, \lambda_N)$ the eigenvalues of $X_N$,
\begin{equation*}
    \hat{\mu}_{X_N} := \frac{1}{N} \sum_{i = 1}^N \delta_{\lambda_i}.
\end{equation*}
\end{definition}

Note that perturbed Gaussian matrices $X_N$ are such that for all $i \neq j$, $\E \left [ |X_{i,j}|^2 \right ] = 1.$ This implies that by the framework of free probability \cite{MingoS17}, one can see that the limiting distribution of perturbed Gaussian matrices is the semicircle distribution.

More than the precise shape of the limit, i.e.\ its typical behavior, we would like to understand the atypical behavior. This means that we want to understand the probability that the empirical distribution is close to some measure that is not the limiting one, which is formalized using a large deviation principle.

\begin{definition} 
    Let $I: \mathcal{M}_1(\mathbb{R}) \to \mathbb{R}$ be a lower semi-continuous function with compact level sets, that is not equal to infinity everywhere. Let moreover $(s_N)$ be a sequence such that $s_N \to \infty$.
    We say that a sequence of random measures $(\mu_N)$ satisfies a large deviation principle with speed $s_N$  and rate function $I$, if for all Borel sets $E$, 
    \begin{equation*}
        - \inf_{\nu \in E^\circ} I(\nu) \leq \liminf_{N \to \infty} \frac{\P(\mu_N \in E )}{s_N} \leq \limsup_{N \to \infty} \frac{\P(\mu_N \in E)}{s_N} \leq - \inf_{\nu \in \bar{E}} I(\nu).
    \end{equation*}
\end{definition}

Informally, when the rate function is neither zero nor infinity, the large deviation principle captures the probability that the random measure of interest is close to some measure $\nu$ that is not the typical limiting measure. Thus, again informally, in our case we want to be able to say that for $X_N$ a perturbed Gaussian matrix and $\nu$ a measure that is not the semicircle distribution, for large $N$,
$$
\P \Bigl( \hat{\mu}_{X_N} \approx \nu \Bigr) \approx \ee^{- s_N I(\nu)}.$$

We consider perturbed Gaussian matrices as defined in \eqref{eq:def-perturbed-G} because they interpolate between general sub-Gaussian Wigner matrices for which no large deviation result is known and GUE matrices which admit a large deviation principle, thanks to the work of Ben Arous and Guionnet.
\begin{theorem}[{\cite[Theorem 1.3]{BenArousG1997}}]\label{thm:BenArousGuionnet}
    Let $(G_N)$ be a sequence of independent GUE matrices, with $G_N$ of size $N \times N$. The sequence of empirical eigenvalue distributions $(\hat{\mu}_{G_N})$ admits a large deviation principle with speed $N^2$ and rate function $I$ given by
    \begin{equation}\label{eq:rate-GUE}
        I(\mu) = \frac{1}{2}\int_{\Real}x^2 \dd\mu(x) - \int_{\Real^2} \ln |x - y| \dd\mu^{\otimes 2}(x, y) + C, 
    \end{equation}
    where $C$ is an explicit constant.
\end{theorem}
Our aim is to extend Theorem \ref{thm:BenArousGuionnet} to the case of perturbed Gaussian matrices. We will not give a full extension but will give a description of a prospective rate function.

\begin{remark}
    The expression of the rate function \eqref{eq:rate-GUE} shows that target measures $\mu$ that have atoms have an infinite rate function value. As mentioned in the introduction, it shows that Wigner matrices with Rademacher entries cannot satisfy the same large deviation principle as matrices from the Gaussian ensemble.
\end{remark}

\subsection{Main results}

The advantage of considering perturbed Gaussian matrices rather than general sub-Gaussian Wigner matrices is that we may write an expression for the joint density of eigenvalues of $X_N$. It is expressed in terms of a function $F_N$ defined as follows. Let $U$ be a Haar-distributed unitary matrix of size $N \times N$, $D$ be a deterministic $N \times N$ matrix, and $\Lambda$ be a continuous function $\Real^2 \to \Real$. We set
\begin{equation}\label{eq:def-FN}
    F_N(\varepsilon, \Lambda, D)
    \coloneq \frac{1}{N^2}\ln \E_{U}\left[\exp(\sum_{1 \leq i < j \leq N}\Lambda(\varepsilon, 2\sqrt{N}\Re(UDU^*)_{ij}))\right].
\end{equation}
We can now give the joint law of eigenvalues of $X_N$.
\begin{prop} \label{prop:dens_light}
Let $X$ be a $N \times N$ perturbed Gaussian matrix and denote its ordered eigenvalues by $\bm{\lambda} = (\lambda_i)_{1 \leq i \leq N}$. We denote by $D_{\bm{\lambda}}$ the diagonal matrix with diagonal entries $\lambda_1, \ldots, \lambda_N$. Let $U$ be a $N \times N$ unitary matrix distributed according to the Haar measure. The density of the eigenvalues $\bm{\lambda}$ of $X$ with respect to the Lebesgue measure on $\Real^N$ is
\begin{equation*}
	\frac{1}{Z_{N,s}}
	\prod_{i < j} (\lambda_i-\lambda_j)^2
	 \ee^{-\frac{N}{2 (1-s^2)}\Tr D_{\bm{\lambda}}^2 + N^2F_N\Bigl( \frac{s}{1-s^2}, \Lambda, D_{\bm{\lambda}} \Bigr) + o_N\Bigl(N^2 + N\Tr D_{\bm{\lambda}}^2\Bigr)},
	\end{equation*}
where $Z_{N, s}$ depends only on $N$ and $s$ and 
\begin{equation} \label{eq:def_tilted_laplace}
\Lambda(x,t) = \ln \E \left [ \ee^{ x t w_{12} - \frac{-1+ \sqrt{1+4 x^2}}{2} w_{12}^2 } \right ].
\end{equation} 
\end{prop}
\begin{remark}\label{rem:func-lambda}
    The function $\Lambda$ can be seen as a deformation of the log-Laplace transform of $\doffd$. We may see it as the log-Laplace transform of a deformation of the law of $w_{12}$ by a Gaussian weight. Observe that we immediately have the upper bound 
    \begin{equation*}
        \Lambda(x, t) \leq \Lap_{12}(xt) \leq \frac{x^2t^2}{2}.
    \end{equation*}
    We can also lower bound $\Lambda$:
    \begin{equation*}
        \ln \E \left [ \ee^{- \frac{-1+ \sqrt{1+4 x^2}}{2} w_{12}^2 } \right ] \leq \Lambda(x, t),
    \end{equation*}
    and the lower bound is uniformly bounded since $w_{12}$ is sub-Gaussian.
\end{remark}
\begin{remark} \label{rem:dens_gau_pert}
    Proposition \ref{prop:dens_light} can be equivalently seen to be showing that the law of the eigenvalues of $X_N$ is (up to a small error) the law of the eigenvalues of a rescaled GUE matrix perturbed by a weight $\exp(N^2 F_N(s/(1-s^2), \Lambda, D_{\bm{\lambda}}))$.
\end{remark}

Our main result is a combinatorial identity that gives a candidate for the rate function of the empirical distribution of perturbed Gaussian matrices.
It relies on the notion of cumulant which is defined in Section \ref{sec:classical-cumulants}.

\begin{theorem} \label{thm:formal-exp} Let $N \in \N^*$, $D_N$ be a diagonal $N \times N$ matrix, and assume that the moments of $\hat{\mu}_{D_{N}}$ converge to the moments
  of a probability measure $\mu$. Write
  $\sigma_\mu^2 \coloneq \int x^2 d\mu(x) - (\int x d\mu(x) )^2$. Let $\Lambda \colon \Real_+ \times \Real \to \Real$ be a function such that $\Lambda(0, \cdot) = 0$ and for all $k \geq 1$,
  $\partial_1^k\Lambda(0, \cdot)$ is an even polynomial of degree at most $k$. Write $\delta\Lambda(x, t) = \Lambda(x, t) - \Lambda(x, 0)$.
Then, 
there is a family of functions $(\Phi_l)_{l \geq 1}$ such that for all $l \geq 1$,  $\Phi_l \colon \N^l \times \Part_l \times \Pm(\Real) \to \Real$ and for all $m \geq 1$,
\begin{equation*}
    \begin{split}
        &\lim_{N \to \infty}\frac{\partial^m}{\partial \varepsilon^m}\vert_{\varepsilon = 0}F_N(\varepsilon, \Lambda, D_N)\\
    &\,= \frac{\partial^m}{\partial \varepsilon^m}\vert_{\varepsilon = 0}\Biggl(\frac{\Lambda(\varepsilon, 0) }{2} + \sum_{l = 1}^{m} \sum_{B \in \Part_l} 
    \sum_{\mathbf{k} \in \N^l}
    \frac{\Phi_l( \mathbf{k},B, \mu)}{l!} 
    \prod_{b\in B} \kappa_{\#b} \Bigl( \bigotimes_{i=1}^l \partial_2^{k_i}\delta\Lambda(\varepsilon, 2 \sigma_\mu g)\Bigr)\Biggr),
    \end{split}
\end{equation*}
where $g$ is a standard Gaussian random variable and $\kappa_l$ is the $l$-th cumulant.
\end{theorem}
Lemma \ref{lem:prop-Lambda} stated in Section \ref{sec:density} shows that $\Lambda$ from \eqref{eq:def_tilted_laplace} satisfies the hypothesis of Theorem \ref{thm:formal-exp}.
We may compute the first two derivatives of $F_N$.
\begin{corol}\label{corol:first-terms}
    Under the hypotheses of Theorem \ref{thm:formal-exp}, we have that
    \begin{equation*}
        \lim_{N \to \infty}\frac{\partial}{\partial \varepsilon}\vert_{\varepsilon = 0}F_N(\varepsilon, \Lambda, D_N)
        = 0
        \qquad \text{ and } \qquad \lim_{N \to \infty}\frac{\partial^2}{\partial \varepsilon^2}\vert_{\varepsilon = 0}F_N(\varepsilon, \Lambda, D_N)
        =\sigma_{\mu}^2 - 1.
    \end{equation*}
\end{corol}

\begin{remark}
This expression for the limit of $F_N$, albeit complicated, has a nice feature: in it, the contribution of the deviation measure $\mu$ and the law of the entries of $W_N$ (through $\Lambda$) factorize. In particular, the functions $\Phi_l$ depend solely on the higher order free cumulants of $\mu$ (see Section \ref{sec:free-cumulants}).

The functions $\Phi_l$ are given explicitly in Section \ref{sec:proof-theor-refthm}. We do not introduce them here because we need several combinatorial objects to define them. An important fact is that when $\mu$ is the semi-circular law, the free cumulants are zero and the second term in the derivative above is equal to zero.
\end{remark}

\begin{remark} \label{rem:formal_series}
    An alternative and more concise way of expressing the above is to use the language of formal power series. Theorem \ref{thm:formal-exp} gives the following: 
      let $F$ be the formal power series in $\varepsilon$ defined as
    \begin{equation*}
    F(\varepsilon, \Lambda, \mu) 
    \coloneq
    \frac{\Lambda(\varepsilon, 0) }{2} + \sum_{l = 1}^{m} \sum_{B \in \Part_l} 
    \sum_{\mathbf{k} \in \N^l}
    \frac{\Phi_l( \mathbf{k},B, \mu)}{l!} 
    \prod_{b\in B} \kappa_{\#b} \Bigl( \bigotimes_{i=1}^l \partial_2^{k_i}\delta\Lambda(\varepsilon, 2 \sigma_\mu g)\Bigr).
  \end{equation*}

  Then as formal series in \(\varepsilon\),
  \begin{equation*}
    \lim_{N \to \infty} F_N(\varepsilon, \Lambda, D) 
    = 
    F( \varepsilon, \Lambda, \mu).
  \end{equation*}
  The series are formal series and not convergent series: while each
  term of these two series are the same, we do not have control over
  the global error, which depends on $N, \varepsilon$ and $\Lambda$.
\end{remark}
Remark \ref{rem:dens_gau_pert} together with the formal expansion from \ref{thm:formal-exp} lead to the following conjecture  with regards to the large deviations of the empirical distribution.

\begin{conjecture} \label{conj:rate_fun}
Let $(X_N)$ be a sequence of independent perturbed Gaussian matrix with sub-Gaussian entries satisfying Assumptions \ref{ass:subG}. The power series $F$ defined in Remark \ref{rem:formal_series} is a convergent series for $\e$ in a neighborhood of zero, and for $s$ small enough, $(\hat{\mu}_{X_N})$ satisfies a large deviation principle with speed $N^2$ and rate function $J$, given by
\begin{equation*}
        J(\mu) 
        \coloneq \frac{1}{2(1-s^2)}\int x^2 d \mu(x)
- \int \ln|x-y| \dd\mu^{\otimes 2}(x, y) - F\left (\frac{s}{1-s^2},\Lambda,\mu \right ) +C.
\end{equation*}
where $C$ is a constant.
\end{conjecture}
\begin{remark}
    The rate function $J$ appearing in the conjecture is made of two parts. The first two terms coincide almost exactly with the rate function $I$ of Theorem \ref{thm:BenArousGuionnet}, and the  third term is a perturbation appearing because of the Wigner part. 
\end{remark}
\begin{remark}[Role of the diagonal]
    In Proposition \ref{prop:dens_light}, the role of the off-diagonal elements could be neglected. This is the case since we assumed in Assumptions \ref{ass:subG} that the diagonal entries were strongly sub-Gaussian. If we relax the Assumptions \ref{ass:subG} and allow the diagonal entries to be sub-Gaussian (and not strongly sub-Gaussian), we expect that a term depending on $\int x \dd\mu(x)$ will appear in Conjecture \ref{conj:rate_fun} because of the quadratic part of the Laplace transform.
\end{remark}

The heuristic explanation for why Proposition \ref{prop:dens_light} leads to our conjecture is that the probability that $\hat{\mu}_{X_N}$ is close to a certain measure $\nu$ can be approximated, up to $\Lambda$, $s$, and constants (that might depend on $N$), by the value of the density at vectors $\bm{\lambda}$ that approximate this measure well, in the sense that $\sum_{i=1}^N \frac{1}{N} \delta_{\lambda_i} \approx \nu$. For this heuristic to hold we need the density to satisfy certain limiting and continuity conditions.

In a more precise way this falls into the general framework for obtaining large deviation principles and rate functions for Gibbs measures developed by García-Zelada in \cite{Garcia-Zelada19}. In the notation from that paper, our density from Proposition \ref{prop:dens_light} can be written in the form $N \beta_N \mathcal{W}_N$\footnote{In \cite{Garcia-Zelada19}, the potential is denoted by $W_n$ but this collides with our notation of Wigner matrices.}, by taking $\beta_N = N$ and
\begin{equation*}
    \begin{split}
       \mathcal{W}_N(\bm{\lambda})
        =  - \frac{2}{N^2} \sum_{i<j} \ln|\lambda_i - \lambda_j| &+ \frac{1}{N 2 (1-s^2)} \sum_i \lambda_i^2 + F_N \Bigl( \frac{s}{1-s^2}, \Lambda, D_{\bm{\lambda}} \Bigr)\\
        &+ o\Bigl(1 + \frac{1}{N}\Tr D_{\bm{\lambda}}\Bigr) .
    \end{split}
\end{equation*}
The first two parts of the function $\mathcal{W}_N$ are present in many classical Gibbs processes, and the fact that $F_N$ is lower bounded (see Remark \ref{rem:func-lambda}) implies that $\mathcal{W}_N$ is a stable sequence. Thus what we would need to show in order to prove our conjecture is essentially that $F_N$ (plus the $o_N(1)$ error) is a confining sequence, and that $F$ exists and is the positive temperature macroscopic limit of the sequence $F_N$.

\begin{remark}[Convergence of $F_N$]
    It is not a priori clear that $(F_N)$ converges. However, whenever we fix a sequence of matrices $(D_N)$ which is bounded in $L^2$, a parameter $\varepsilon$, and a function $\Lambda$ which is appropriately bounded (by $\Lambda(x, t) \leq t^2$), the sequence $(F_N(\varepsilon, \Lambda, D_N)$ is bounded. That guarantees the existence of a limit up to taking subsequences.
\end{remark}

In the remaining of this section, we give the main steps of the proof of Theorem \ref{thm:formal-exp}. In Section \ref{sec:prerequisite}, we recall important definitions --- mainly related to combinatorics --- that are used throughout this work. In Section \ref{sec:density}, we derive our first result, the expression of the joint law of eigenvalues of $X_N$. Section \ref{sec:cumulants-lambda} is devoted to the derivation of an expression of the cumulants of special polynomials in the entries of a Haar-distributed unitary matrix. The $N \to \infty$ asymptotics of these cumulants are expressed in terms of combinatorial objects called \emph{loop-graphs}. The ones that contribute at leading order are described in Section \ref{sec:char-lead-comb}. Finally, we piece together the results of Sections \ref{sec:cumulants-lambda} and \ref{sec:char-lead-comb} to prove our main result in Section \ref{sec:proof-theor-refthm}.

\subsection{Idea of proof}
The bulk of our paper is devoted to proving Theorem \ref{thm:formal-exp}. In order to make it easier to follow the proof, let us sketch here the main steps.

The formal approach to the computation of the function $F_N$ allows us
to reduce a problem of probability to a problem of combinatorics. We
give the main steps of this combinatorial argument. These step are
fleshed out further below.
\begin{enumerate}
\item\label{itm:step-1-compute-derivatives} We compute the derivative $\frac{\partial^{l} F_{N}}{\partial \varepsilon^{l}}$ at $\varepsilon = 0$. The Faà di Bruno formula (see Lemma \ref{lem:derivative-free-energy}) allows us to express this quantity in terms of sum over partitions and cumulants of $\sum_{i < j}Y_{ij} = 2\sum_{i<j}\Re(UDU^{*})_{ij}$ under the Haar measure on $\Unit(N)$.
\item\label{itm:step-2-weingarten} In turn, these cumulant can be computed using Weingarten calculus. Thanks to this tool, the cumulants turn into sums over permutations subjected to some constraints, weighted by traces of rank-$2$ matrices $A(i,j)$ and (higher order) free cumulants of $\hat{\mu}_{D_N}$.
\item\label{itm:step-3-graphs} The case we are considering is special: we are considering sums over the entries of a random matrix. This leads us to introduce a graph $\Graph$ to keep track of how the different entries of the matrices $A(i,j)$ get combined.
\item\label{itm:step-4-leading} Once these objects have been introduced, we find the leading contribution in $N$ of the cumulants. This requires us to understand some of the constraints relating the partitions, the permutation $\rho$, and the graph $\Graph$. These relations are simplified using the notion of $\circ$-decomposition and $\bullet$-decomposition.
\item\label{itm:step-5-charac-couples} We characterize the couples $(\rho, \Graph)$ yielding the biggest contribution to the cumulants. In particular, we find that they are those which admit a special structure of planar map, i.e.\ that of a graph that can be suitably embedded on the sphere.
\item\label{itm:stem-6-rewriting} Finally, we use our newly gained knowledge on the leading loop-graphs $(\rho, \Graph)$ to rewrite the sums over partitions in terms of a sum over trees weighted by number of planar maps and free cumulants. This allows to separate the contribution of the deviation measure $\mu$ and of the law of the entries of the Wigner matrix.
\end{enumerate}

The detailed steps below should be skipped when first reading this article. The reader is however advise to return to them if lost.
\paragraph{Step \ref{itm:step-1-compute-derivatives}: Computation of derivatives.}
Typically, when considering a free energy, one can write a cumulant expansion. The terms of the expansion would be the cumulants of $\sum_{i < j}\Lambda(\varepsilon, \sqrt{N}Y_{ij})$. However, in our case we expand in terms of the parameter $\varepsilon$. This requires slightly more involved computations. In particular, we obtain joint cumulants of $l$ random variables of the form $\sum_{i < j}(\sqrt{N}Y_{ij})^{k_p}, 1 \leq p \leq l$. It turns out that cumulants of $Y_{ij}$ are easier to compute than cumulants of $Y_{ij}^k$. To reduce from the latter to the former case, we use a formula of Leonov and Shiryaev. This introduces a sum over a partition $W$ subjected to a connectivity constraint $[\bm{k}] \vee W = 1_k$, where $[\bm{k}]$ is a partition with $l$ blocks of sizes $k_1, \ldots, k_p$ and $k = \sum_p k_p$. Steps \ref{itm:step-2-weingarten}-\ref{itm:step-5-charac-couples} are focused on analysing the combinatorial quantities $\kappa_l(\bm{k})$, which do not depend on $\Lambda$.

\paragraph{Step \ref{itm:step-2-weingarten}: Weingarten calculus and partitions.}
Now that we have obtained cumulants of the $Y_{ij}$, we can compute them using the Weingarten formula \cite{samuel_integrals_1980,collins_moments_2003,collins_integration_2006}, see Section \ref{sec:weingarten-calculus}. Notice that $Y_{ij}$ may be written as
\begin{equation*}
    Y_{ij} = 2\Re (UDU^*)_{ij} = \Tr(A(i,j)UDU^*) \quad \text{ with } A(i,j) = E(i,j) + E(j,i),
\end{equation*}
where $E(i,j)$ is the matrix with its $(i,j)$ entry equal to one and the others equal to zero. The Weingarten formula allows us to express cumulants of traces of product of matrices under the Haar measure of the unitary group as sums over permutations. The cumulants we are interested in are thus expressed in terms of a sum over a permutation $\rho \in \Sym_k$ weighted by traces of products of the matrices $A(i,j)$ and a precursor to the higher order free cumulant of $\hat{\mu}_{D_N}$ associated to $\rho$. In the large-$N$ limit, this quantity gives a higher order free cumulant of the limiting measure $\mu$, $\fcum_{\rho}(\mu)$.

\paragraph{Step \ref{itm:step-3-graphs}: Introducing the graph $\Graph$.}
Since we are computing cumulants of random variables of the form $\sum_{i< j} Y_{ij}^{k}$, we must understand the contribution of the sum over the entries. More precisely, the Weingarten calculus yields a term of the form
\begin{equation}\label{eq:sum-of-traces}
    \sum_{i_1 < j_1} \cdots \sum_{i_l < j_l} \Tr_{\rho}(\bm{A}^{(i,j)}) \quad \text{ where } \bm{A}^{(i,j)} \text{ contains the matrices } (A(i_p, j_p); 1 \leq p \leq l).
\end{equation}
We interpret the trace as counting paths on a graph $\Graph$. Each vertex of the graph corresponds to a distinct index of an entry among the $i_1, j_1, \ldots, i_l, j_l$, and each edge between two vertices labelled by $i_m$ and $j_m$ correspond to a matrix $A(i_m,j_m)$. Since several couples $(i_{m'}, j_{m'})$ may be equal, we gather them into the blocks of a partition $B$. Hence, the graph $\Graph$ is a graph (without self-loops or multi-edges) whose edges are labelled by the blocks of the partition $B$. With this point of view, the trace in \eqref{eq:sum-of-traces} is non-zero if and only if the cycles of $\rho$ describe a loop in $\Graph$. Indeed, we can make the cycle correspond to a sequence of edges of $\Graph$. For the trace to be non-zero, these edges must form a loop. This singles out a specific class of combinatorial object: couples $(\rho, \Graph)$ such that $\rho$ corresponds to loops in $\Graph$. We call them \emph{loop-graphs}.

\paragraph{Step \ref{itm:step-4-leading}: Partition graphs and decompositions.}
We have to consider several combinatorial objects which are intertwined. There is a graph $G(B, W)$ related to the partitions appearing in the expansion of the cumulant, and a loop-graph $(\rho, \Graph)$. The structure of these two kinds of object simplifies if we only consider the leading order of the cumulant. It turns out that we can decompose the graph $G(B, W)$ into a graph $G(B, \rho)$ with several simpler connected components, this step is called the $\circ$-decomposition. In particular, we notice that given $\bm{k}$, $B$, $\rho$ and $\Graph$, we can always find an optimal $W$, which allows us to discount $W$ when identifying the leading combinatorial couples.

Finally, we observe that we can further decompose the graph $G(B, \rho)$ so that the resulting subgraphs can be studied independently: this step is called the $\bullet$-decomposition. The resulting subgraphs are subgraphs of $G(B, \rho)$ such that two distinct subgraphs are connected in $G(B, \rho)$ by at most one black vertex.  We end up with reducing the problem of understanding the leading order of the cumulant to understanding the leading contributions of a particular set of graphs which are dubbed $\bullet$-irreducible.
It is important to observe that these two decompositions correspond to natural decompositions for $\Graph$: it corresponds to isolating the connected components of $\Graph$ or cutting it along special edges. 

\paragraph{Step \ref{itm:step-5-charac-couples}: Characterization of leading loop-graphs.}
Section \ref{sec:char-lead-comb} is devoted to characterizing the $\bullet$-irreducible loop-graphs. It turns out that these leading object display a simple structure in the sense that the black vertices have low degree, the edges have multiplicity one or two depending on whether they belong to a cycle or not, and furthermore correspond to non-separable planar maps with certain constraints. This allows us in particular to determine the value of the leading exponent of $\kappa_l(\bm{k})$, and with the prefactor coming from the expansion derived in Step \ref{itm:step-1-compute-derivatives}, this implies that all terms of the infinite expansion from Proposition \ref{prop:full-derivative-free-energy} contribute.

\paragraph{Step \ref{itm:stem-6-rewriting}: Rewriting the sums.}
In Section \ref{sec:proof-theor-refthm}, we use this simpler description of the loop-graphs to get an expression of the leading order of the cumulant of a certain form: we rewrite this leading order to separate the contributions coming from the specific law of the Wigner matrix --- through $\Lambda$ --- from the combinatorial coefficients either displaying a more universal character or depending solely on $\mu$, the deviation measure. The combinatorial coefficients are organized into a sum over bicolored trees. The black vertices are weighted by coefficients which are number of matchings of a special kind and white vertices are weighted by coefficients which depend on the free cumulants of the deviation measure.

\paragraph{Acknowledgements.}
T.BdA. was supported by ERC Project LDRAM Project 884584, and by ERC Project InSpeGMos 101096550. E.H. was supported by ERC Project LDRAM Project 884584 and AEI Europa Excelencia project EUR2025-164844 ``Mathematical Statistics of Complex Data”.

We emphasize that no AI of any kind was used during this project.




\section{Prerequisite}
\label{sec:prerequisite}

We start by introducing some general notation.
\subsection{Notation}
We denote by $\Unit(N)$ the group of unitary
$N \times N$ matrices, by $\SymmetricM(N)$ the set of $N\times N$ symmetric matrices, and by $\Hermitian(N)$ the set of $N\times N$ Hermitian matrices. We write $E(i,j)$ for the matrix that has zeros as entries everywhere except at the index $(i,j)$, where it has a one.

We denote the cardinal of a finite set $S$ by $\# S$. Given a positive
integer $n$, we denote by $[n]$ the set
$\left\{ 1, \ldots, n \right\}$.

\subsection{Partitions and permutations}
\label{sec:partitions}

\paragraph{General definitions.}
We introduce notation related to partitions of a set and permutations.
\begin{definition}[Partition of a set]\label{def:partitions}
  Consider a finite set $S$. A \emph{partition} of $S$ is a set $\Pi$ of
  disjoint subsets of $S$, called \emph{blocks}, such that
  \begin{equation*}
    \bigcup_{B \in \Pi}B = S.
  \end{equation*}
  We denote by $\Part(S)$ the set of partitions of $S$. For
  $n \in \N^{*}$, we write for convenience
  $\Part_{n} \coloneq \Part([n])$. 

  The quantity $\# \Pi$ is the number of blocks of $\Pi$ and $\#_2 \Pi$ denotes the number of blocks of size $2$.
\end{definition}
We denote by $0_{S}$ the partition of $\Part(S)$ whose blocks are of
size $1$, and by $1_{S}$ the partition with exactly one block. Given a
finite set $S$, we denote by $\Sym(S)$ the set of permutations of $S$.
Given $n \in \N^{*}$, we write for convenience $\Sym_{n} = \Sym([n])$.
To a permutation $\sigma \in \Sym(S)$, we associate the partition
$0_{\sigma}$ whose blocks are given by the cycles of $\sigma$:
$i \in S$ and $j \in S$ are in a same block of $0_{\sigma}$ if and
only if there exists $k \geq 1$ such that $\sigma^{k}(i) = j$. We write $\# \sigma = \# 0_{\sigma}$.

\begin{definition}[Partial order]\label{def:partition-order}
  Consider a finite set $S$ and let $\Pi$ and $\Pi'$ be partitions of
  $S$. We say that $\Pi$ is finer than $\Pi'$ (or equivalently that
  $\Pi'$ is coarser than $\Pi$), written $\Pi \preceq \Pi'$, if for all
  $B \in \Pi$, there exists $B' \in \Pi'$ such that $B \subset B'$.
\end{definition}
With this relation $(\Part(S), \preceq)$ is a partially-ordered set.
\begin{definition}[Restriction]\label{def:partition-restriction}
    Let $\Pi$ be a partition of a finite set $S$ and $C \subset S$. The restriction of $\Pi$ to $C$ is
    \begin{equation*}
      \Pi\vert_{C} = \Bigl\{ p \cap C \colon p \in \Pi \Bigr\} \setminus \{\emptyset\}.
    \end{equation*}
\end{definition}
We can define two operations $\wedge$ and $\vee$ on the lattice of partitions.
\begin{definition}[Intersection and join]\label{def:intersection-join}
  Let $\Pi_{1}$ and $\Pi_{2}$ be two partitions of a finite set $S$. The
  intersection of $\Pi_{1}$ and $\Pi_{2}$, denoted by $\Pi_{1} \wedge \Pi_{2}$
  is the coarsest partitions finer than both $\Pi_{1}$ and $\Pi_{2}$. The
  join of $\Pi_{1}$ and $\Pi_{2}$, denoted by $\Pi_{1} \vee \Pi_{2}$ is the
  finest partition coarser than both $\Pi_{1}$ and $\Pi_{2}$.
\end{definition}
Note that the operations $\wedge$ and $\vee$ satisfy usual
associative and distributive properties.

\begin{remark}[Partition of a partition]\label{rem:partitions-of-partition}
  Let $\Pi'$ be a partition of a finite set $S$. Consider the set
  $\Part(\Pi')$, i.e. the set of partitions whose blocks are sets of
  blocks of $\Pi'$. We notice that there is a bijection between
  $\Part(\Pi')$ and
  $\Part_{\succeq \Pi'}(S) \coloneq \left\{ \Pi \in \Part(S) \colon \Pi' \preceq \Pi \right\}$. It is defined by :
  \begin{equation*}
    \begin{cases}
      \Part(\Pi') &\to \Part_{\succeq \Pi'}(S)\\
      \Pi &\mapsto \Pi^{\downarrow} \coloneq \Bigl\{ \bigcup_{C' \in B}C' \colon B \in \Pi \Bigr\}.
    \end{cases}
  \end{equation*}
\end{remark}

Finally, given a function $f \colon [n] \to \N^{*}$, we denote by $\ker f$ the
partition of $[n]$ defined by
\begin{equation*}
  \ker f = \Bigl\{ f^{-1}(\left\{ i \right\}) \colon i \in \N^{*}, f^{-1}(\{i\}) \neq \emptyset \Bigr\}.
\end{equation*}

\paragraph{Möbius inversion.}
To study cumulants in Section \ref{sec:classical-cumulants}, we use
Möbius inversion, a framework generalized by Rota \cite{rota_foundations_1964}. We only
give properties related to $(\Part(S), \preceq)$ for a given finite
set $S$, but note that similar result are available for many partially
ordered sets. In this discussion, we fix a finite set $S$. Let us
define two functions $\Part(S)^{2} \to \Z$: the incidence function
$\xi$ and the Möbius function $\mu$. The incidence function is defined
by
\begin{equation*}
  \xi(\Pi, \Pi') =
  \begin{cases}
    1 & \text{ if } \Pi \preceq \Pi'\\
    0 & \text{ otherwise.}
  \end{cases}
\end{equation*}
The Möbius function $\mu$ is the inverse for the convolution of $\xi$ : it is
the unique function such that for all $\Pi, \Pi'' \in \Part_{l}$,
\begin{equation*}
  \sum_{\Pi'}\xi(\Pi, \Pi')\mu(\Pi', \Pi'') = \sum_{\Pi'}\mu(\Pi, \Pi')\xi(\Pi', \Pi'') = \delta_{\Pi, \Pi''}.
\end{equation*}
A well-known fact is the following expression for $\mu$.
\begin{lemma}[{See for instance \cite[Theorem 6.1]{rota_combinatorics_2000}}]\label{lem:moebius-fct}
  The Möbius function is well-defined and given by
  \begin{equation*}
    \mu(\Pi, \Pi') = \begin{cases}
      \prod_{B' \in \Pi'} (-1)^{\# \Pi\vert_{B'} - 1}\left( \# \Pi\vert_{B'} - 1\right)! & \text{ if } \Pi \preceq \Pi' \\
      0 & \text{ otherwise. }
    \end{cases}
  \end{equation*}
\end{lemma}
Note that since $\mu$ depends only on the ordering $\preceq$ and the
number of blocks of the involved partitions, we have for
$\Pi', \Pi'' \in \Part(\Pi)$ that
\begin{equation*}
  \mu(\Pi', \Pi'') = \mu\Bigl( \Pi'^\downarrow,  \Pi''^\downarrow \Bigr).
\end{equation*}

\subsection{Partitions of integers}
\label{sec:partition-integer}

A partition of an integer $n \in \N$ is a non-increasing sequence of non-negative integers $\lambda = (\lambda_{i})_{i \geq 1}$ such that $\sum_{i \geq 1}\lambda_i = n$. We write $\lambda \vdash n$ or $|\lambda| = n$. The number of non-zero entries of $\lambda$ is denoted by $\ell(\lambda)$. For convenience, we write the partition with $m_i$ occurrences of the integer $i$ by $(k^{m_k} \cdots 2^{m_2} 1^{m_1})$.

Partitions of integers appear naturally as labelling conjugacy classes of permutations. We say that a permutation $\sigma$ has conjugacy class $\lambda$, denoted $\sigma \sim \lambda$, if the ordered lengths of the cycles of $\sigma$ are $\lambda_1, \lambda_2, ...$.

We recall the classical fact that the number of permutations $\sigma$ such that $\sigma \sim \lambda$ (with $\lambda \vdash n$) is
\begin{equation}\label{eq:size-conjugacy}
    \frac{n!}{\prod_{k \geq 1} k^{\#\{i \colon \lambda_i = k\}}\#\{i \colon \lambda_i = k\}!}.
\end{equation}

\subsection{Classical cumulants}
\label{sec:classical-cumulants}

\begin{definition}\label{def:cumulants}
  Let $X_{1}, \ldots, X_{l}$ be complex random variables whose Laplace transform is continuously differentiable in a neighborhood of $0$. The joint
  cumulant of $X_{1}, \ldots, X_{l}$ is
  \begin{equation*}
    \kappa_{l} \left( X_{1}, \ldots, X_{l} \right) \coloneq \frac{\partial^{l}}{\partial \epsilon_{1} \cdots \partial \epsilon_{l}} \vert_{\epsilon_{1} = \cdots = \epsilon_{l} = 0} \ln \E \Bigl[ \ee^{\epsilon_{1} X_{1} + \cdots + \epsilon_{l}X_{l}} \Bigr].
  \end{equation*}
\end{definition}
The $l$-th cumulant is a symmetric multilinear map. For convenience,
we shall sometimes use the tensor notation: writing
\begin{equation*}
  \kappa_{l} \left( X_{1} \otimes \cdots \otimes X_{l} \right) \quad \text{ to mean } \quad \kappa_{l} \left( X_{1}, \ldots, X_{l} \right).
\end{equation*}

Alternatively, we may define the cumulants using the Möbius function
introduced in Section \ref{sec:partitions}.
\begin{lemma}[{See \cite[Theorem 6.2]{rota_combinatorics_2000}}]\label{lem:cumulant-Moebius}
  Let $l \in \N^{*}$. The joint cumulant of $l$ random variables
  $X_{1}, \ldots, X_{l}$ satisfies for all $\Pi \in \Part_{l}$
  \begin{equation*}
    \prod_{B \in \Pi}\kappa_{\# B} \left( \bigotimes _{i \in B}X_{i}\right) = \sum_{\Pi' \in \Part_{l}} \mu(\Pi', \Pi) \prod_{B' \in \Pi'}\E \Biggl[ \prod_{i \in B'}X_{i} \Biggr].
  \end{equation*}
  Furthermore, we have
  \begin{equation*}
    \prod_{B \in \Pi}\E \left[ \prod_{i \in B}X_{i} \right] = \sum_{\Pi' \in \Part_{l}}\xi(\Pi', \Pi)\prod_{B' \in \Pi'}\kappa_{\# B'} \left( \bigotimes _{i \in B'}X_{i}\right).
  \end{equation*}
\end{lemma}

Using Möbius inversion, we can then express the cumulant of products of
random variables in terms of cumulants that are linear in the random variables. This formula is essentially a restatement of a
formula of Leonov and Shiryaev.
\begin{prop}[{Leonov and Shiryaev \cite{leonov_method_1959}}]\label{prop:cumulants-simple-produit}
  Let $k \geq 1$ and $\hat{\Pi} \in \Part_k$. Let $X_{1}, \ldots, X_{k}$ be complex random
  variables. We have
  \begin{equation*}
    \kappa_{l} \left( \bigotimes_{B \in \hat{\Pi}} \prod_{p \in B}X_{p} \right)
    = \sum_{\substack{\Pi \in \Part_{k}\\\hat{\Pi} \vee\Pi = 1_{k}}}\prod_{B \in \Pi}\kappa_{\# B} \left( \bigotimes_{p \in B}X_{p} \right).
  \end{equation*}
\end{prop}
\begin{proof}
  Using the first claim of Lemma \ref{lem:cumulant-Moebius}, we have
  \begin{equation*}
    \kappa_{l} \left( \bigotimes_{\mathcal{B} \in \hat{\Pi}} \prod_{p \in B}X_{p} \right) = \sum_{\Pi \in \Part(\hat{\Pi})}\mu(\Pi, 1_{\hat{\Pi}})\prod_{\mathcal{B} \in \Pi}\E \left[ \prod_{C \in \mathcal{B}}\prod_{p \in C}X_{p} \right].
  \end{equation*}
  Remark \ref{rem:partitions-of-partition} allows us to rewrite this
  equation in terms of partitions of $[k]$ :
  \begin{equation*}
    \kappa_{l} \left( \bigotimes_{B \in \hat{\Pi}} \prod_{p \in B}X_{p} \right)
    = \sum_{\substack{\Pi \in \Part_{k}\\\hat{\Pi} \preceq \Pi}}\mu(\Pi, 1_{k})\prod_{B \in \Pi}\E \left[ \prod_{p \in B}X_{p} \right].
  \end{equation*}

  Using the second claim of Lemma \ref{lem:cumulant-Moebius}, we have
  \begin{equation*}
    \begin{split}
    \kappa_{l} \left( \bigotimes_{B \in \hat{\Pi}} \prod_{p \in B}X_{p} \right)
    &= \sum_{\substack{\Pi \in \Part_{k}\\\hat{\Pi} \preceq \Pi}}\mu(\Pi, 1_{k})\sum_{\Pi' \in \Part_{k}}\xi(\Pi', \Pi)\prod_{B' \in \Pi'}\kappa_{\# B'} \left( \bigotimes_{p \in B'}X_{p} \right)\\
    &= \sum_{\Pi \in \Part_{k}}\mu(\Pi, 1_{k})\sum_{\Pi' \in \Part_{k}}\xi(\hat{\Pi} \vee\Pi', \Pi)\prod_{B' \in \Pi'}\kappa_{\# B'} \left( \bigotimes_{p \in B'}X_{p} \right).
    \end{split}
  \end{equation*}
  It remains to use the fact that $\xi$ and $\mu$ are inverse of each other by convolution to obtain the result.
\end{proof}

\subsection{Weingarten calculus}
\label{sec:weingarten-calculus}

Our perturbative approach allows us to make use of the fact that the
eigenvectors of a GUE matrix are the column of a Haar-distributed unitary matrix. We
will make use of this structure, and be led to compute expectations
under the Haar measure on the unitary group. Such computations may be
carried out using the Weingarten calculus of Samuel \cite{samuel_integrals_1980} and
Collins \cite{collins_moments_2003} (see also the work of Collins and {\' S}niady \cite{collins_integration_2006}).
\begin{theorem}[Weingarten formula]\label{thm:weingarten-formula}
  Let $n, N \in \N^{*}$ and $i, i', j, j' \colon [n] \to [N]$. We have
  \begin{equation*}
    \int_{\Unit(N)} \Biggl(\prod_{k = 1}^{n}U_{i(k)j(k)}\overline{U}_{i'(k)j'(k)}\Biggr) \dd U
    = \sum_{\rho, \sigma \in \Sym_{n}} \delta_{i, i' \circ \rho}\delta_{j, j' \circ \sigma} \Weingarten_{N}(\sigma\rho^{-1}),
  \end{equation*}
  where $\Weingarten_{N} \colon \Sym_{n} \to \Q$ is a function defined in terms of characters of the symmetric group. See \cite{collins_integration_2006} for an exact expression.
\end{theorem}

We apply the Weingarten formula to the computation of cumulants of
variables of the form $\Tr(A^{(p)}UB^{(p)}U^{*})$, for
$A^{(p)}, B^{ (p)}$ deterministic matrices. Such cumulants are
expressed using monotone double Hurwitz numbers defined as follows. Such numbers were studied in \cite{novak_jucysmurphy_2010,goulden_monotone_2013,goulden_monotone_2014,goulden_polynomiality_2013}.
  \begin{definition}[Monotone double Hurwitz numbers]\label{def:monotone-hurwitz}
  Let $g \in \N, n \in \N^{*}$, and $\rho, \sigma \in \Sym_{n}$. The monotone Hurwitz
  number of genus $g$ associated to $\sigma$ and $\rho$ is
  \begin{equation*}
    \hurwitz_{g}(\sigma, \rho) = \# \left\{ (\tau_{1}, \ldots, \tau_{r}) \in \Sym_{n}^{r} \colon \quad
      \begin{aligned}
        &\tau_{i} = \cycle{a_{i}, b_{i}} \text{ with } a_{i} < b_{i}\\
        &b_{1} \leq b_{2} \leq \cdots \leq b_{r}\\
        &\tau_{r} \cdots \tau_{1}\sigma = \rho\\
        &0_{\rho} \vee 0_{\sigma} \vee 0_{\tau_{1}} \vee \cdots \vee 0_{\tau_{r}} = 1_{n}
      \end{aligned}
    \right\}
  \end{equation*}
  where $r = 2(g - 1) + n - \# \sigma - \# \rho - \# (\sigma\rho^{-1})$.
\end{definition}
Note that for any permutations $\pi, \sigma, \rho \in \Sym_n$, we have
\begin{equation*}
    \hurwitz_{g}(\sigma, \rho)=\hurwitz_{g}(\pi\sigma\pi^{-1}, \pi\rho\pi^{-1}).
\end{equation*}

The computation of cumulants of traces is conveniently expressed using generalized traces, defined as
follows. Let $\sigma \in \Sym_{l}$ and
$\bm{M} = (M^{(1)}, \ldots, M^{(l)})$ be a $l$-uplet of $N\times N$
matrices, we define
\begin{equation*}
  \Tr_{\sigma}(\bm{M}) = \sum_{i \colon [l] \to [N]}\prod_{p=1}^{l}M^{(p)}_{i(p)i(\sigma(p))} \quad \text{ and } \quad \tr_{\sigma}(\bm{M}) = \frac{1}{N^{\# \sigma}}\Tr_{\sigma}(\bm{M}).
\end{equation*}
Equivalently, we have by considering the cycle decomposition of $\sigma$:
\begin{equation*}
    \Tr_{\sigma}(\bm{M}) = \prod_{\substack{S \in 0_\sigma\\\sigma\vert_S = \cycle{u_1 \cdots u_k}}} \Tr\Bigl(M^{(u_1)} \cdots M^{(u_k)}\Bigr).
\end{equation*}

The Weingarten formula (Theorem \ref{thm:weingarten-formula}) then allows us to prove the following Proposition, which is the one we will use in Section \ref{sec:weingarten}.
\begin{prop}\label{prop:simple-cumulant}
  Let $l \in \N^{*}$, and fix $\bm{A} = (A^{(p)})_{p \in [l]}$ and
  $\bm{B} = (B^{(p)})_{p \in [l]}$, two $l$-uplets of $N \times N$
  matrices. We have the following cumulant under the Haar measure:
  \begin{equation*}
    \kappa_{l} \Bigl( \bigotimes_{p=1}^{l}\Tr A^{(p)}U B^{(p)}U^{*}  \Bigr)
    = \sum_{g \geq 0}N^{2 - 2g - l}\sum_{\sigma, \rho \in \Sym_{l}}\tr_{\sigma}(\bm{A})\tr_{\rho}(\bm{B})(-1)^{\# \sigma + \# \rho}\hurwitz_{g}(\rho, \sigma).
  \end{equation*}
\end{prop}
Results analogous to Proposition \ref{prop:simple-cumulant} have been
obtained several times, see \cite[Theorems 2 and 3]{collins_tensor_2023a} for instance, or 
\cite[Proposition 3.41]{buc-dalche_topological_2024} for a proof of the result in this
form.

\subsection{Free cumulants}
\label{sec:free-cumulants}

The formal expansion of the quantity \eqref{eq:def-FN} will involve higher
order free cumulants, see \cite{collins_second_2007}. These quantities
appear as (higher order) analogues of the classical cumulants in the
theory of free probability. Actually, the higher-order free
cumulants we encounter are of a simple sort since they will be
obtained as limit of quantities depending on a sequence of deterministic
matrices $(D_{N})_{N \geq 1}$ whose moments converge. We can thus give a less abstract definition than in \cite{collins_second_2007}.
\begin{definition}[Higher order free cumulants for limits of deterministic matrices]
Let $\mu$ be a probability distribution whose moments are all finite. Given $n \in \N^{*}$ and $\rho \in \Sym_{n}$, the (higher
order) free cumulant associated to $\rho$ is
\begin{equation}\label{eq:def-free-cum}
  \fcum_{\rho}(\mu) = \sum_{\sigma \in \Sym_{n}} (-1)^{\# \sigma + \# \rho} \Bigl(\prod_{S \in 0_{\sigma}}\mu(x^{\# S})\Bigr) \hurwitz_{0}(\sigma, \rho).
\end{equation}
\end{definition}
Observe that $\fcum_\rho$ only depends on the conjugacy class of $\rho$.

These free cumulants can be obtained as a limit as follows. Let $(D_N)_{N \geq 1}$ be a sequence of deterministic matrices such that for all $N \geq 1$, $D_N$ is of size $N \times N$, and $(\hat{\mu}_{D_N})$ converges in moments to a measure $\mu$.
    Given $n \in \N^{*}$ and $\rho \in \Sym_{n}$, the (higher
order) free cumulant associated to $\rho$ is the $N \to \infty$ limit of
\begin{equation*}
  \fcum_{\rho}^{(N)}(D_{N}) \coloneq \kappa_{n}\Bigl( \bigotimes_{p = 1}^{n} \ (UD_{N}U^{*})_{p\rho(p)}\Bigr)
\end{equation*}
divided by $N^{2-n-\# \rho}$ (see also \cite[Theorem 4.4 and (30)]{collins_second_2007}).
Indeed, if we set $\bm{A} = (A^{(1)}, \ldots, A^{(n)})$ with
$A^{(p)} = (\delta_{i,\rho(p)}\delta_{j,p})_{i,j}$ we have
$\Tr_{\rho'}(\bm{A}) = \delta_{\rho, \rho'}$ for every $\rho' \in \Sym_{n}$. Using this
fact with Proposition \ref{prop:simple-cumulant} (in the case $\bm{B} = (D_N, \ldots, D_N)$) and taking the
properly renormalized limit gives the right-hand side of
\eqref{eq:def-free-cum}.

\begin{remark}
  When $g=0$ and $0_{\rho} = 1_{k}$, we have for any $\rho, \sigma \in \Sym_{k}$ that
  \begin{equation*}
    \hurwitz_{0}(\rho, \sigma) = \ind_{\{0_{\sigma}\vee 0_{\rho} = 1_k, g(\rho, \sigma) = 0\}}(-1)^{\# \sigma + \# \rho}\Moeb(\sigma\rho^{-1}),
  \end{equation*}
  with $g(\rho, \sigma) = \frac{1}{2}(2 + n - \# \rho - \# \sigma - \# (\rho\sigma^{-1}))$, and $\Moeb(\pi)$ the Möbius function of the lattice of non-crossing partitions:
  \begin{equation*}
    \Moeb(\pi) = \prod_{C \in 0_{\pi}}(-1)^{\# C}\Cat_{\# C - 1} \quad \text{ with } \quad \Cat_{n} = \frac{1}{n+1}\binom{2n}{n}.
  \end{equation*}
  Such a function is multiplicative, in the sense that if $\sigma_{1}$ and
  $\sigma_{2}$ are two permutations with disjoint cycles, we have
  $\Moeb(\sigma_{1})\Moeb(\sigma_{2}) = \Moeb(\sigma_{1}\sigma_{2})$. Hence, we have that
  \begin{equation*}
        \fcum_{\rho}(\mu) = \sum_{\substack{\sigma \in \Sym_{n}\\g(\rho, \sigma) = 0}} \Bigl(\prod_{S \in 0_{\sigma}}\mu(x^{\# S})\Bigr) \Moeb(\sigma\rho^{-1}).
\end{equation*}
We get the usual definition of the (first order) free cumulant.
\end{remark}

\subsection{Trees}
\label{sec:partitions-trees}

Trees --- i.e.\ graphs without cycles --- appear in a crucial way in
the statement of Theorem \ref{thm:formal_expansion_precise}.
\begin{definition}[Bipartite trees]\label{def:trees}
  A graph is bipartite if its vertices can be colored in black and
  white such that each edge is connected to exactly one white vertex
  and exactly one black vertex. A graph is a tree if it has no cycle and is connected. We denote by $\Trees_{l}$ the set of
  bipartite trees with black and white vertices, and at most $l$ black
  vertices. We denote by $\Trees_{l}^{*}$ the set of trees in
  $\Trees_{l}$ that have no white leaves.

  Given a tree $\tree \in \Trees_{l}$, we denote by $\Black(\tree)$ and
  $\White(\tree)$ the set of black and white vertices of $\tree$, by
  $\Edge(\tree)$ the set of edges of $\tree$, and given $v$ a vertex
  of $\tree$, by $\Edge(\tree, v)$ the set of edges of $\tree$ that
  are incident to $v$.
\end{definition}

Trees may carry additional decorations, in particular we may mark a
subset of the edges of a tree $\tree$. The marked edges will be said
to be \emph{colored} and the other edges will be said to be
\emph{frustrated}.
\begin{definition}[Colored tree]
  A colored tree $\tree$ is a bipartite tree whose edges are either \emph{colored}
  or \emph{frustrated}. Given $v$ a vertex of $\tree$, we denote by
  $\Edge_{c}(\tree)$ and $\Edge_{c}(\tree, v)$ the set of colored
  edges and colored edges incident to $v$ of $\tree$, and by
  $\Edge_{f}(\tree)$ and $\Edge_{f}(\tree, v)$ the corresponding sets
  for the frustrated edges.

  We denote the set of colored trees with at most $l$ black vertices
  and no white leaves by $\Trees^{*}_{c, l}$.
\end{definition}

\begin{remark}\label{rem:num-vert}
  Given $l \geq 1$, the set $\Trees_{l}$ is not finite: the tree with one
  black vertex and $d$ white leaves belongs to $\Trees_{l}$ for all
  $d \geq 1$. However, $\Trees_{l}^{*}$ is finite. Indeed, Euler formula
  gives that for any $\tree \in \Trees_{l}^{*}$,
  \begin{equation*}
    \# \Black(\tree) + \# \White(\tree) = \# \Edge(\tree) + 1.
  \end{equation*}
  However, we have that $\# \Black(\tree) \leq l$ and since the white
  vertices are at least of degree $2$, we have
  $\# 2\White(\tree) \leq \# \Edge(\tree)$. We thus get
  \begin{equation*}
    \# \Edge(\tree) \leq 2(l - 1).
  \end{equation*}
  There is a finite number of trees with $2(l-1)$ edges so
  $\Trees_{l}^{*}$ is a finite set.
\end{remark}

\subsection{Matchings}
\label{sec:matchings}

\begin{definition}[Matching]\label{def:matching}
     A partition with only blocks of
  size $2$ is called a \emph{matching}.
\end{definition}
\begin{remark}[Matchings and normal distribution]
    Let $g$ be a standard normal real random variable. We immediately have for $k \geq 0$
    \begin{equation*}
        \E[g^{2k}] = (2k - 1)!! = \# \Bigl\{ \alpha \in \Part_{2k} \colon \alpha \text{ matching} \Bigr\},
    \end{equation*}
    where $(2k-1)!! = (2k-1)\cdot (2k-3) \cdots 3 \cdot 1$.
\end{remark}
\begin{remark}\label{rem:matching-permutation}
  A matching $\alpha$ may be seen as a permutation: there is a unique
  permutation $\sigma$ such that $0_{\sigma} = \alpha$. In the sequel,
  we identify $\alpha$ and the permutation it corresponds to.
\end{remark}

In the sequel, we shall be interested in matchings satisfying some special properties related to connectedness and avoidance of some patterns, i.e.\ fixing two partitions $\Pi_1$ and $\Pi_2$ of a set $S$, we will consider the matchings $\alpha$ such that $\alpha \vee \Pi_1 = 1_S$ or $\alpha \wedge \Pi_2 = 0_S$. In the former case, one can use Leonov and Shiryaev formula, Proposition \ref{prop:cumulants-simple-produit}, to get that for any $\Pi \in \Part_n$
\begin{equation}\label{eq:matching-connected}
    \kappa_{\# \Pi}\Bigl(\bigotimes_{B \in \Pi} g^{\# B}\Bigr)
    = \# \Bigl\{ \alpha \in \Part(n) \colon \alpha \text{ matching }, \alpha \vee \Pi = 1_n \Bigr\}.
\end{equation}

In general, given a finite set $S$ and partitions $\Pi_1, \Pi_2 \in \Part(S)$, se set
\begin{equation}\label{eq:def-sp-matching}
    \varpi(\Pi_1, \Pi_2)
    \coloneq 
    \# \left\{ \alpha \in \Part(S) \colon 
    \begin{aligned}
        &\alpha \text{ matching},\\
        &\alpha \wedge \Pi_1 = 0_S\\
        &\alpha \vee \Pi_2 = 1_S
    \end{aligned} 
    \right\}.
\end{equation}
In this expression, we take the convention that if $\Pi_1 = \Pi_2 = \emptyset$, $\varpi(\Pi_1, \Pi_2) = 1$.

\subsection{Maps}
\label{sec:maps-cell-complexes}
\begin{figure}[ht]
  \centering
  \includegraphics[width=0.4\textwidth]{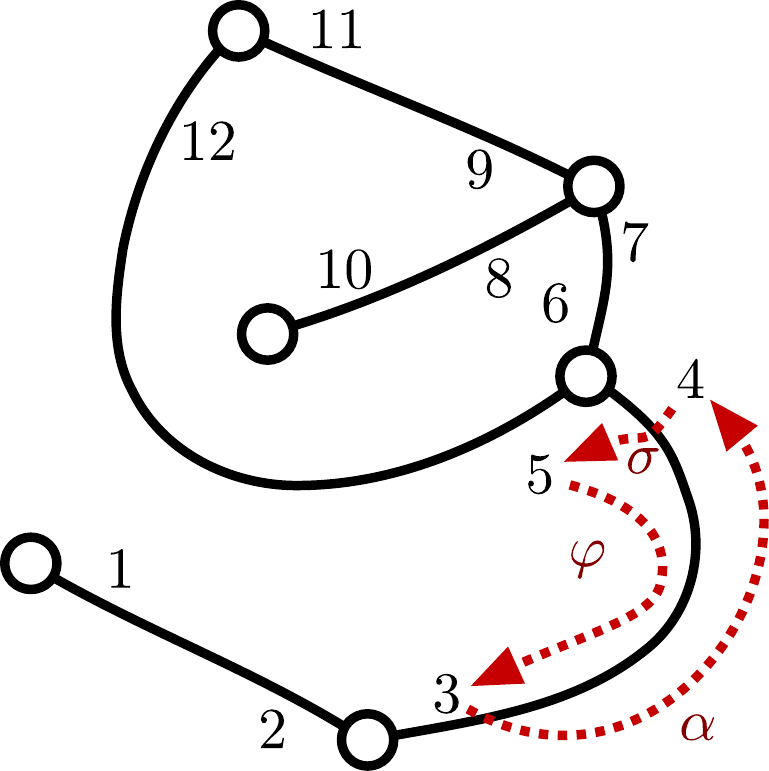}
  \caption{\label{fig:simple-map} A labelled map described by the permutations $\sigma = \cycle{1}\cycle{2, 3}\cycle{4, 5, 6}\cycle{7, 8, 9}\cycle{10}\cycle{11, 12}$, $\alpha = \cycle{1, 2}\cycle{3, 4}\cycle{5, 12}\cycle{6, 7}\cycle{8, 10}\cycle{9, 11}$, $\varphi = \cycle{1, 2, 4, 7, 11, 5, 3}\cycle{6, 12, 9, 10, 8}$.}
\end{figure}

We express our results in terms of combinatorial objects called maps.
Informally, they are closed surfaces built by gluing polygons together
along their edges.
\begin{definition}[Map]
  An \emph{embedded graph} is a graph embedded in a surface, i.e.\ a topological $2$-manifold, in such a way that the images of vertices are distinct points, the images of two edges do not intersect in their interior, and the complement of the image of the graph is a disjoint union of simply connected open sets. These sets are the \emph{faces} of the embedded graph.

  A \emph{map} is a class of embedded graphs, up to
  orientation-preserving homeomorphisms. The edges of an embedded
  graph may be seen as being made of two \emph{half-edges}, each of
  them attached to one of the vertices incident to the edge.

  A \emph{rooted map} is a class of embedded graphs with one distinguished
  half-edge called the root, up to orientation-preserving
  homeomorphisms that preserve the root.

  A \emph{labelled map} is a class of embedded maps
  with labelled half-edges, up to orientation-preserving homeomorphisms
  that preserve the labels.
\end{definition}
A labelled map with its $n$ half-edges labelled by integers
$1, \ldots, n$ can be uniquely described by a pair of permutations
$(\sigma, \alpha) \in \Sym_{n}$ with $\alpha$ an involution without fixed point. The
construction is as follows. To each edge $e$ made of the half-edges
with labels $i$ and $j$ we associate the cycle $\cycle{i, j}$. The
product of these disjoint cycles constitutes the permutation $\alpha$. To
each vertex $v$ incident to $d$ edges, we associate a cycle
$\cycle{i_{1}, \ldots, i_{d}}$ where $i_{1}, \ldots, i_{d}$ are the
labels of the half-edges incident to $v$, in the clockwise orientation
around $v$. This constitutes the permutation $\sigma$, which we call \emph{vertex permutation}. To describe the faces in terms of permutations, we may
define \emph{the face permutation} $\varphi$ whose cycles are as follows. Any face
$f$ incident to $d$ edges $e_{1}, \ldots, e_{d}$ --- ordered as seen
when exploring the face in the clockwise orientation --- corresponds to
a cycle $\cycle{i_{1}, \ldots, i_{d}}$ of $\varphi$ where $i_{k}$ is
the label of the half-edge $h_{k}$ of $e_{k}$ such that $f$ is at the
left of $h_{k}$.
\begin{lemma}[{See for instance \cite[Proposition 1.3.16]{lando_graphs_2004}}]\label{lem:constellation}
  We have $\sigma\alpha\varphi = 1$.
\end{lemma}
We omit the proof and direct the reader to \cite{lando_graphs_2004}. However,
Figure \ref{fig:simple-map} gives a graphical proof of Lemma \ref{lem:constellation}.

Conversely, a couple of permutation $(\sigma, \alpha)$ with $\alpha$
an involution without fixed point determines a unique labelled map
$\map(\sigma, \alpha)$, see \cite{mohar_graphs_2001,lando_graphs_2004}.

\begin{remark}\label{rem:map-euler}
  We can attach to the surface (topological manifold) given by an
  embedded graph a topological invariant, the genus $g$. As it is a
  topological invariant, the genus of a map is well-defined. In
  particular, if $g=0$ we say that the map is planar. For a connected
  map, we have Euler's formula
  \begin{equation}\label{eq:euler}
    \mathfrak{v} - \mathfrak{e} + \mathfrak{f} = 2 - 2g,
  \end{equation}
  where $\mathfrak{v}, \mathfrak{e}, \mathfrak{f}$ are the numbers of
  vertices, edges, and faces respectively.
\end{remark}

Finally, we introduce the notion of non-separable graphs and maps.
\begin{definition}[Non-separable graph]\label{def:non-separable}
  A graph $G$ with at least two edges is separable if it admits two subgraphs $G_1, G_2$, each with a least one edge, such that $G = G_1 \cup G_2$ and $G_1$ and $G_2$ share exactly one vertex and no edges. A graph is
  non-separable if it is not separable. By convention, the graph with two vertices and one edge connecting them is separable and the graph with one vertex and one edge is non-separable. 
  
  A map is separable (respectively non-separable) if its underlying graph is separable (resp. non-separable).
\end{definition}

A particular family of maps will appear in the expression of the functions $\Phi_l$ of Theorem \ref{thm:formal-exp}. Those are the planar, colored, non-separable maps.
\begin{definition}[Color-connected maps]
A map $\map$ is colored if each of its edges can be of one of two types: colored or frustrated. It is color-connected if it is connected even after removing the frustrated edges. We call the unordered sequence of number of edges incident to each vertex of a given map its vertex profile. We set
\begin{equation}\label{eq:def-special-maps}
    \Maps_{c}(\lambda, q_{c}) = \Biggl\{ \map \colon
    \begin{aligned}
      &\map \text{ a rooted color-connected non-separable planar map}\\
      &\text{ of vertex profile $\lambda$ with $q_{c}$ colored edges }
    \end{aligned}\Biggr\}.
\end{equation}
\end{definition}

\section{The density of perturbed Gaussian matrices}
\label{sec:density}

We now prove Proposition \ref{prop:dens_light}, which gives an expression for the density of the eigenvalues of a perturbed Gaussian matrix, as defined in \eqref{eq:def-perturbed-G}.
For this we first derive an exact formula for the density in Proposition \ref{prop:density}, and subsequently show in Lemma \ref{lem:diag_negl}, that it contains negligible parts, namely those involving the diagonal elements of $UDU^*$. 

\begin{prop} \label{prop:density}
	Let $N \in \N^*$. Let, for a vector $\bm{\lambda} = (\lambda_1, \dots, \lambda_N)$, $D_{\bm{\lambda}}$ be the diagonal matrix with those entries on the diagonal. Let $X$ be a $N \times N$ perturbed Gaussian matrix (recall \eqref{eq:def-perturbed-G}). Let $U$ be a $N \times N$ unitary matrix distributed according to the Haar measure. The density of the eigenvalues $(\lambda_1, \dots, \lambda_N)$, of the matrix $X$ is
	\begin{align*}
	\frac{1}{Z_{N, s}}
& \prod_{i < j} (\lambda_i-\lambda_j)^2
	 \ee^{- \frac{N}{2 (1-s^2)} \sum_i \lambda_i^2 } \\
	 & \cdot \E_U \left [
	 \prod_{i < j} \ee^{\Lambda_{12} \Bigl( \frac{s}{1-s^2}, 2\sqrt{N}\Re (UD_{\bm{\lambda}}U^*)_{ij} \Bigr) } \prod_i \ee^{\Lambda_{11} \left ( \frac{s}{1-s^2} , \sqrt{N} (U D_{\bm{\lambda}} U^*)_{ii} \right ) }
	  \right ] 
	\end{align*}
where 
\begin{equation}
    Z_{N, s} = 	(4\pi)^{N/2} \Bigl(\frac{1 - s^2}{N}\Bigr)^{N^2/2} \prod_{k = 1}^{N}\Gamma(k).
\end{equation} and 
\begin{equation}
\Lambda_{ij}(x,t) = \ln \E \left[ \exp(x t w_{ij} - \frac{1}{2^{\delta_{ij}}}\frac{-1+ \sqrt{1+4x^2}}{2} w_{ij}^2) \right].
\end{equation} 
\end{prop}

\begin{proof}
Let $f \colon \Hermitian(N) \to \R$ be bounded and continuous, and only depend on the eigenvalues of the matrix we apply it to. 
Our goal is to find the density of the eigenvalues $\bm{\lambda} = (\lambda_1, \dots, \lambda_N)$ of the matrix $X = \sqrt{1-s^2} G + s W,$ against the product Lebesgue measure $\dd\bm{\lambda} = \prod_{i=1}^N \dd\lambda_i$. We denote this density by $\phi(\bm{\lambda})$. It satisfies $\E[ f(X)] = \int_{\mathbb{R}^N} f(D_{\bm{\lambda}}) \phi(\bm{\lambda}) \dd\bm{\lambda} $.

We write $\intG$ for the matrix of variables we use in our integration for the Gaussian matrix, and when we write $\dd \intG$, we mean the integral with respect the Lebesgue measure applied to all variables of the matrix (up to symmetry). Similarly $\intW$ denotes matrix of variables we use for the perturbing part, and $\intX$ for the perturbed matrix. We denote the distribution of the matrix $W$ by $\mu$.

We start by using that $G$ is a standard GUE matrix, which allows us to write 
	\begin{equation*}
	\E \left [ f( X ) \right ] 
	  = \frac{N^{\frac{N^2}{2}}}{\pi^{\frac{N^2}{2}} 2^{\frac{N}{2}}} 
	 \int_{\SymmetricM(N)} \int_{\Hermitian(N)} 
     f \left ( \sqrt{1-s^2} \intG + s \intW \right ) 
	\prod_{i < j} \ee^{-N \frac{ \Tr \intG \intG^*}{2}}
	 \dd\intG \dd\mu(\intW).
	 \end{equation*}
	 
	 Now a change of variables $\intG = \frac{1}{\sqrt{1-s^2}} \left (\intX - s \intW \right )$, adds a constant factor of $(1-s^2)^{-\frac{N^2}{2}}$, and lets us rewrite the exponent in the following way:
\begin{equation*}
	\Tr \intG \intG^*
	= 
	   \frac{1}{1-s^2}  \left ( \Tr (\intX \intX^*) 
	 + s^2  \Tr(\intW \intW^*)
	 - 2 s \Tr(\intX \intW^*)\right ),
\end{equation*}
where we used that $\Tr(\intX \intW^*) = \Tr(\intW \intX^*),$ when $\intW$ is symmetric and $\intX$ is Hermitian.

Thus, Fubini's theorem gives that the density of the matrix $X$ with respect to the Lebesgue measure is, ignoring constant factors,
\begin{equation*} 
	\phi(\intX) = \ee^ {-N \frac{1}{2 (1-s^2)} \Tr ( \intX \intX^*) } 
	\E_W \left [ \ee^{- N \frac{s^2}{2 (1-s^2)} \Tr ( W W^*) 
	+ N \frac{s}{ 1-s^2} \Tr ( \intX W^*)  } \right ].
\end{equation*}

Since we want the density of the eigenvalues, rather than the density of the matrix entries,  we consider the expression above as a function of the matrix $X$, where the entries of $X$ have the Lebesgue measure.

 We now use that $f(\intX) = f(\intV \intX \intV^*)$ for any unitary matrix $\intV$ when $f$ only depends on the eigenvalues of $\intX$. In particular we can take $\intV$ to have the Haar measure on $\Unit(N)$, which we denote by $h$. By introducing such a matrix $\intV$ and then doing a change of variables $\intY = \intV \intX \intV^*$, and using that conjugation by unitary matrices has a Jacobian determinant that is equal to 1, we can rewrite our integral as follows:
\begin{align*}
    & \E[f(X)] = 
	 \int_{\SymmetricM(N)} \int_{\Hermitian(N)} 
     f(X)
	 \ee^{- \frac{N}{2 (1-s^2)} \left ( \Tr \intX \intX^*
	 + s^2  \Tr \intW \intW^*
	 - 2 s \Tr \intX \intW^* \right )
	 } \dd\intX \dd\mu(\intW) \\
    & = 
     \int_{\Hermitian(N)} \int_{\Unit(N)} \int_{\SymmetricM(N)} 
     f( \intY )
	 \ee^{- \frac{N}{2 (1-s^2)} \left ( \Tr \intY \intY^* 
	 + s^2 \Tr \intW \intW^*
	 -2 s \Tr \intV^* \intY \intV \intW^* \right )
	 }  \dd\mu( \intW ) \dd h(\intV) \dd \intY.
\end{align*} 

In order to diagonalize $Y$, we need to make sure that the expression we are integrating only depends on the eigenvalues of $\intY.$ All that needs to be checked is that
\begin{equation}
\int \ee^{ \frac{N s }{ 1-s^2 }  \Tr( \intV^* \intY \intV \intW^* ) } d h(\intV)
\end{equation}
does not depend on the eigenvectors of $\intY$. Since for any unitary matrix $\intU$, $\intU \intV$ is Haar distributed when $\intV$ is Haar distributed, the above expression does not change when we replace $\intY$ by $\intU^* \intY \intU$ for any unitary matrix $\intU$, which is equivalent to saying that the expression only depends on the eigenvalues of $\intY$.

We can now apply Proposition 4.1.1 from \cite{AndersonGZ2009}, with 
$$ 
\Phi ( \intY ) 
=
\int_{\Unit(N)} \int_{\SymmetricM(N)} f ( \intY )
	 \ee^{- \frac{N}{2 (1-s^2)} \left ( \Tr (\intY \intY^*) 
	 + s^2 \Tr(\intW \intW^*)
	 -2 s \Tr( \intV^* \intY \intV \intW^*) \right )} d\mu(\intW) d h(\intV). 
$$
This tells us that by doing the change of variables from $\intY$ to $(\bm{\lambda}, \intU)$, i.e.\ by diagonalizing $\intY$ as $\intU D_\lambda \intU^*$, we introduce the constant $ \frac{1}{(2\pi)^N N!}\prod_{k=1}^N  \frac{(2 \pi)^{k}}{\Gamma (k)} = \frac{(2 \pi)^{\binom{N}{2}}}{N!}\prod_{k=1}^N  \frac{1}{\Gamma (k)} $ (see Proposition 4.1.14 in \cite{AndersonGZ2009}), and a Vandermonde determinant. Putting together everything we did so far, and defining $$Z_{N,s} := \frac{\pi^{\frac{N}{2}} 2^{N} (1-s^2)^{\frac{N^2}{2}}}{N^{\frac{N^2}{2}}}
	 \prod_{k=1}^N  \Gamma (k),$$ we get that 
 \begin{align}
 \E[f&(X)] = 
	 \frac{1}{Z_{N,s}}
    \int_{\R^N} 
	 f(\bm{\lambda})
	 \prod_{i<j} ( \lambda_i - \lambda_j)^2
	 \ee^{- \frac{N}{2 (1-s^2)} \Tr( \intU D_\lambda \intU^* \intU D_\lambda \intU^* ) } \nonumber \\
	 & \qquad \cdot
  \int_{\Unit(N)}
	 \int_{\Hermitian(N)}
	 \ee^{
	 - \frac{N s^2}{2(1-s^2)} \Tr(\intW \intW^*)
	 + \frac{N s }{1-s^2} \Tr(\intW^* \intV^* \intU D_{\bm{\lambda}} \intU^* \intV) 
	 } \dd \mu(\intW)  \dd h(\intV) \dd\bm{\lambda} \nonumber \\
	 & = 
     \frac{1}{Z_{N,s}}
	 \int_{\R^N} f(\bm{\lambda})
	 \prod_{i<j} ( \lambda_i - \lambda_j)^2
	 \ee^{- \frac{N}{2 (1-s^2)} \sum_i \lambda_i^2 } \nonumber \\
	 & \quad
     \cdot
  \int_{\Unit(N)}
	 \int_{\Hermitian(N)}
	 \ee^{
	 - \frac{N s^2}{2(1-s^2)} \Tr(\intW \intW^*)
	 + \frac{N s }{1-s^2} \Tr(\intW^* \intU D_{\bm{\lambda}} \intU^*)
	 } \dd\mu(\intW)  \dd h(\intU) \dd \bm{\lambda}, \label{eq:density_all}
 \end{align}
where we used that $\intV^* \intU$ is again Haar distributed.
We can now rewrite the terms that depends on $\intW$:
$$\Tr(\intW^* \intU D_\lambda \intU^*)
= 2\sum_{i < j} \intW_{ij} \Re (\intU D_{\bm{\lambda}} \intU^*)_{ji} \big ) 
+ \sum_i \intW_{ii} (\intU D_\lambda \intU^*)_{ii},$$ and 
$$\Tr(\intW^* \intW) = \frac{2}{N} \sum_{i < j} w_{ij}^2 + \sum_{i} w_{ii}^2.$$ 
Recall now that all entries of $W$ are independent and that $W_{ij} = \frac{w_{ij}}{\sqrt{N}},$ with $w_{ij}$ having distribution $\nu_{12}$ when $i \neq j$ and $\nu_{11},$ when $i=j$. 
\begin{align}
\E_W \Bigl[ &\ee^{- \frac{N s^2}{ 2 (1-s^2) } \Tr(W W^*)
	 + \frac{N s}{1-s^2} \Tr(W^* \intU D_{\bm{\lambda}} \intU^*)
	 } \Bigr] \nonumber
	 \\
& = \prod_{i\leq j} \E_{w_{ij}} \left [ \ee^{\frac{2^{1 - \delta_{ij}}s}{1-s^2} \sqrt{N} \Re(U D_{\bm{\lambda}} U^*)_{ij}w_{ij} - 2^{-\delta_{ij}}\frac{s^2}{1-s^2} w_{ij}^2 } \right ] \nonumber \\
& = 
\prod_{i<j} \ee^{\Lambda_{ij} \left ( \frac{s}{1-s^2}, 2\sqrt{N} \Re(U D_{\bm{\lambda}} U^*)_{ij} \right )}
\prod_{i} \ee^{\Lambda_{ii} \left ( \frac{s}{1-s^2},  \sqrt{N} ( U D_{\bm{\lambda}} U*)_{ii} \right )} \label{eq:density_r},
\end{align}
where 
\begin{equation*}
\Lambda_{ij}(x,t) = \ln \E \left [ \ee^{ x t w_{ij} - \frac{1}{2^{\delta_{ij}}}\frac{-1+ \sqrt{1+4x^2}}{2} w_{ij}^2 } \right ].
\end{equation*}
Here we rely on the fact that if $y = \frac{\pert}{1-\pert^2}$, then $\frac{-1+ \sqrt{1+ 4y^2}}{2} = \frac{\pert^2}{1-\pert^2}.$
Combining equations \eqref{eq:density_all} and \eqref{eq:density_r} gives the desired density.
\end{proof}

The rest of this article is focused on analyzing the unknown part of the density, i.e.\ $\E_U \Bigl[ \ee^{\VPot(U) + \DPot(U)} \Bigr]$, where $U$ is Haar distributed, $(D_N)$ is a sequence of deterministic matrices with $D_N$ of size $N \times N$, and 
\begin{align*}
    \DPot(U) &\coloneq \sum_i \Lambda_{11} \Bigl(\frac{s}{1-s^2}, \sqrt{N} (U D_N U^*)_{ii} \Bigr)\\
    \VPot(U) &\coloneq \sum_{i<j} \Lambda_{12}\Bigl( \frac{s}{1-s^2}, 2\sqrt{N} \Re(U D_N U^*)_{ij}\Bigr).
\end{align*}

We start by showing that $\DPot(U)$, which is the contribution of the diagonal terms, is negligible given our assumptions \ref{ass:subG} on $\Lambda$:
\begin{lemma} \label{lem:diag_negl}
Let $\Lap_{11}$ satisfy Assumptions \ref{ass:subG}, then 
\begin{equation*}
    \frac{1 }{N^2} \ln \E_U \Bigl[ \ee^{ \VPot(U) + \DPot(U) } \Bigr] 
    =\frac{1}{N^2}\ln\E_U  \Bigl[ \ee^{ \VPot(U) } \Bigr]  + o_N\Bigl(1 + \frac{1}{N}\Tr D_N^2\Bigr).
\end{equation*}
\end{lemma}
\begin{proof}
Write $Y_{ii} = (U D_N U^*)_{ii}$ for all $1 \leq i \leq N$ and set $x = \frac{s}{1-s^2}$.
Because of Assumptions \ref{ass:subG}, for every $\epsilon > 0$ there exists $M > 0$ such that if $|t| \geq M$ then $|\Lambda_{11}(x, t)| \leq \epsilon t^2$. Hence, we get for such a $\epsilon$ and $M$ that
\begin{equation*}
    |\DPot(U)| \leq \sum_{i = 1}^{N} \left | \Lambda_{11}(x, \sqrt{N}Y_{ii}) \right |
    = \sum_{\substack{1 \leq i \leq N\\|Y_{ii}| < M/\sqrt{N}}}\Lambda_{11}(x, \sqrt{N}Y_{ii}) + \epsilon N\sum_{\substack{1 \leq i \leq N\\|Y_{ii}| \geq M/\sqrt{N}}}Y_{ii}^2.
\end{equation*}
Using that $\sum_i Y_{ii}^2 \leq \Tr D_N^2$, we get that
\begin{equation*}
    |\DPot(U)| 
    \leq N \max_{t \in [-M, M]}\Lambda_{11}(x, t) + \epsilon N^2 \tr D_N^2 \leq \epsilon N^2\Bigl(\tr D_N^2 + \frac{1}{N\epsilon}\max_{t \in [-M, M]}\Lambda_{11}(x, t)\Bigr).
\end{equation*}
Hence, there exists $N_0 \geq 1$ such that for any $N \geq N_0$, 
\begin{equation*}
    |\DPot(U)| \leq \epsilon N^2(1 + \tr D_N^2).
\end{equation*}
This shows the result.
\end{proof}

We can now finish the proof of Proposition \ref{prop:dens_light}.
Noticing that $ \ln \E_{U} \left [ \ee^{\VPot(U)}\right ] = N^2 F_N \left (\frac{s}{1-s^2}, \Lambda_{12}, D_{\bm{\lambda}} \right)$, and combining Proposition \ref{prop:density} with \ref{lem:diag_negl}, implies the expression in Proposition \ref{prop:dens_light}.

In the sequel, we analyze $\ln\E_{U} \left [ \ee^{\VPot(U)} \right ]$ with $\varepsilon = \frac{s}{1 - s^2}$. This will lead us to the proof of Theorem \ref{thm:formal-exp} in Section \ref{sec:proof-theor-refthm}.
We finish this section by stating the following Lemma, which  shows that $\Lambda = \Lambda_{12}$ satisfies the hypotheses of Theorem \ref{thm:formal-exp}.
\begin{lemma}\label{lem:prop-Lambda}
    If the distribution of $w_{12}$ is symmetric, then for all $k \geq 1$, $t \mapsto \partial^k_1\Lambda_{12}(0, t)$ is an even polynomial of degree at most $k$.
\end{lemma}
\begin{proof}
    We write $\Lambda = \Lambda_{12}$. Since $\Lambda(0,t) = 0$, it suffices to prove the result for $h(x, t) = \exp(\Lambda(x, t))$. Indeed, the Faà di Bruno formula then yields
    \begin{equation*}
        \partial_1^k\vert_{x = 0} \Lambda(x, t)
        = \sum_{\Pi \in \Part_k}(-1)^{\# \Pi}(\# \Pi - 1)! \prod_{B \in \Pi} \partial_1^{\# B}\vert_{x = 0}h(x, t).
    \end{equation*}
    Now, if for all $k \geq 1$, $t \mapsto \partial_1^{k}\vert_{x = 0}h(x, t)$ is an even polynomial of degree at most $k$ then it is the case for $\partial^k_1\vert_{x = 0}\Lambda$.

    Using the Faà di Bruno formula again, we have
    \begin{equation*}
        \partial_1^k\vert_{x = 0} h(x, t)
        = \sum_{\Pi \in \Part_k}\E\Bigl[ \prod_{B \in \Pi} \partial_x^{\# B}\Bigl( xtw_{12} - f(x)w_{12}^2 \Bigr) \Bigr].
    \end{equation*}
    From this expression, it is clear that the degree of $t$ in a summand is the number of blocks of size $1$ in $\Pi$. This shows that the degree is at most $k$. The fact that the polynomial is even can be seen from the fact that any summand with an odd degree is multiplied by an odd power of $w_{12}$. The fact that the odd moments of $w_{12}$ vanish allows us to conclude.
\end{proof}
\section{Cumulants of \texorpdfstring{$\Lambda$}{L}}
\label{sec:cumulants-lambda}

To prove Theorem \ref{thm:formal-exp}, we start by computing the derivatives of
$F_{N}$ with respect to $\varepsilon$ and relating them to the cumulants of the
entries of $U D_{N} U^{*}$ where $U$ is Haar-distributed. To state a
first intermediary result, we introduce some notation. Given
$l \in \N^{*}$ and $\bm{k} \in (\N^{*})^{l}$, we set
$|\bm{k}| = \sum_{p=1}^{l}k_{p}$ and introduce the partition
\begin{equation*}
 [\bm{k}] = \Biggl\{ \Bigl\{\sum_{i=1}^{p-1}k_{i} + 1, \ldots, \sum_{i=1}^{p-1}k_{i} + k_{p}\Bigr\} \colon p \in [l] \Biggr\}.
\end{equation*}
When no confusion is possible, we abuse notation and write simply $k = |\bm{k}|$.

\begin{prop}\label{prop:full-derivative-free-energy}
  Let $k \in \N^*$, $(D_{N})$ be a sequence of $N \times N$ matrix whose empirical eigenvalue distributions have bounded support, and $\Lambda\colon \Real^2 \to \Real$ be such that $\Lambda(0, \cdot) = 0$ and for all $n \geq 1$, $\partial_1^n\Lambda(0, \cdot)$ is an even polynomial of degree at most $n$. We have
  \begin{equation*}
    \frac{\partial^{k}}{\partial \varepsilon^{k}} F_{N}( \varepsilon, \Lambda, D_{N})\vert_{\varepsilon = 0}
    = \frac{a_{k, 0}}{2} + \sum_{l \geq 1} \frac{k!}{l!}\sum_{\substack{\bm{k} \in (\N^{*})^{l}\\|\bm{k}| = k}}\sum_{\substack{\bm{k'} \in (2\N^*)^l\\\forall p, k'_p \leq k_p}}\Biggl(\prod_{p=1}^l\frac{a_{k_p, k'_p}}{k_p!k'_p!}\Biggr)N^{k'/2 - 2} \kappa_{l}(\bm{k'}),
  \end{equation*}
  where $a_{ij} = \partial_1^{i}\partial_2^{j}\Lambda(0, 0)$ and 
  \begin{equation*}\label{eq:product-cumulants}
    \kappa_{l}(\bm{k}) =
    \sum_{\substack{B, W \in \Part_{k} \\ {[\bm{k}]} \preceq B \\ {[\bm{k}]}\vee W = 1_{k}}}\sum_{\substack{i, j \colon [k] \to [N] \\ \ker (i, j) = B\\i < j}}
    N^{2\# W - k}\sum_{\substack{\rho \in \Sym_{k}\\0_{\rho} \preceq W}}\tr_{\rho}(\bm{A}^{(i, j)})\Bigl(\prod_{w \in W}\fcum_{\rho\vert_w}(\hat{\mu}_{D_{N}}) + \order{\frac{1}{N^2}}\Bigr)
  \end{equation*}
  in which we used the notation $A(i,j) = E(i,j) + E(j,i)$ and
  \begin{equation*}
    \bm{A}(i,j) = \Biggl(A\Bigl(i(1),j(1)\Bigr), \ldots, A\Bigl(i(k),j(k)\Bigr)\Biggr)
  \end{equation*}
\end{prop}

The proof of Proposition \ref{prop:full-derivative-free-energy} relies
on Lemma \ref{lem:derivative-free-energy} below, and on Lemma \ref{lem:cumulant-Wg} given in Section \ref{sec:weingarten}.
\begin{lemma}\label{lem:derivative-free-energy}
  Let $N, k \geq 1$, and $D_{N}$ be a $N \times N$ matrix. Set
  $Y = UD_{N}U^{*} + (UD_{N}U^{*})^{\trans}$, where $U$ is a
  Haar-distributed unitary matrix. We have
  \begin{equation*}
    \frac{1}{k!}\frac{\partial^{k}}{\partial \varepsilon^{k}} F_{N}(0, \Lambda, D_{N})
    = \frac{1}{N^2}\sum_{l \geq 1} \frac{1}{l!}\sum_{\substack{\bm{k} \in (\N^{*})^{l}\\|\bm{k}| = k}} \kappa_{l}\Biggl(\bigotimes_{p=1}^{l}\Bigl(\sum_{i < j} \frac{1}{k_{p}!}\partial_1^{k_{p}}\Lambda(0, Y_{ij})\Bigr)\Biggr).
  \end{equation*}
\end{lemma}
\begin{proof}
    The Faà di Bruno formula yields
    \begin{equation*}
      \frac{\partial^{k}}{\partial \varepsilon^{k}} F_{N}(0, \Lambda, D_{N})
      = \frac{1}{N^{2}}\sum_{\Pi \in \Part_{k}}\mu(\Pi, 1_{k}) \prod_{S \in \Pi} \frac{\partial^{\# S}}{\partial \varepsilon^{\# S}}\vert_{\varepsilon = 0} \E\Bigl[ \ee^{\sum_{i < j} \Lambda(\varepsilon, \sqrt{N} Y_{ij})} \Bigr].
    \end{equation*}
    We use the Faà di Bruno formula a second time to get
    \begin{equation*}
            \frac{\partial^{l}}{\partial \varepsilon^{l}}\vert_{\varepsilon = 0} \E\Bigl[ \ee^{\sum_{i < j} \Lambda(\varepsilon, \sqrt{N} Y_{ij})} \Bigr]
            = \E\Bigl[ \sum_{\Pi' \in \Part_{l}} \prod_{S' \in \Pi'}\Bigl(\sum_{i < j}\partial_{1}^{\# S'}\Lambda(0, \sqrt{N}Y_{ij})\Bigr) \Bigr].
    \end{equation*}
    Putting the two equations together, we end up with
    \begin{equation*}
      \frac{\partial^{k}}{\partial \varepsilon^{k}} F_{N}(0, \Lambda, D_{N})
      = \frac{1}{N^2}\sum_{\Pi \in \Part_{k}}\mu(\Pi, 1_{k}) \sum_{\substack{\Pi' \in \Part_{k}\\\Pi' \preceq \Pi}} \prod_{S \in \Pi} \E\Bigl[ \prod_{S' \in \Pi'\vert_{S}}\sum_{i < j} \partial_1^{\# S'}\Lambda(0, \sqrt{N} Y_{ij}) \Bigr].
    \end{equation*}

    Now, we can exchange the two sums, see $\Pi$ as being a partition of
    $\Pi'$, and use the alternative definition of the cumulants given in Lemma \ref{lem:cumulant-Moebius}:
    \begin{equation*}
      \begin{split}
        \frac{\partial^{k}}{\partial \varepsilon^{k}} F_{N}(0, \Lambda, D_{N})
        &= \frac{1}{N^2}\sum_{\Pi' \in \Part_{k}}\sum_{\Pi \in \Part(\Pi')}\mu(\Pi, 1_{\Pi'})  \prod_{S \in \Pi} \E\Bigl[ \prod_{S' \in S}\sum_{i < j} \partial_1^{\# S'}\Lambda(0, \sqrt{N}Y_{ij}) \Bigr]\\
        &= \frac{1}{N^2}\sum_{\Pi' \in \Part_{k}} \kappa_{\# \Pi'}\Bigl(\bigotimes_{S'\in \Pi'}\sum_{i < j} \partial_1^{\# S'}\Lambda(0, \sqrt{N}Y_{ij})\Bigr).
      \end{split}
    \end{equation*}
    Notice that the summands in the second line of the above expression
    only depend on the sizes of the blocks of $\Pi'$. We may thus replace
    the sum on $\Pi'$ by a sum on the number $l$ of blocks and the sizes
    $\bm{k} \in (\N^{*})^{l}$ of the blocks. To do so, introduce the
    mapping
    \begin{equation*}
      f_{l} \colon \begin{cases}
        \{ \Pi' \in \Part_{k} \colon \# \Pi' = l\} &\to \{\bm{k} \in (\N^{*})^{l} \colon |\bm{k}| = k\}\\
        \Pi' = \{S_{1}, \ldots, S_{l} \colon \forall i, \min S_{i} < \min S_{i+1}\} &\mapsto (\# S_{1}, \ldots, \# S_{l}).
      \end{cases}
    \end{equation*}
    Note that the ordering of the blocks on the left side ensures that the
    mapping is well-defined. Given $\bm{k} \in (\N^{*})^{l}$ and $k = \sum_i k_i$, there are
    \begin{equation*}
      \frac{k!}{k_{1}! \cdots k_{l}!}
    \end{equation*}
    ways to choose $l$ blocks labeled from $1$ to $l$, and an additional
    $1/l!$ factor to get the blocks ordered in the way specified in the
    definition of $f_{l}$. This combinatorial argument gives the result.
\end{proof}

The remainder of this section is devoted to proving Proposition \ref{prop:full-derivative-free-energy},
and then analyzing the different terms appearing in the expression
of $\kappa_{l}(\bm{k})$. 

Notice that as long as the traces of $D$ are of order $\order{N}$,
$\fcum_{\rho}(\hat{\mu}_D)$ in
\eqref{eq:product-cumulants} is of constant order. Once Proposition \ref{prop:full-derivative-free-energy} is proved, our aim in the remaining sections
will be to understand the leading contribution in $N$ of this expression, that is,  the leading
order in $N$ of $N^{2\# W - k}\tr_{\rho}(\bm{A}^{(i, j)})$ given the
combinatorial data $(B, W, \rho, (i, j))$.
The partitions $W, B$ and $0_{\rho}$ will be studied in terms of
partition-graphs, introduced below in Section \ref{sec:partition-graphs}. The sum
over index functions $i$ and $j$ will also be encapsulated in a
different notion of graph described in Section
\ref{sec:graph-indices}. The subtle interplay between the function
$i, j$ and the permutation $\rho$ will be handled using the notion of \emph{loop-graphs} defined in Definition
\ref{def:combinatorial-couple} and studied in Section \ref{sec:char-lead-comb}.

\subsection{A consequence of Weingarten calculus and the proof of Proposition \ref{prop:full-derivative-free-energy}}
\label{sec:weingarten}

The proof of Proposition \ref{prop:full-derivative-free-energy} relies on the following Lemma. Recall that $Y = (UDU^*) + (UDU^*)^{\trans},$ and that $\fcum_\rho$ denotes the free cumulants, as defined in Section \ref{sec:free-cumulants}.
\begin{lemma}\label{lem:cumulant-Wg}
  Let $l, N \in \N^*$ and $\bm{k} \in (\N^*)^{l}$. We set
  \begin{equation}
      \kappa_{l}(\bm{k}) = \kappa_{l}\Biggl(\bigotimes_{p= 1}^{l} \Bigl(\sum_{i < j} Y_{ij}^{k_p}\Bigr)\Biggr),
  \end{equation}
  where the right hand side is a $l$-th joint cumulant with $U$ a unitary Haar-distributed $N \times N$ matrix. We have
  \begin{equation*}
      \kappa_{l}(\bm{k})
      = \sum_{\substack{B, W \in \Part_{k} \\ {[\bm{k}]} \preceq B \\ {[\bm{k}]}\vee W = 1_{k}}}\sum_{\substack{i, j \colon [k] \to [N] \\ \ker (i, j) = B\\i < j}}
    N^{2\# W - k}\sum_{\substack{\rho \in \Sym_{k}\\0_{\rho} \preceq W}}\tr_{\rho}(\bm{A}^{(i, j)})\Bigl(\prod_{w \in W}\fcum_{\rho\vert_w}(\hat{\mu}_{D_{N}}) + \order{N^{-2}}\Bigr).
  \end{equation*}
\end{lemma}

\begin{proof}[Proof of Proposition \ref{prop:full-derivative-free-energy}]
    Write $a_{i,j} = \partial^i_1\partial^j_2\Lambda(0, 0)$. We start by noticing that 
    \begin{equation*}
        \kappa_l\Bigl(\bigotimes_{p=1}^{l} \sum_{i < j}\partial^{k_p}_1 \Lambda(0, \sqrt{N} Y_{ij})\Bigr)
        = \sum_{\substack{\bm{k'} \in \N^l\\\forall p, k'_p \leq k_p}}\Biggl(\prod_{p=1}^l\frac{a_{k_p,k'_p}}{k_p!k'_p!}\Biggr)N^{|\bm{k'}|/2}\kappa_l(\bm{k'}).
    \end{equation*}
  Using first Lemma \ref{lem:derivative-free-energy} and putting aside the term $|\bm{k'}| = 0$, we get that
  \begin{equation*}
    \frac{1}{k!}\frac{\partial^{k}}{\partial \varepsilon^{k}} F_{N}(0, \Lambda, D_{N})
    = \frac{a_{k, 0}}{2 \cdot k!} + \sum_{l \geq 1} \frac{1}{l!}\sum_{\substack{\bm{k} \in (\N^{*})^{l}\\\sum_{i}k_{i} = k}}\sum_{\substack{\bm{k'} \in (2\N^*)^l\\\forall p, k'_p \leq k_p}}\Biggl(\prod_{p=1}^l\frac{a_{k_p,k'_p}}{k_p!k'_p!}\Biggr)N^{|\bm{k'}|/2-2}\kappa_{l}(\bm{k'}).
  \end{equation*}
  Notice that we could restrict the sum to even $\bm{k'}$ since $\partial_1^n\Lambda(0, \cdot)$ is an even polynomial for all $n \geq 1$.
  The expression of $\kappa_l(\bm{k})$ provided by Lemma \ref{lem:cumulant-Wg} immediately allows to conclude.
\end{proof}

We can now turn to the proof of Lemma \ref{lem:cumulant-Wg}. It will rely on the notion of Weingarten calculus introduced in Section \ref{sec:weingarten-calculus} and on the Leonov-Shiryaev formula, Proposition \ref{prop:cumulants-simple-produit}.
\begin{proof}[Proof of Lemma \ref{lem:cumulant-Wg}]
  Let $\bm{k} \in (\N^*)^l$ and write $k = |\bm{k}|$. By expanding the definitions, we get
  \begin{equation*}
          \kappa_{l}(\bm{k})
          = \kappa_{l}\Biggl(\bigotimes_{p= 1}^{l} \Bigl(\sum_{i < j} Y_{ij}^{k_p}\Bigr)\Biggr)
          = \sum_{\substack{i_1 < j_1 \\ \dots \\ i_l < j_l}} \kappa_l \left ( \bigotimes_{p=1}^l Y_{i_p j_p}^{k_p} \right )
          = \sum_{\substack{i, j \colon [l] \to [N]\\i < j}} \kappa_l\Bigl(\bigotimes_{p= 1}^{l} Y^{k_p}_{i(p)j(p)}\Bigr).
  \end{equation*}
  We can then replace the sum over $i,j \colon [l] \to [N]$ by a sum over functions $i,j \colon [k] \to [N]$ that satisfy $\Ker i, \Ker j \preceq [\bm{k}]$. Together with Proposition \ref{prop:cumulants-simple-produit}, this yields
  \begin{equation}\label{eq:kappa-before-Wg}
      \kappa_{l}(\bm{k})
      = \sum_{\substack{i, j \colon [k] \to [N]\\i < j\\\Ker i, \Ker j \preceq {[\bm{k}]}}}\sum_{\substack{W \in \Part_k\\W \vee [\bm{k}] = 1_k}} \prod_{w \in W} \kappa_{\# w}\Bigl(\bigotimes_{p \in w} Y_{i(p)j(p)}\Bigr).
  \end{equation}
  Since $Y_{ij} = \Tr\Bigl(A(i,j)U D_{N} U^{*}\Bigr)$, we are ready to use Proposition \ref{prop:simple-cumulant} with
  \begin{equation*}
      \bm{A}_w = \Biggl(A\Bigl(i(p_1), j(p_1) \Bigr), \ldots, A\Bigl(i(p_{\# w}), j(p_{\# w}) \Bigr)\Biggr) 
      \quad \text{ and } \quad 
      \bm{B}_w = \underbrace{(D_N, \ldots, D_N)}_{\#w \text{ times}},
  \end{equation*}
  where $w = \{ p_1, \ldots, p_{\# w} \}$. We get
  \begin{equation*}
  \begin{split}
    \kappa_{\# w} \Biggl( \bigotimes_{p \in w}&\Tr A\Bigl(i(p),j(p)\Bigr) U D_N U^{*}  \Biggr)\\
    &= N^{2-\# w}\sum_{\sigma, \rho \in \Sym_{\# w}}\tr_{\rho}(\bm{A}_w)\tr_{\sigma}( \bm{B}_w )(-1)^{\# \sigma + \# \rho}\hurwitz_{0}(\rho, \sigma) + \order{N^{-\# w}}.  
  \end{split}
  \end{equation*}
  Taking product over blocks of $W$, we have
  \begin{equation*}
  \begin{split}
    \prod_{w \in W}&\kappa_{\# w} \Biggl(\bigotimes_{p\in w}\Tr A\Bigl(i(p),j(p)\Bigr) U D_N U^{*}  \Biggr)\\
    &= N^{2 \# W - k}\sum_{\substack{\sigma, \rho \in \Sym_{k}\\0_\rho \vee 0_\sigma \preceq W}}\tr_{\rho}(\bm{A}_{[k]})\tr_{\sigma}(\bm{B}_{[k]})(-1)^{\# \sigma + \# \rho}\Bigl(\hurwitz_{0}(\sigma, \rho) + \order{N^{-2}}\Bigr). 
  \end{split}
  \end{equation*}

  Notice that the condition $0_\rho \vee 0_\sigma \preceq W$ appears when exchanging the product over $w \in W$ and the sum over $\rho$ and $\sigma$. Since $\rho$ and $\sigma$ are constructed from permutations of each block, they can only permute elements that are in the same block of $W$. Using the notion of higher order free cumulant (see Section \ref{sec:free-cumulants}), we get
  \begin{equation*}
  \begin{split}
      \prod_{w \in W}\kappa_{\# w} \Biggl( \bigotimes_{p\in w}\Tr A\Bigl(i(p),j(p)\Bigr) &U D_N U^{*}  \Biggr)\\
    &= N^{2 \# W - k}\sum_{\substack{\rho \in \Sym_{k}\\0_\rho \preceq W}}\tr_{\rho}(\bm{A})\Bigl(\fcum_{\rho}(\hat{\mu}_{D_N}) + \order{N^{-2}}\Bigr). 
  \end{split}
  \end{equation*}
  Putting this in \eqref{eq:kappa-before-Wg}, and introducing the notation $B = \Ker(i,j)$, we get the result.
\end{proof}

\subsection{The graph of indices}
\label{sec:graph-indices}

Let us now consider the sum on $(i, j)$ in the expression for the
cumulant in Proposition \ref{prop:full-derivative-free-energy}. Having fixed $B$, $W$, and $\rho$,
we consider
\begin{equation*}
  \sum_{\substack{i, j \colon [k] \to [N]\\ \ker (i, j) = B\\ i < j}}\tr_{\rho}(\bm{A}^{(i, j)}).
\end{equation*}

For many choices of functions $(i, j)$, the trace
$\tr_{\rho}(\bm{A}^{(i, j)})$ is zero. There is a condition relating
$(i, j)$ and $\rho$ for this to be nonzero. To describe this condition, we use the language of graphs. This will allow us to transform the sum over index functions into a sum over graphs, where each summand is multiplied with the number of ways to label the vertices of the corresponding graph. To introduce the discussion, we state a lemma relating the trace to the counting of some families of integers, which we will interpret later as paths of a certain kind. 

\begin{lemma}\label{lem:num-path-graph-indices}
Let $i_1 < j_1, \dots, i_p< j_p$, then
\begin{equation*}
     \Tr \Bigl(A(i_1, j_1) \dots A(i_p, j_p) \Bigr)
     = \# \Bigl\{(h_q)_{1 \leq q \leq p} \colon \forall 1 \leq q \leq p, \{i_q,j_q\} = \{h_q, h_{q+1}\} \Bigr\},
\end{equation*}
where we use the convention $h_{p+1} = h_1$.
\end{lemma}
\begin{proof}
    Recall that $A(i,j) = E(i,j) + E(j,i)$. By expanding the product of matrices, we get
    \begin{equation*}
        \Tr A(i_1,j_1) \cdots A(i_p,j_p) = \sum_{\substack{(h_q^-, h_q^+)_{1 \leq q \leq p}\\ \forall q, \{i_q, j_q\} = \{h_q^-, h_q^+\}}} \Tr E(h_1^-, h_1^+) \cdots E(h_p^-, h_p^+).
    \end{equation*}
    We see that a summand on the right-hand side is non-zero if and only if $h_q^+ = h_{q+1}^-$ for all $1 \leq q \leq p$. Each such non-zero summand thus correspond to a family $(h_q)_{1 \leq q \leq p}$ such that for all $q$, $\{h_q, h_{q+1}\} = \{ i_q, j_q \}$. This proves the claim.
\end{proof}

\begin{remark}
  Note that there can be at most 2 such sequence: if all indices $(i_q,j_q)$ are equal to $(h_1,h_2)$, then the sequences $(h_1, h_2, h_1, \dots, h_2)$ and $(h_2, h_1, h_2, \dots, h_1)$ satisfy the condition, since in this case $A_{i_q,j_q} A_{i_{q+1},j_{q+1}} = A_{h_1,h_2}$ for all $q$. If there is at least one pair of indices that is different, then there can only be one sequence: when $(i_1, j_1)$ and $(i_2, j_2)$ share only one index, say $i_1 = i_2$, then $A_{i_1,j_1} A_{i_2,j_2}= E_{j_1,j_2}$.
\end{remark}

\begin{definition}[Edge-labelled graph]
    Let $S$ be a finite set and $\Pi \in \Part(S)$. An edge-labelled graph is a graph $\Graph$ (without isolated vertex, loop, or multi-edge) such that each edge $e$ is labelled by a block $p \in \Pi$. We denote the edge $e$ by $e_{\Graph}(p)$. We denote the set of all edge-labelled graphs by $\edG(\Pi)$.
\end{definition}
Note that while the number of edges of the graphs in $\edG(\Pi)$ is fixed, the number of vertices is not, and can vary from $\# \Pi$ to $2\# \Pi$.

For any partition $\Pi \in \Part(S)$ and  edge-labelled graph $\Graph \in \edG(\Pi)$, we can assign one distinct integer from $[N]$ to each vertex of $\Graph$. Given this assignment, we can, for each $h \in S$ such that $h$ is in block $p$ of $\Pi$, set $(i(h),j(h))$ to be the smaller and bigger label of the vertices of the edge $e_\Graph(p)$ respectively. This defines a function
$I = (i, j) \colon S \to [N]^{2}$, $i < j$ with
$\ker I = \Pi$.

Conversely, to $I = (i,j): S^2 \to [N]$ we associate a graph $\Graph_I$ with vertex and edges labelled, defined as follows. It is the graph whose vertex and edge sets are respectively
  \begin{itemize}
    \item $V(\Graph_{I}) = i([k])\cup j([k])$, and
    \item $E(\Graph_{I}) = \left\{ \{v_{1}, v_{2}\} \colon v_{1}, v_{2} \in V(\Graph), (v_{1}, v_{2}) \text{ in the image of } I \right\}$.
  \end{itemize}
Note that since $i < j$ there are exactly $\# \ker (i, j)$ edges in $\Graph_{I}$. By forgetting about the vertex labels and labelling each edge by the corresponding block of $\ker I$ we thus obtain a graph $\Graph \in \edG(\ker I).$

Together these two constructions define a bijection from the set of functions $I = (i,j): S^2 \to [N]$ with $i < j$ to the set of graphs $\edG(\ker I)$ with labelled vertices with distinct labels in $[N]$.

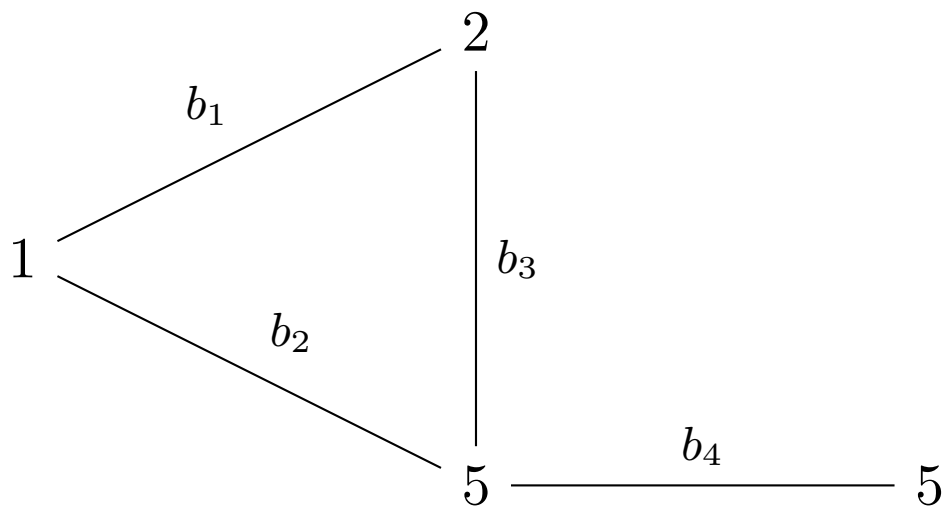
\begin{figure}[ht] 
\centering
\begin{tikzpicture}[
every edge quotes/.style = {auto, font=\footnotesize}
]
	\node (a) at (-4,2) {$1$};
	\node (b) at (-1,3.5) {$2$};
	\node (c) at (-1,0.5) {$5$};
	\node (d) at (2,0.5) {$5$};
	\path
		(a) edge["$b_1$"] (b)
		(a) edge["$b_2$"] (c)
		(b) edge["$b_3$"] (c)
		(c) edge["$b_4$"] (d);
\end{tikzpicture}
\caption{Example of the graph of indices for $i,j:[8] \to [6]$, such that $i(1)= i(2) = i(6) = i(8) = \mf{1}, i(3) = i(4) = 2, i(5) = i(7) = 5$ and $j(1) = j(6) = 2, j(2) = j(3) = j(4) = j(8) = \mf{5}, j(5) = j(7) = 6$. This implies $\ker I$ is the partition $\{ \{1, 6\}, \{2, 8 \}, \{3,4\}, \{5,7\} \}$, the blocks of which we denote by $b_1, b_2, b_3$ and $b_4$ respectively. Note that in general we consider $\Graph$ to have edges that are labelled by blocks of the partition, and no labelled vertices.} 
\label{fig:indices-graph}
\end{figure}

In the case of interest to us, we have $S = [k]$ and $\Pi = \ker (i, j) = B$. Thanks to Lemma \ref{lem:num-path-graph-indices}, we see that the trace $\tr_{\rho}(\bm{A}^{I})$ does not depend on the precise labelling of the graph $\Graph$, and thus that $\tr_{\rho}(\bm{A}^{I}) = \tr_{\rho}(\bm{A}^{I'})$ whenever $\Graph_I = \Graph_{I'} = \Graph$. This allows us to write $\tr_{\rho}(\bm{A}^{\mathcal{G}})$ for all such indexing functions. Moreover we see in the construction that  if we distinguish the vertices, there are
$(N)_{\# V(\Graph)} = N\times (N-1) \times \cdots \times (N-\# V(\Graph)+1)$ indexing
functions $I(\Graph)$ associated to a given graph $\Graph$. Since we do not distinguish the vertices, we must divide this number by the number $\# \Aut(\Graph)$ of automorphism of $\Graph$ that preserve the labels of the edges.

This construction thus allows us to write
\begin{equation*}
  \sum_{\substack{i, j \colon [k] \to [N]\\ \ker (i, j) = B\\ i < j}}\tr_{\rho}(\bm{A}^{(i, j)}) = \sum_{\Graph \in \edG(B)}\frac{(N)_{\# V(\Graph)}}{\# \Aut(\Graph)}\tr_{\rho}(\bm{A}^{\Graph}),
\end{equation*}

Let us turn to the role of the permutation $\rho$. A permutation
$\rho \in \Sym_{|\bm{k}|}$ such that
$\tr_{\rho}(\bm{A}^{\Graph}) \neq 0$ can also be interpreted in
terms of a graph $\Graph$.

\begin{definition}[Loops on a graph of
  indices]\label{def:loops-graph}
  Let $S$ be a finite set, $B$ be a partition of $S$, and
  $\rho \in \Sym(S)$. Let $\Graph \in \edG(B)$.

  Each cycle $\pi = \cycle{u_{1}, \ldots, u_{d}}$ with $d \geq 1$ of $\rho$
  defines a cyclic list of elements of $B$, $(b_{1}, \ldots, b_{d})$
  with $b_{i}$ the unique element of $B$ such that $u_{i} \in b_{i}$
  for $1 \leq i \leq d$. We define the oriented path $\gamma_{\pi}$ to be the
  cyclic list of edges
  \begin{equation*}
    \gamma_{\pi} = (e_{\Graph}(b_{1}), \ldots, e_{\Graph}(b_{d})).
  \end{equation*}
  We say $\gamma_{\pi}$ is adapted to $\Graph$ if there exists vertices
  $v_{1}, \ldots, v_{d}$ of $\Graph$ such that for all $1 \leq i \leq d$,
  $e_{\Graph}(b_{i})$ is an edge between $v_{i}$ and $v_{i+1}$ (with
  the convention $v_{d+1} = v_{1}$). Finally, we say that $\rho$ is
  adapted to $\Graph$ if all its cycles are adapted to $\Graph$.
\end{definition}

\begin{ex}
  Considering the graph $\Graph$ and partition $B = \{ \{1, 6\}, \{2, 8 \}, \{3,4\}, \{5,7\} \}$ from Figure \ref{fig:indices-graph}, the permutation $(123)(648)(57)$ is adapted to $\Graph$, while $(1523)(68)(47)$ is not.
\end{ex}

Note that if $\rho$ is adapted to $\Graph$ then it cannot have cycles of
length one (i.e.\ fixed points) since $\Graph$ does not have
self-loops.

Let $I$ be any choice of indexing function for the vertices of
$\Graph$, and $\pi = \cycle{u_{1}, \ldots, u_{d}}$ be a cycle of length
$d \geq 1$ of $\rho$. Such a cycle corresponds to a trace
\begin{equation*}
  \frac{1}{N}\Tr\Bigl(A\bigl(I(u_{1})\bigr)A\bigl(I(u_{2})\bigr) \cdots A\bigl(I(u_{d})\bigr)\Bigr).
\end{equation*}
We see using Lemma \ref{lem:num-path-graph-indices} that the trace is non-zero if and only if $\gamma_{\pi}$ is adapted. The preceding
discussion leads us to introduce the following notion.
\begin{definition}[Loop-graphs]\label{def:combinatorial-couple}
  Fix a partition $B$ of a set $S$. A loop-graph is a pair
  $(\rho, \Graph)$ such that
  \begin{itemize}
    \item $\Graph \in \edG(B)$,
    \item $\rho \in \Sym(S)$ is a permutation adapted to $\Graph$.
  \end{itemize}
  We denote the set of loop-graphs by $\CombC(B)$.
\end{definition}

Note that $(\rho, \Graph)$ being a loop-graph implies that
\begin{equation*}
  \Tr_{\rho}(\bm{A}^{\Graph}) \neq 0.
\end{equation*}
In fact, we may compute $\Tr_{\rho}(\bm{A}^{\Graph})$.
\begin{lemma}\label{lem:compute-trace}
  Let $B$ be a partition of a finite set $S$ and
  $(\rho, \Graph) \in \CombC(B)$. Then,
  \begin{equation*}
    \Tr_{\rho}(\bm{A}^{\Graph}) = 2^{\# \Bigl\{ \pi \in \Cyc{\rho} \colon \exists b \in B, \Supp \pi \subset b \Bigr\}} = 2^{\# (0_\rho \cap (0_\rho \wedge B)}.
  \end{equation*}
\end{lemma}
\begin{proof}
    Let $\pi$ be a cycle of $\rho$. By Lemma \ref{lem:num-path-graph-indices}, the trace factor of $\Tr_{\rho}(\bm{A}^{\Graph})$ corresponding to $\pi$ is a number of paths in $\Graph$ that go through a specific (cyclic) sequence of edges. Since $\gamma_\pi$ is adapted, there is at least one such path. There are two such paths if $\gamma_{\pi^{-1}}$ goes through the same sequence of edges. This is only possible if all the edges are identical, with a label $b \in B$. This is equivalent to the fact that $\Supp \pi \subset b$.
    
    Doing this for each cycle of $\pi$, we get the result. The second equality is a restatement of the first: it uses that $0_\rho \wedge B$ is the partition whose blocks are the intersection of the blocks of $0_\rho$ and $B$.
\end{proof}
The number of automorphisms $\# \Aut(\Graph)$ may also be computed.
\begin{lemma}\label{lem:auto-graph}
  Let $\Graph \in \edG(B)$. Let $\Aut(\Graph)$ be the set of graph isomorphisms of $\Graph$ that preserve the labels of the edges. We have
  \begin{equation*}
      \# \Aut(\Graph) = 2^{\# \Bigl\{ e \in E(\Graph) \colon e \text{ is isolated} \Bigr\}},
  \end{equation*}
  where an edge is isolated if it is alone in its connected component.
\end{lemma}
\begin{proof}
  Let $v$ and $v'$ be two vertices in $\Graph$. If the degrees of $v$ and $v'$ are not both one, they may be distinguished since the labels of their neighboring edges are different (there are no multi-edges). By this, we mean that there are no label-preserving automorphism sending $v$ to $v'$. If their degree are both one, then if they are not connected then they may be distinguished. Finally, they may not be distinguished if and only if $v$ and $v'$ are of degree one and connected. This shows that a connected edge labelled graph has two automorphisms if and only if it is the graph with one edge. Otherwise, there is only one automorphism, the identity. By multiplying along the connected components, we get the result.
\end{proof}

\subsection{Partition-graphs}
\label{sec:partition-graphs}

The expression of the cumulant $\kappa_l(\bm{k})$ involves several partitions: $W, B$, and $0_\rho$. The partition $B$ determines which indices are the same, $W$ encodes a connectivity constraint, and $\rho$ is the trace permutation, which determines the contribution of the trace to the summand.
To understand the leading contribution to $\kappa_l(\bm{k})$, we will need to understand the interplay between these three objects.

It turns out it will be convenient to understand pairs of partitions as encoding graphs that represent the relationships between their blocks. 
We describe this notion here in a general setting and will use it starting from Section \ref{sec:leading-cumulant}.

A pair of partitions $(P, Q)$ can be encoded in a graph, which we call
partition-graph.
\begin{definition}[Partition-graph]\label{def:partition-graph}
  Let $S$ be a finite set and $P, Q \in \Part(S)$. The partition
  graph $G(P, Q)$ is the bipartite graph
  \begin{itemize}
    \item whose vertex set is the disjoint union of $P$ and $Q$,
          $V(P, Q) = P \sqcup Q$;
    \item whose edge set is the subset $E(P, Q)$ of $P \times Q$, with
          $(p, q) \in E(P, Q)$ if and only if
          $p\cap q \neq \emptyset$.
  \end{itemize}
  The partitions $P$ and $Q$ are respectively the sets of black and
  white vertices.

  If $\rho \in \Sym(S)$, we write $G(P, \rho) = G(P, 0_{\rho})$.
\end{definition}

The additional structure of partition allows us to define a notion of
multiplicity of edges.
\begin{definition}[Multiplicity of an edge]\label{def:multiplicity}
  Let $(p, q)$ be an edge of $G(P, Q)$. The multiplicity of $(p, q)$,
  denoted by $\# (p, q)$ is
  \begin{equation*}
    \# (p, q) \coloneq \# (p \cap q).
  \end{equation*}
\end{definition}
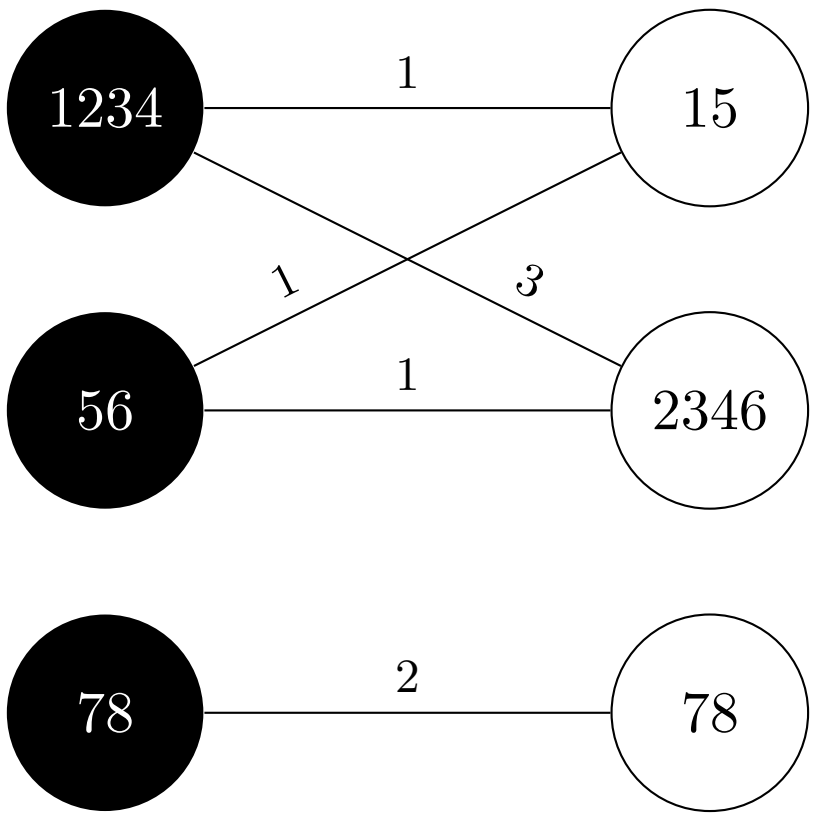
\begin{figure}[ht]
\centering
\begin{tikzpicture}[whitenode/.style={circle, draw, minimum size=1.3cm},
blacknode/.style={circle, fill=black, text = white, minimum size=1.3cm},
every edge quotes/.style = {auto, font=\footnotesize, sloped}
]
	\node[blacknode] (a) at (-2,2) {$1234$}; 
	\node[blacknode] (b) at (-2,0) {$56$}; 
	\node[blacknode] (c) at (-2,-2) {$78$}; 
	\node[whitenode] (d) at (2,2) {$15$}; 
	\node[whitenode] (e) at (2,0) {$2346$}; 
	\node[whitenode] (f) at (2,-2) {$78$}; 
	\path
		(a) edge["$1$"] (d)
		(a) edge["$3$", near end] (e)
		(b) edge["$1$", near start] (d)
		(b) edge["$1$"] (e)
		(c) edge["$2$"] (f);
\end{tikzpicture}
\caption{Example of a partition-graph $G(P,Q)$ for the partitions $P = (1234)(56)(78)$ and  $Q = (15)(2346)(78)$. The multiplicity of each edge is given above the edge.}
\end{figure}
We end the section by giving two facts relating the graph structure of
$G(P, Q)$ to properties pertaining to partitions.
\begin{lemma}\label{lem:connectedness-G}
  The graph $G(P, Q)$ has $\# (P \vee Q)$ connected components. In
  particular, if $P \vee Q = 1_{S}$, then $G(P, Q)$ is a connected
  graph.
\end{lemma}
\begin{lemma}\label{lem:edges-partition-graph}
  The graph $G(P, Q)$ has $\# (P \wedge Q)$ edges. Furthermore,
  \begin{equation*}
    \# P + \# Q \leq \# (P \vee Q) + \# (P \wedge Q)
  \end{equation*}
  with equality if and only if $G(P, Q)$ is a forest.
\end{lemma}
\begin{proof}[Proof of Lemma \ref{lem:connectedness-G}]
  Consider a connected component $G'$ of $G(P, Q)$. We denote the
  black and white vertices of $G'$ by $p_{1}, \ldots, p_{m} \in P$ and
  $q_{1}, \ldots, q_{n} \in Q$, for some integers $m, n$. Let
  \begin{equation*}
    S' = \bigcup_{i=1}^{m}p_{i} \cup \bigcup_{j=1}^{n}q_{j}.
  \end{equation*}
  Hence, to each connected component $G'$ of $G(P, Q)$ we associate a
  subset $S'$ of $S$. Furthermore, for two distinct connected
  components $G'$ and $G''$, the associated subset $S'$ and $S''$ are
  disjoint (otherwise a vertex would be shared by the two distinct
  connected component, a contradiction). These subsets $S'$ are the
  blocks of a partition $\Pi$ of $S$. Now, notice that $P, Q \preceq \Pi$,
  and hence $P \vee Q \preceq \Pi$.

  On the other hand, if $p \in P$ and $q \in Q$ are connected by an
  edge in $G(P, Q)$ then $p \cup q$ is part of a block of both
  $P \vee Q$ and $\Pi$. Hence, if there is a path in $G(P, Q)$ between
  two vertices $v_{1} \in P \cup Q$ and $v_{2} \in P \cup Q$,
  $v_{1} \cup v_{2}$ is part of a block in both $P \vee Q$ and $\Pi$. It
  follows that the set $S'$ corresponding to a connected component
  $G'$ of $G(P, Q)$ is a block in both $P \vee Q$ and $\Pi$. Hence,
  $\Pi \preceq P \vee Q$. We have thus shown $\Pi = P \vee Q$. From this,
  the two claims follow immediately.
\end{proof}
\begin{proof}[Proof of Lemma \ref{lem:edges-partition-graph}]
  The set of edges of $G(P, Q)$ is
  \begin{equation*}
    E(P, Q) = \left\{ (p, q) \in P \times Q \colon p \cap q \neq \emptyset \right\}.
  \end{equation*}
  It is in bijection with the set
  \begin{equation*}
    \{p \cap q \colon (p, q) \in P \times Q, p \cap q \neq \emptyset\} = P \wedge Q.
  \end{equation*}
  This proves the first claim.

  Then, we recall that for any graph there is a relation between the
  number of vertices, edges, and connected components which is in our
  case
  \begin{equation*}
    \underbrace{\# P + \# Q}_{\text{number of vertices}} \leq \underbrace{\# (P \vee Q)}_{\text{number of connected component}} + \underbrace{\# (P \wedge Q)}_{\text{number of edges}},
  \end{equation*}
  in which we used Lemma \ref{lem:connectedness-G} to express the
  number of connected components. The inequality above is an equality
  if and only if the graph $G(P, Q)$ is a forest.
\end{proof}

In particular cases, the partition-graphs are trees. We now relate them to the notion introduced in Section \ref{sec:partitions-trees}. Let
$B, W \in \Part(S)$. 
Whenever a partition-graph $G(B, W)$ is a tree,
we have not only a tree but also additional labelling provided by the
blocks of $B$ and $W$. Let us detail how $G(B, W)$ and the underlying
tree are related.
\begin{definition}[Labelling of a tree]\label{def:trees-labellings}
  Let $X$ and $S$ be two finite sets. A partition mapping $\alpha$ of
  $X$ by $S$ is a mapping from $X$ to the subsets of $S$ such that
  $\alpha(X)$ is a partition of $S$. We denote the set of such
  partition mappings by $\PartMap(X, S)$.

  The set of labellings of $\tree \in \Trees_{l}$ by $S$ is (recall Definition \ref{def:trees}) 
  \begin{equation*}
    \LTrees(\tree, S) = \left\{ (\beta, \omega, \eta) \colon ~ \begin{aligned}
      &\beta \in \PartMap\Bigl(\Black(\tree), S\Bigr), \; \omega \in \PartMap\Bigl(\White(\tree), S\Bigr),\\
      & \eta \in \PartMap\Bigl(\Edge(\tree), S\Bigr)\\
      & \text{s.t. } \forall e \in \Edge(\tree), \eta(e) = \beta(e) \cap \omega(e)
    \end{aligned} \right\}.
  \end{equation*}
\end{definition}
There is a bijection
\begin{equation}\label{eq:def-bijection-tree-partition}
  \left\{ (B, W) \in \Part(S) \colon \begin{aligned}
    &G(B, W) \text{ is a tree}\\
    &\# B \leq l
  \end{aligned}
  \right\} \to \left\{ (\tree, \beta, \omega, \eta) \colon \begin{aligned}
    &\tree \in \Trees_{l},\\
    &(\beta, \omega, \eta) \in \LTrees(\tree, S)
  \end{aligned}\right\}
\end{equation}
defined as follows. To a pair of partitions $B, W \in \Part(S)$
with $G(B, W)$ a tree, we associate the tree $\tree = G(B, W)$, and
the labeling functions are simply the mappings associating to a vertex
of $\tree$ the content of the corresponding block of $B$ or $W$.

\subsection{The leading order of the cumulant}
\label{sec:leading-cumulant}

Thanks to the notions introduced in Section \ref{sec:graph-indices}, we may rewrite the cumulant computed in Proposition \ref{prop:full-derivative-free-energy} as
\begin{equation}\label{eq:rewrite-cumulant-combC}
\begin{split}
    \kappa_{l}(\bm{k})
    = \sum_{\substack{B, W \in \Part_{k} \\ {[\bm{k}]} \preceq B \\ {[\bm{k}]}\vee W = 1_{k}}}\sum_{\substack{(\rho, \Graph) \in \CombC(B)\\0_\rho \preceq W}}\frac{\Tr_{\rho}(\bm{A}^{\Graph})}{\# \Aut(\Graph)} 
    &N^{2\# W + \# V(\Graph) - k - \# \rho}\\
    &\times\Bigl(\prod_{w \in W}\fcum_{\rho\vert_w}(\hat{\mu}_{D_N}) + \order{N^{-1}}\Bigr).
\end{split}
\end{equation}
Lemma \ref{lem:compute-trace} implies that the weight $\frac{\Tr_{\rho}(\bm{A}^{\Graph})}{\#\Aut(\Graph)}\prod_{w \in W}\fcum_{\rho\vert_w}(\hat{\mu}_{D_N})$ is of order one. Hence, each quadruple $(B, W, \rho, \Graph)$ appears with a weight of order $N^{2\# W + \# V(\Graph) - k - \# \rho}$. 
Maximizing this quantity is not straight forward: the exponent $2 \# W$ means that we want to increase the number of blocks of $W$. However, the exponent $-\#\rho$ means that the permutation $\rho$ shouldn't have too many cycles, which is in conflict with the need for $W$ to have many cycles, since $0_\rho \preceq W$. The number of cycles of $\rho$ might moreover influence the number of vertices of $\Graph$. To identify the leading cumulant we will first show that for any loop-graph there is an ``optimal'' $W$, which means that $W$ does not matter in terms of identifying the leading order. Then we will decompose the graph $G(B,W)$ into smaller pieces that are easier to analyse.

We are going to show that the cumulant $\kappa_l(\bm{k})$ is dominated by terms involving quadruples $(B, W, \rho, \Graph)$ where $(\rho, \Graph)$ is a leading loop-graph in the following sense.
\begin{definition}[Exponent]\label{def:exponent}
  Let $S$ be a finite set and $B \in \Part(S)$. We define the
  exponent $\omega\colon \CombC(B) \to \N$ by
  \begin{equation*}
    \omega(\rho, \Graph) = \# V(\Graph) + \# \rho - 2\# \left( 0_{\rho} \vee B \right)
  \end{equation*}
  and the leading exponent by
  \begin{equation*}
    \omega^{*}_{S} = \max_{\substack{B \in \Part(S)\\B \text{ has blocks of even size }}}\max_{(\rho, \Graph) \in \CombC(B)}\omega(\rho, \Graph).
  \end{equation*}
  We introduce the set of leading loop-graphs $\CombC^{*}(B)$, defined by
  \begin{equation*}
    \CombC^{*}(B) = \left\{ (\rho, \Graph) \in \CombC(B) \colon \omega(\rho, \Graph) = \omega^{*}_{S} \right\}.
  \end{equation*}
\end{definition}
More precisely, we are going to show the following.
\begin{prop}\label{prop:cumulant-leading}
      The leading order of the cumulant is
    \begin{equation}\label{eq:leading-cumulant}
        \frac{\kappa_{l}(\bm{k})}{N^{\omega^*_{[k]} + 2 - k}}
        = \sum_{\substack{B, W \in \Part_{k} \\ {[\bm{k}]} \preceq B \\ {[\bm{k}]}\vee W = 1_{k}}}\sum_{\substack{(\rho, \Graph) \in \CombC^*(B)\\0_\rho \preceq W\\G(B \vee 0_\rho, W)  \text{ is a tree}\\B \wedge W \preceq 0_{\rho}}}\frac{\Tr_{\rho}(\bm{A}^{\Graph})}{\# \Aut(\Graph)}\prod_{w \in W}\fcum_{\rho\vert_w}(\hat{\mu}_{D_{N}}) + \order{\frac{1}{N}}.
    \end{equation}
\end{prop}
To compute the leading order of the cumulant, we must characterize the leading loop-graphs. The proof of Proposition \ref{prop:cumulant-leading} consists in analyzing the condition that the quantity $2\# W + \# V(\Graph) - k - \# \rho$ appearing in \eqref{eq:rewrite-cumulant-combC} is maximal.

\subsubsection{Proof of Proposition \ref{prop:cumulant-leading}: Ignoring \texorpdfstring{$W$}{W}}
Notice that while the quantity $2\# W + \# V(\Graph) - k - \# \rho$ depends on $W$, the exponent $\omega$ does not. Let us explain why we may disregard the contribution of $W$ to the power of $N$.

\begin{lemma}\label{lem:if-max}
  Let $B, W \in \Part(S)$ satisfying $B \vee W = 1_S$ and $(\rho, \Graph) \in \CombC(B)$ satisfying $0_\rho \preceq W$.
  If
  \begin{equation*}
      2\# W + \# V(\Graph) - \#\rho
  \end{equation*}
  is maximal among such quadruples $(B, W, \rho, \Graph)$, then
  \begin{itemize}
      \item $\# W = \#\rho + 1 - \# (0_\rho \vee B)$;
      \item $G(B \vee 0_\rho, W)$ is a tree;
      \item $B \wedge W \preceq 0_\rho$.
  \end{itemize}
\end{lemma}
The proof of this lemma relies on Lemma \ref{lem:choice-best-W}.
\begin{lemma}\label{lem:choice-best-W}
  Let $B \in \Part(S)$ and $(\rho, \Graph) \in \CombC(B)$. Then, there exists $W \succeq 0_\rho$ such that $W \vee B = 1_S$ and
  \begin{equation*}
    \# \Bigl(0_\rho \vee B\Bigr) + \# W = 1 + \# \rho.
  \end{equation*}
\end{lemma}
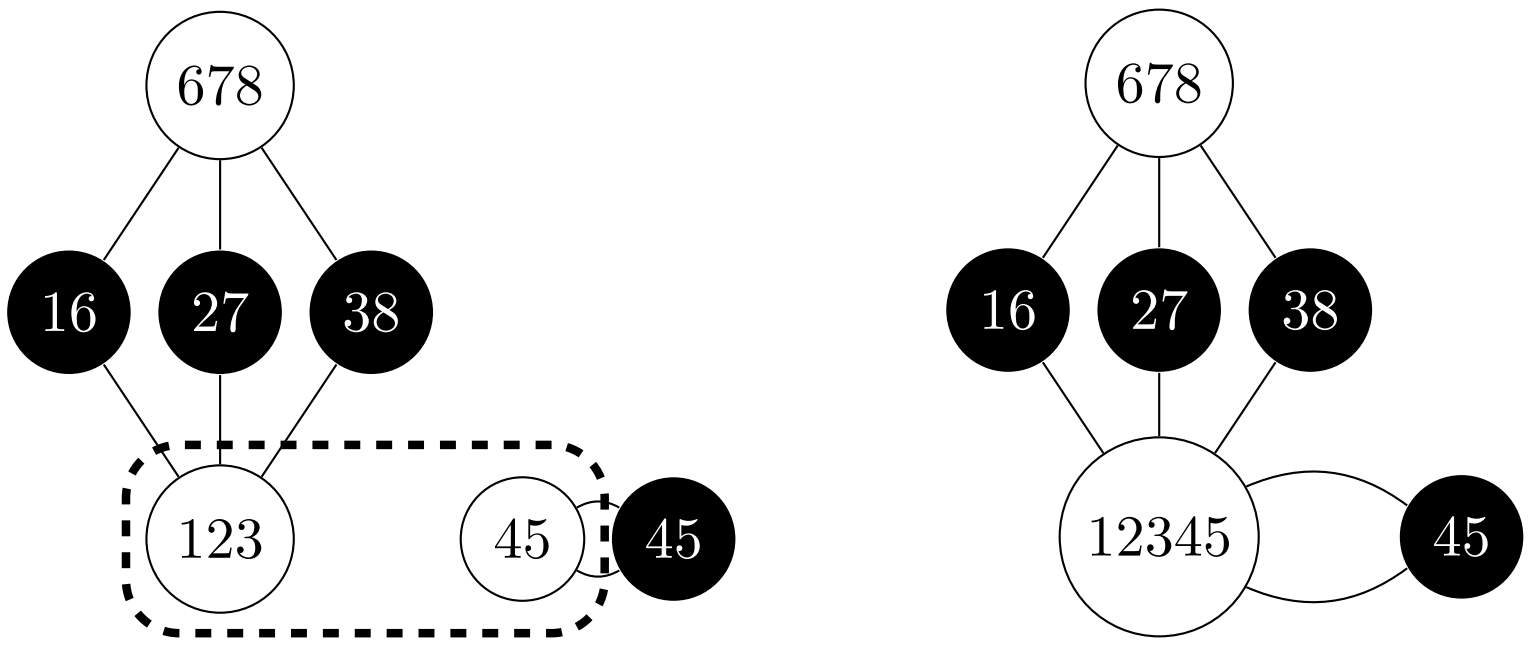
\begin{figure}[ht]
\centering
\begin{subfigure}{0.45\textwidth}
\begin{tikzpicture}[whitenode/.style={circle, draw},
blacknode/.style={circle, fill=black, text = white},
]
	\node[blacknode] (a) at (-1,1) {$16$}; 
	\node[whitenode] (b) at (0,-0.5) {$123$}; 
	\node[blacknode] (d) at (0,1) {$27$}; 
	\node[whitenode] (e) at (0,2.5) {$678$}; 
	\node[blacknode] (f) at (1,1) {$38$}; 
	\node[blacknode] (g) at (3,-0.5) {$45$}; 
	\node[whitenode] (c) at (2,-0.5) {$45$}; 
	\path
		(b) edge (a)
		(b) edge (d)
		(b) edge (f)

		(e) edge (a)
		(e) edge (d)
		(e) edge (f)

		(g) edge [bend right] (c)
		(g) edge [bend left] (c);

	\node[draw, rounded corners=10pt, dashed, ultra thick, fit = (b) (c), scale = 1] {};
\end{tikzpicture}
\caption{$G(B,0_{\rho})$}
\end{subfigure}
\begin{subfigure}{0.45\textwidth}
\begin{tikzpicture}[whitenode/.style={circle, draw},
blacknode/.style={circle, fill=black, text = white},
]
	\node[blacknode] (a) at (-1,1) {$16$}; 
	\node[whitenode] (b) at (0,-0.5) {$12345$}; 
	\node[blacknode] (d) at (0,1) {$27$}; 
	\node[whitenode] (e) at (0,2.5) {$678$}; 
	\node[blacknode] (f) at (1,1) {$38$}; 
	\node[blacknode] (g) at (2,-0.5) {$45$}; 
	\path
		(b) edge (a)
		(b) edge (d)
		(b) edge (f)

		(e) edge (a)
		(e) edge (d)
		(e) edge (f)

		(g) edge [bend right] (b)
		(g) edge [bend left] (b);

\end{tikzpicture}
\caption{$G(B,W)$}
\end{subfigure}
\caption{Example of the partition-graphs for $\rho = (123)(45)(678)$,  $B = (16)(27)(38)(45)$ and $W = (12345)(678).$ The white nodes that are joined to obtain an optimal $W$ from $0_\rho$ are circled by a dashed line.}
\end{figure}

\begin{proof}
  For all $C \in B \vee 0_\rho$, pick $r_{C} \in 0_\rho\vert_C$. Define
  \begin{equation*}
    W = \Bigl(0_\rho \setminus \{r_{C}  \colon C \in B \vee 0_\rho\}\Bigr) \cup \bigl\{\bigcup_{C \in B \vee 0_\rho}r_{C}\bigr\}.
  \end{equation*}
  We then have
  \begin{equation*}
    \# W = \# 0_\rho - \# (B \vee 0_\rho) + 1
  \end{equation*}
  so that
  \begin{equation*}
    \# \Bigl(0_\rho \vee B\Bigr) + \# W = 1 + \# 0_\rho = 1 +  \sum_{C \in 0_\rho\vee B}\# \rho_{C}.
  \end{equation*}
  Finally, notice that the block $\bigcup_{C \in B \vee 0_\rho}r_{C}$ contains one element of each block of $B \vee 0_\rho$. Hence, $B \vee W = B \vee 0_\rho \vee W = 1_S$.
\end{proof}
\begin{proof}[Proof of Lemma \ref{lem:if-max}]
  Let us consider the partition-graph $G(B \vee 0_\rho, W)$. Lemma \ref{lem:edges-partition-graph} gives
  \begin{equation*}
    \# \Bigl(B \vee 0_\rho\Bigr) + \# W \leq \# \Bigl(B \vee 0_\rho\vee W\Bigr) + \# \Bigl((B \vee 0_\rho) \wedge W\Bigr),
  \end{equation*}
  with equality if and only if $G(B \vee \rho, W)$ is a forest. The assumptions $B \vee W = 1_S$ and $0_\rho \vee W$ imply $B \vee 0_\rho \vee W = 1_S$ so that $\# \Bigl(B \vee 0_\rho \vee W\Bigr) = 1$. Furthermore, $0_\rho \preceq (B \vee 0_\rho) \wedge W$ gives $\# \Bigl((B \vee 0_\rho) \wedge W\Bigr) \leq \#\rho$. Hence, we get
  \begin{equation}\label{eq:graph-BrhoW}
      \# \Bigl(B \vee 0_\rho\Bigr) + \# W \leq 1 + \# \rho
  \end{equation}
  with equality if and only if $G(B \vee \rho, W)$ is a tree and $0_\rho = (B \vee 0_\rho) \wedge W$.

  Lemma \ref{lem:choice-best-W} implies that there exists $W' \in \Part(S)$ such that
  \begin{equation*}
      \# W \leq 1 + \# \rho - \# \Bigl(B \vee 0_\rho\Bigr) = \# W'.
  \end{equation*}
  Since $2 \# W + \# V(\Graph) - \# \rho$ is maximal, we have $\# W = \# W'$. Hence, \eqref{eq:graph-BrhoW} is an equality and the three claims in the statement of the Lemma are proved.
\end{proof}

\begin{proof}[Proof of Proposition \ref{prop:cumulant-leading}]
  For convenience let us write
  \begin{equation*}
      \tilde{\omega}_k = \max_{(B, W, \rho, \Graph)} \Bigl( 2 \# W + \# V(\Graph) - \# \rho\Bigr)
  \end{equation*}
  where the maximum is over the quadruples $(B, W, \rho, \Graph)$ such that $W \in \Part_k$, $(\rho, \Graph) \in \CombC(B)$, $B \vee W = 1_k$, and $0_\rho \preceq W$.

  Using Lemma \ref{lem:if-max}, we can replace $\# W$ in the definition of $\tilde{\omega}_k$ by $\# W = \#\rho + 1 - \# (0_\rho \vee B)$
  \begin{equation*}
      \tilde{\omega}_k = 2 + \max_{(B, W, \rho, \Graph)} \Bigl(  \# \rho + \# V(\Graph) - 2\# (0_\rho \vee B)\Bigr) = 2 + \omega^*_{[k]},
  \end{equation*}
  where the second equality follows from Lemma \ref{lem:choice-best-W}. This implies that we only have to sum on leading loop-graphs. We end up with
  \begin{equation*}
    N^{-\omega^*_{[k]} - 2 + k}\kappa_{l}(\bm{k})
    = \sum_{\substack{B, W \in \Part_{k} \\ {[\bm{k}]} \preceq B \\ {[\bm{k}]}\vee W = 1_{k}}}\sum_{\substack{(\rho, \Graph) \in \CombC^*(B)\\0_\rho \preceq W\\G(B \vee 0_\rho, W)  \text{ is a tree}\\0_\rho = (B \vee 0_\rho) \wedge W}} \frac{\Tr_{\rho}(\bm{A}^{\Graph})}{\# \Aut(\Graph)}\prod_{w \in W}\fcum_{\rho\vert_{w}}(\hat{\mu}_{D_{N}}) + \order{\frac{1}{N}}.
  \end{equation*}
  Finally, we notice that
  \begin{equation*}
    0_\rho = (B \vee 0_\rho) \wedge W = \Bigl(B \wedge W\Bigr) \vee 0_{\rho},
  \end{equation*}
  so that in the sum we can replace the condition $0_\rho = (B \vee 0_\rho) \wedge W$ by $B \wedge W \preceq 0_{\rho}$.
\end{proof}

\subsection{Decompositions, \texorpdfstring{$\circ$ and $\bullet$}{white and black}}
\label{sec:decomp-circ-bull}

\begin{figure}
\scalebox{0.775}{
\begin{tikzpicture}[whitenode/.style={circle, draw},
blacknode/.style={circle, fill=black, text = white},
sqnode/.style={rectangle, fill=black, text = white}
]
	
	\node[sqnode] (1) at (-1,1.75) {1};
	\node[sqnode] (2) at (4,1.75) {2};
	\node[sqnode] (3) at (1.5,3) {3};
	\node[sqnode] (4) at (1.5,5) {4};
	
	\node[sqnode] (5) at (-1,-2.5) {5};
	\node[sqnode] (6) at (2.5,-2.5) {6};
	\node[sqnode] (7) at (2.5,-0.7) {7};
	\node[sqnode] (8) at (-1,-0.7) {8};
	\node[sqnode] (9) at (0.75,0.5) {9};
	\node[sqnode] (10) at (3.5,-2.3) {10};
	\node[sqnode] (11) at (5,-3) {11};
	
	\node[blacknode] (b1) at (6,1.5) {$b_1$};
	\node[blacknode] (b2) at (8,0.5) {$b_2$};
	\node[blacknode] (b3) at (8,3) {$b_3$};
	\node[blacknode] (b4) at (6.5,4) {$b_4$};
	\node[blacknode] (b5) at (6.5,-0.5) {$b_5$};
	\node[blacknode] (b6) at (9.5,1.5) {$b_6$};
	
	\node[whitenode] (w1) at (7,1) {$w_1$};
	\node[whitenode] (w2) at (8,1.75) {$w_2$};
	\node[whitenode] (w3) at (7,2.5) {$w_3$};
	
	\node[blacknode] (b7) at (11.5,4) {$b_7$};
	\node[blacknode] (b8) at (14.5,4) {$b_8$};
	\node[blacknode] (b9) at (12.5,1.5) {$b_9$};
	\node[blacknode] (b10) at (11,1.5) {$b_{10}$};
	\node[blacknode] (b11) at (14,1) {$b_{11}$};
	\node[blacknode] (b12) at (15.2,-0.3) {$b_{12}$};
	\node[blacknode] (b13) at (11.5,-2) {$b_{13}$};
	
	\node[whitenode] (w4) at (13,3) {$w_4$};
	\node[whitenode] (w5) at (12.7,-0.5) {$w_5$};
	
	\draw
	(1) -- (2) node[midway, above] {$b_5$}
	(2) -- (3) node[midway, above, sloped] {$b_2$}
	(3) -- (1) node[midway, above, sloped] {$b_1$}
	(3) -- (4) node[midway, above, sloped] {$b_3$}
	(4) -- (2) node[midway, above, sloped] {$b_6$}
	(4) -- (1) node[midway, above, sloped] {$b_4$}
	(5) -- (6) node[midway, above, sloped] {$b_{10}$}
	(6) -- (7) node[midway, above, sloped] {$b_{11}$}
	(7) -- (8) node[midway, above, sloped] {$b_9$}
	(8) -- (5) node[midway, above, sloped] {$b_{12}$}
	(8) -- (9) node[midway, above, sloped] {$b_7$}
	(9) -- (7) node[midway, above, sloped] {$b_8$}
	
	(11) -- (10) node[midway, above, sloped] {$b_{13}$}

	(b1) -- (w1)
	(b1) -- (w3)
	(b2) -- (w1)
	(b2) -- (w2)
	(b3) -- (w2)
	(b3) -- (w3)
	(b4) -- (w3)
	(b5) -- (w1)
	(b6) -- (w2)
	
	(b7) -- (w4)
	(b8) -- (w4)
	(b9) -- (w4)
	(b9) -- (w5)
	(b10) -- (w5)
	(b11) -- (w5)
	(b12) -- (w5);
	
	\draw[very thick]
	(b13) -- (w5);
	
%
%
%
%
%
		
\end{tikzpicture}
}
\caption{Example of a pair of a graph of indices $\Graph$ on the left, together with a partition-graph $G(B,W)$ on the right. The white nodes $w_i$ are connected to those black nodes $b_i$ that are part of the cycles of $\rho$ that the white node corresponds to. For instance, $w_1$ corresponds, in $\Graph$, to the cycle formed by the three edges $b_1, b_2, b_5$. Note that the edge between $w_5$ and $b_{13}$ is thicker, because it is of multiplicity 2. }
\label{fig:loop-graph+G(B,W)}
\end{figure}
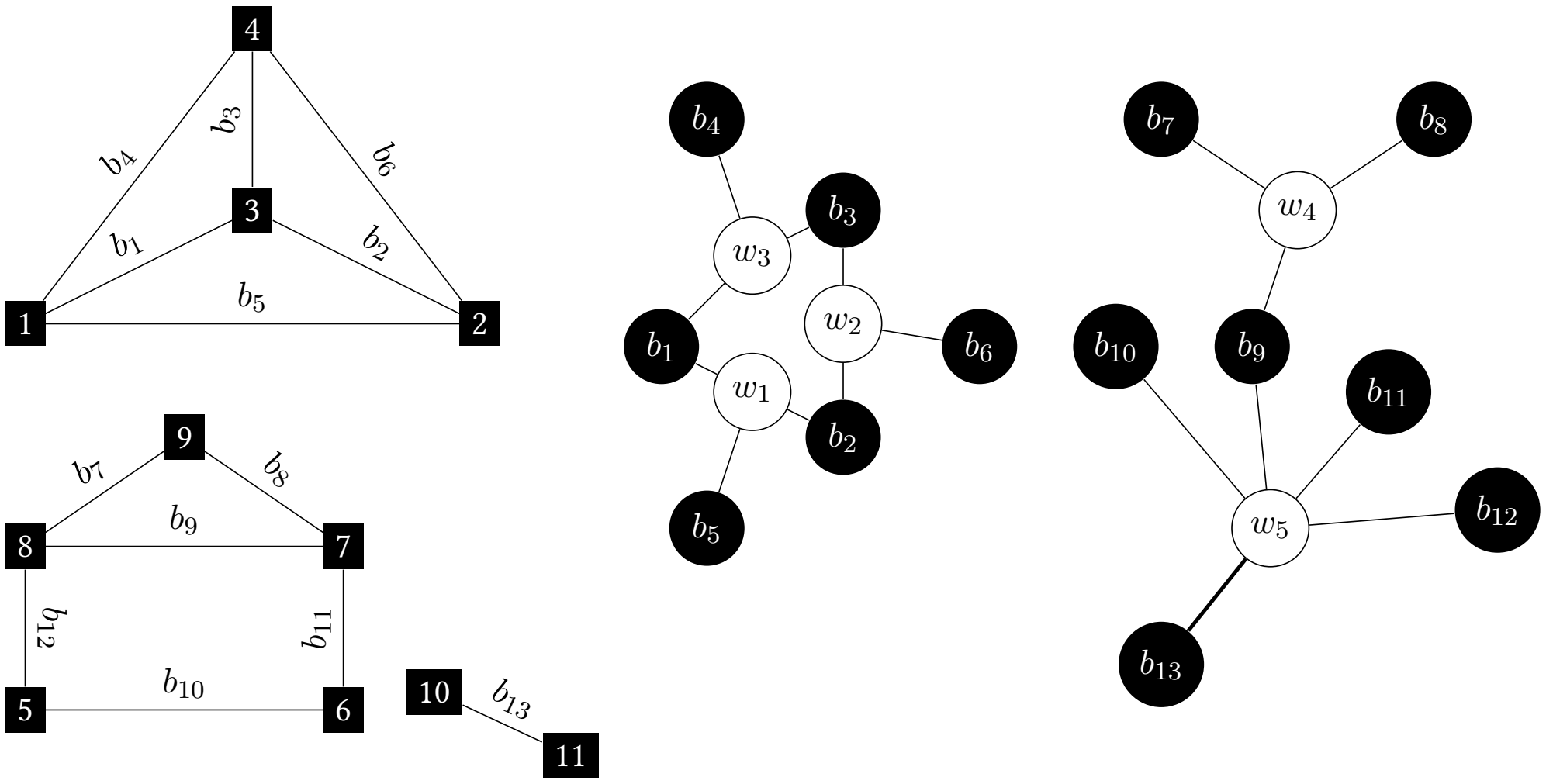

To simplify the description of the loop-graphs, we will
decompose the graph $\Graph$ into its connected component, and then
into its so-called $\bullet$-irreducible components (see Definition
\ref{def:bullet-decomposition} below).

\subsubsection{The \texorpdfstring{$\circ$}{white}-decomposition}
\label{sec:circ-decomposition}

In the statement of Proposition \ref{prop:cumulant-leading}, the
partition $\Pi_{\circ} = 0_{\rho}\vee B$ plays an important role.
Beyond this proposition, the introduction of $\Pi_{\circ}$ is
motivated by the Lemma \ref{lem:cc-indices} below, which relates
connected components of $\mathcal{G}$ and blocks of $\Pi_{\circ}$.
\begin{lemma}\label{lem:cc-indices}
  Let $B, W \in \Part_{k}$ and
  $(\rho, \Graph) \in \CombC^{*}(B)$. Then, each connected component
  of $\Graph$ corresponds to one block of $B \vee 0_{\rho}$ in the
  following way. Let $b_{1}, \ldots, b_{m}$ be the labels of the edges
  of a connected component $\Graph'$ of $\Graph$. Then,
  \begin{equation*}
    b_{1} \cup \cdots \cup b_{m}
  \end{equation*}
  is a block of $B \vee 0_{\rho}$.
\end{lemma}

The graph $G(B, \rho)$ may be obtained by cutting the graph $G(B, W)$ along its white vertices --- this motivates the name of "$\circ$-decomposition". By Lemma \ref{lem:cc-indices}, each connected component of $G(B, \rho)$ (corresponding to a block of $\Pi_\circ$) corresponds to a connected component of $\Graph$. The information of how the white vertices of $G(B, \rho)$ must be glued back together to obtain $G(B, W)$ is contained in the graph $G(B \vee 0_\rho, W)$, which will turn out to be a tree for the leading contribution to the cumulant.

\begin{figure}
\scalebox{0.775}{
\begin{tikzpicture}[whitenode/.style={circle, draw},
blacknode/.style={circle, fill=black, text = white},
sqnode/.style={rectangle, fill=black, text = white}
]
	
	\node[sqnode] (1) at (-1,1.75) {1};
	\node[sqnode] (2) at (4,1.75) {2};
	\node[sqnode] (3) at (1.5,3) {3};
	\node[sqnode] (4) at (1.5,5) {4};
	
	\node[sqnode] (5) at (-1,-2.5) {5};
	\node[sqnode] (6) at (2.5,-2.5) {6};
	\node[sqnode] (7) at (2.5,-0.7) {7};
	\node[sqnode] (8) at (-1,-0.7) {8};
	\node[sqnode] (9) at (0.75,0.5) {9};
	\node[sqnode] (10) at (3.5,-2.3) {10};
	\node[sqnode] (11) at (5,-3) {11};
	
	\node[blacknode] (b1) at (6,1.5) {$b_1$};
	\node[blacknode] (b2) at (8,0.5) {$b_2$};
	\node[blacknode] (b3) at (8,3) {$b_3$};
	\node[blacknode] (b4) at (6.5,4) {$b_4$};
	\node[blacknode] (b5) at (6.5,-0.5) {$b_5$};
	\node[blacknode] (b6) at (9.5,1.5) {$b_6$};
	
	\node[whitenode] (w1) at (7,1) {$w_1$};
	\node[whitenode] (w2) at (8,1.75) {$w_2$};
	\node[whitenode] (w3) at (7,2.5) {$w_3$};
	
	\node[blacknode] (b7) at (11.5,4) {$b_7$};
	\node[blacknode] (b8) at (14.5,4) {$b_8$};
	\node[blacknode] (b9) at (12.5,1.5) {$b_9$};
	\node[blacknode] (b10) at (11,1.5) {$b_{10}$};
	\node[blacknode] (b11) at (14,1) {$b_{11}$};
	\node[blacknode] (b12) at (15.2,-0.3) {$b_{12}$};	
	\node[blacknode] (b13) at (11,-2.5) {$b_{13}$}; 	
	
	\node[whitenode] (w4) at (13,3) {$w_{4}$};
	\node[whitenode] (w5) at (12.7,-0.5) {$w_{5}$};
	\node[whitenode] (w5') at (12,-1.5) {$w_{5'}$};  
	
	\draw
	(1) -- (2) node[midway, above] {$b_5$}
	(2) -- (3) node[midway, above, sloped] {$b_2$}
	(3) -- (1) node[midway, above, sloped] {$b_1$}
	(3) -- (4) node[midway, above, sloped] {$b_3$}
	(4) -- (2) node[midway, above, sloped] {$b_6$}
	(4) -- (1) node[midway, above, sloped] {$b_4$}
	(5) -- (6) node[midway, above, sloped] {$b_{10}$}
	(6) -- (7) node[midway, above, sloped] {$b_{11}$}
	(7) -- (8) node[midway, above, sloped] {$b_9$}
	(8) -- (5) node[midway, above, sloped] {$b_{12}$}
	(8) -- (9) node[midway, above, sloped] {$b_7$}
	(9) -- (7) node[midway, above, sloped] {$b_8$}
	
	(11) -- (10) node[midway, above, sloped] {$b_{13}$}

	(b1) -- (w1)
	(b1) -- (w3)
	(b2) -- (w1)
	(b2) -- (w2)
	(b3) -- (w2)
	(b3) -- (w3)
	(b4) -- (w3)
	(b5) -- (w1)
	(b6) -- (w2)
	
	(b7) -- (w4)
	(b8) -- (w4)
	(b9) -- (w4)
	(b9) -- (w5)
	(b10) -- (w5)
	(b11) -- (w5)
	(b12) -- (w5);
	
	\draw[very thick]
	(b13) -- (w5'); 
	\end{tikzpicture}
    }
\caption{The pair of graph of indices and partition-graph from Figure \ref{fig:loop-graph+G(B,W)}, after the $\circ$-decomposition. Note that $G(B,W)$ was cut along $w_5$, because $w_5$ must correspond to two cycles that are in different connected components of $\Graph$.}
\label{fig:circ-decomp}
\end{figure}
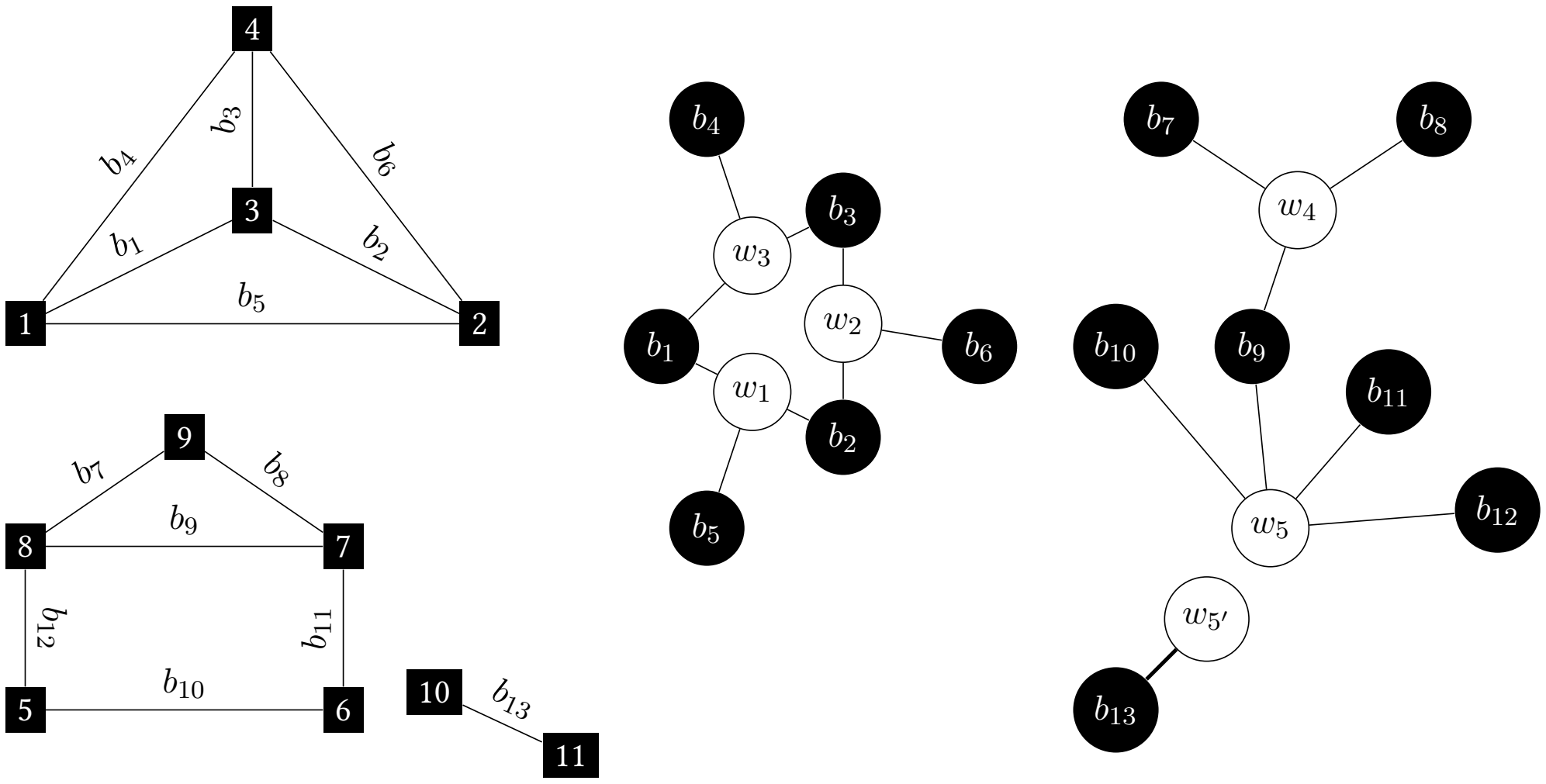

\begin{remark}
  Let $(\rho, \Graph) \in \CombC(B)$. Each black vertex of $G(B, 0_{\rho})$
  corresponds to a unique edge in $\Graph$ and each white vertex
  corresponds to a loop in $\Graph$.
\end{remark}

Motivated by this lemma, we are going to prove the following result.
\begin{prop}\label{prop:cumulant-circ-dec}
  The leading order of the cumulant is
  \begin{equation*}
    \begin{split}
      \kappa_{l}(\bm{k})
      = N^{\omega^*_{[k]} + 2 - k}\sum_{\substack{B, W \in \Part_{k} \\ {[\bm{k}]} \preceq B \\ {[\bm{k}]}\vee W = 1_{k}}}&\sum_{\substack{R \in \Part_{k}\\R \preceq W\\G(B \vee R, W) \text{ is a tree }\\B \wedge W \preceq R}}\prod_{w \in W}\fcum_{R\vert_w}(\hat{\mu}_{D_{N}})\\\times &\prod_{p_{\circ} \in B \vee R}\sum_{\substack{(\rho, \Graph) \in \CombC^*(B\vert_{p_{\circ}})\\0_\rho = R\vert_{p_{\circ}}\\\Graph \text{ is connected  }}}\frac{\Tr_{\rho}(\bm{A}^{\Graph})}{\# \Aut(\Graph)}
      + \order{N^{\omega^*_{[k]} +1 - k}}.
    \end{split}
  \end{equation*}
\end{prop}

To prove Proposition \ref{prop:cumulant-circ-dec} we use the notion of
restriction of $\Graph$.
\begin{definition}[Restriction of $\Graph$]\label{def:restriction-graph}
  Let $S$ be a finite set, $B \in \Part(S)$, and $\Graph \in \edG(B)$.
  Let $C \subset S$. The graph $\Graph\vert_{C}$ is the subgraph of
  $\Graph$ such that an edge of $\Graph$ labelled by $b \in B$ is
  present in $\Graph\vert_{C}$ if and only if
  $b\cap C \neq \emptyset$. When it is the case, this edge is labelled
  by $b \cap C$.
\end{definition}

\begin{proof}[Proof of Proposition \ref{prop:cumulant-circ-dec}]
  We start from Proposition \ref{prop:cumulant-leading}. By
  introducing a partition $R = 0_{\rho}$, we easily get
  \begin{equation*}
  \begin{split}
    \kappa_{l}(\bm{k})
    &= N^{\omega^*_{[k]} + 2 - k}\sum_{\substack{B, W \in \Part_{k} \\ {[\bm{k}]} \preceq B \\ {[\bm{k}]}\vee W = 1_{k}}}\sum_{\substack{R \in \Part_{k}\\R \preceq W\\G(B \vee R, W)  \text{ is a tree}\\B \wedge W \preceq R}}\sum_{\substack{(\rho, \Graph) \in \CombC^*(B)\\0_\rho = R}}\frac{\Tr_{\rho}(\bm{A}^{\Graph})}{\# \Aut(\Graph)}\prod_{w \in W}\fcum_{\rho\vert_w}(\hat{\mu}_{D_{N}})\\
    &+ \order{N^{\omega^*_{[k]} +1 - k}}.
  \end{split}
  \end{equation*}

  At this point, we notice that the free cumulant
  $\fcum_{\rho\vert_{w}}(\hat{\mu}_{D_{N}})$ only depends on the cycle
  structure of $\rho$. Hence, we may abuse notation and write
  \begin{equation*}
    \prod_{w \in W}\fcum_{\rho\vert_w}(\hat{\mu}_{D_{N}})
    = \prod_{w \in W}\fcum_{R\vert_w}(\hat{\mu}_{D_{N}}).
  \end{equation*}

  Using Lemma \ref{lem:cc-indices}, we can factorize the sum over
  leading loop-graphs $(\rho, \Graph)$ into a product over the
  connected components of $\Graph$ -- which correspond to blocks of
  $\Pi_{\circ} = B \vee R$. For the factorization to be possible, we
  must show that for each $p_{\circ} \in \Pi_{\circ}$,
  $(\rho\vert_{p_{\circ}}, \Graph\vert_{p_{\circ}})$ is a leading
  loop-graph. To do so, it suffices to notice that for
  $(\rho, \Graph) \in \CombC^{*}(B)$,
  \begin{equation*}
    \omega(\rho, \Graph) = \# \rho + \# V(\Graph) - 2 \# \Pi_{\circ} = \sum_{p_{\circ} \in \Pi_{\circ}} \Bigl(\# \rho\vert_{p_{\circ}} + \# V(\Graph\vert_{p_{\circ}}) - 2\Bigr) = \sum_{C \in \Pi_{\circ}} \omega(\rho\vert_{C}, \Graph\vert_{C}),
  \end{equation*}
  since by Lemma \ref{lem:cc-indices}, the blocks of
  $\Pi_{\circ} = B \vee R$ correspond to connected components of
  $\Graph$, and $R \preceq \Pi_\circ$. If the
  $(\rho\vert_{p_{\circ}}, \Graph\vert_{p_{\circ}})$ were not leading
  loop-graphs, we could consider loop-graphs
  $(\rho_{p},\Graph_{p}), p \in \Pi_{\circ}$ with
  $\omega(\rho_{p}, \Graph) = \omega^{*}_{p}$ and join them together to obtain a
  loop-graph $(\rho', \Graph')$ with
  $\omega(\rho, \Graph) < \omega(\rho', \Graph')$. This would be a contradiction.

  It is thus possible to factor over the connected components of $\Graph$ (or the blocks of $B \vee R$) and get the wanted expression
  \begin{equation*}
    \begin{split}
        \kappa_{l}(\bm{k})
    = N^{\omega^*_{[k]} + 2 - k}\sum_{\substack{B, W \in \Part_{k} \\ {[\bm{k}]} \preceq B \\ {[\bm{k}]}\vee W = 1_{k}}}&\sum_{\substack{R \in \Part_{k}\\R \preceq W\\G(B \vee R, W)  \text{ is a tree}\\B \wedge W \preceq R}}\prod_{w \in W}\fcum_{R\vert_w}(\hat{\mu}_{D_{N}})\\&\times\prod_{p_{\circ} \in B \vee R}\sum_{\substack{(\rho, \Graph) \in \CombC^*(B\vert_{p_{\circ}})\\0_\rho = R\vert_{p_{\circ}}\\\Graph \text{ is connected }}}\frac{\Tr_{\rho}(\bm{A}^{\Graph})}{\# \Aut(\Graph)} + \order{N^{\omega^*_{[k]} +1 - k}}.
    \end{split}
  \end{equation*}
  Note that the weight
  $\frac{\Tr_{\rho}(\bm{A}^{\Graph})}{\# \Aut(\Graph)}$ factors
  along the connected components of $\Graph$: each path
  $\gamma_{\pi}, \pi \in \Cyc(\rho)$ is part of a unique connected component.
\end{proof}

\begin{proof}[Proof of Lemma \ref{lem:cc-indices}]
  Denote by $\Graph_{1}, \ldots, \Graph_{m}, m \geq 1$ the connected
  components of $\Graph$. For all $p \in [m]$, denote by $B_{p}$ the
  subset of blocks of $B$ labelling the edges of $\Graph_{p}$. We then
  note that $\left\{ B_{1}, \ldots, B_{m} \right\}$ is a partition of
  $B$ and that
  \begin{equation*}
    [\Graph] = \left\{ \bigcup_{b \in B_{p}}b \colon p \in [m] \right\}
  \end{equation*}
  is a partition of $[k]$. Note that $B \preceq [\Graph]$.

  Furthermore, every cycle $\pi$ in $\rho$ corresponds to a loop
  $\gamma_{\pi}$ in $\Graph$. Such a loop is contained in a unique
  connected component of $\Graph$. Hence, $0_{\rho} \preceq [\Graph]$.
  This means that $B \vee 0_{\rho} \preceq [\Graph]$.

  Assume now that there exists a connected component, say
  $\Graph_{1}$, of $\Graph$ corresponding to a block $G$ of $[\Graph]$
  such that $\left( B \vee 0_{\rho} \right)\vert_{G}$ has at least two
  blocks. This means that there exists
  $c = \# \left( B \vee 0_{\rho} \right)\vert_{G}$ connected subgraphs
  of $\Graph_{1}$ that are not reduced to an isolated vertex, that do
  not share an edge, and such that each loop is contained in a
  subgraph. Denote by $\Graph_{11}, \ldots, \Graph_{1c}$ these
  subgraphs. We may construct a new graph $\Graph'$ whose connected
  components are isomorphic to
  $\Graph_{11}, \ldots, \Graph_{1c}, \Graph_{2}, \ldots, \Graph_{m}$.
  In this way, the graph $\Graph'$ has at least $c-1$ more vertices
  than $\Graph$, and $(\rho, \Graph') \in \CombC(B)$. This
  construction contradicts the assumption that
  $\# \rho + \# V(\Graph) - 2\# \Bigl(B \vee 0_{\rho}\Bigr) = \# \rho + \# V(\Graph) - 2\# \Pi_{\circ}$
  was maximal. Necessarily,
  $[\Graph] = B \vee 0_{\rho} = \Pi_{\circ}$. This proves the claim.
\end{proof}

\subsubsection{The \texorpdfstring{$\bullet$}{black}-decomposition}
\label{sec:bullet-decomposition}

In Section \ref{sec:circ-decomposition}, we cut the graph $G(B, W)$
along white vertices to get the graph $G(B, \rho)$ whose connected
component can be studied independently.

In this section, we further decompose these components by introducing
the notion of $\bullet$-decomposition, a decomposition obtained by
cutting along black vertices.
\begin{definition}\label{def:bullet-decomposition}
  Let $B, R$ be two partitions of a finite set $S$. The partition
  $\tilde{\Pi}_{\bullet} \in \Part(R)$ is defined as follows. Two
  distinct blocks $r$ and $r'$ of $R$ are in the same block of
  $\tilde{\Pi}_{\bullet}$ if and only if there is a cycle in $G(B, R)$ that
  contains both $r$ and $r'$.

  The $\bullet$-decomposition of $G(B, R)$ is the partition
  $\Pi_{\bullet} = \tilde{\Pi}_{\bullet}^{\downarrow}$. If
  $\# \Pi_{\bullet} = 1$, we say that $G(B, R)$ is
  $\bullet$-irreducible.
\end{definition}
The name $\bullet$-decomposition is justified by the fact that the graph $G(B, \rho)$ may be cut along its black vertices to separate $\bullet$-irreducible components. They are the graphs $G(B\vert_p, \rho\vert_p), p \in \Pi_\bullet$.
Using this notion, we rewrite the cumulant as follows.

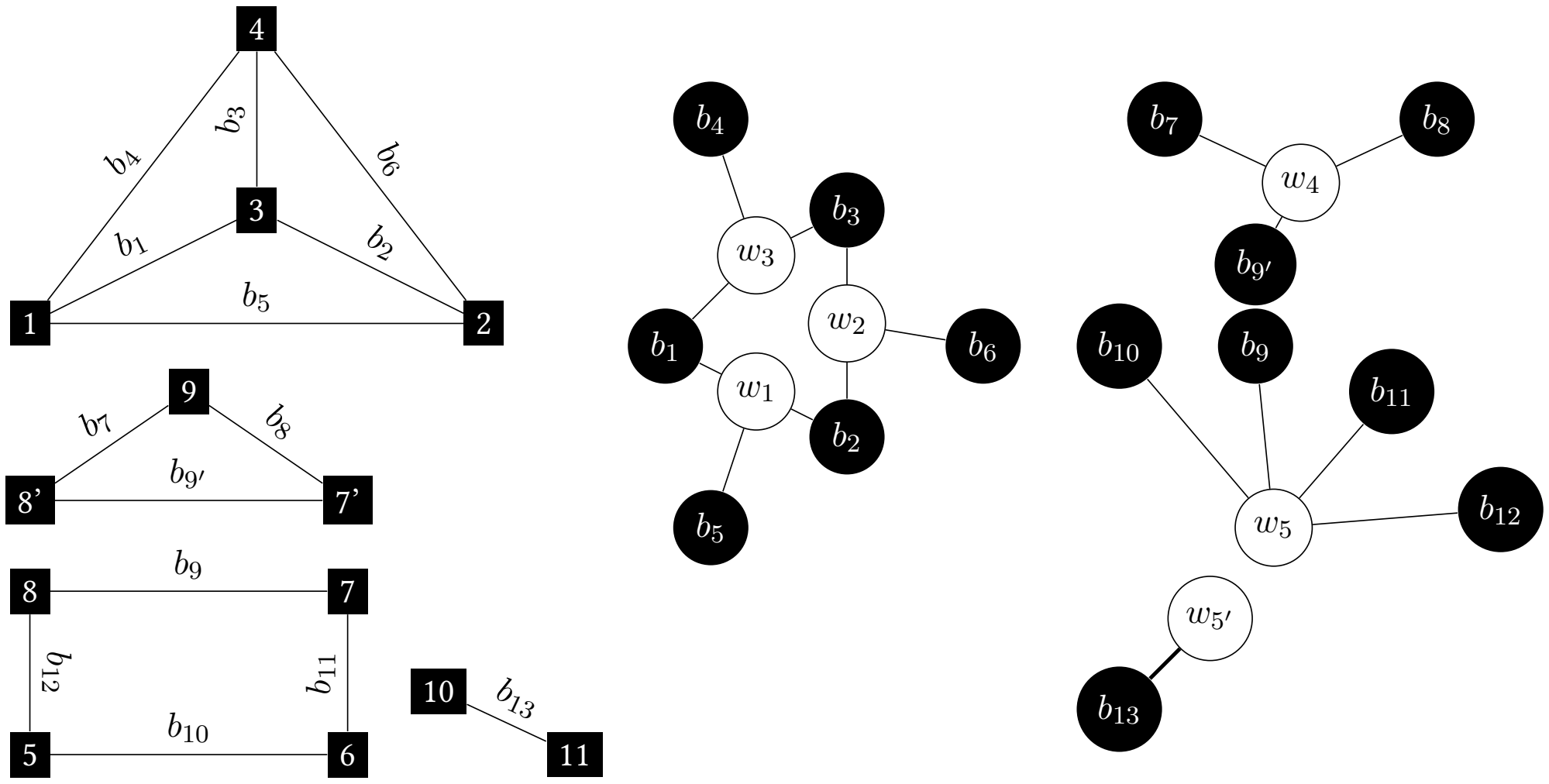
\begin{figure}
\scalebox{0.775}{
\begin{tikzpicture}[whitenode/.style={circle, draw},
blacknode/.style={circle, fill=black, text = white},
sqnode/.style={rectangle, fill=black, text = white}
]
	
	\node[sqnode] (1) at (-1,1.75) {1};
	\node[sqnode] (2) at (4,1.75) {2};
	\node[sqnode] (3) at (1.5,3) {3};
	\node[sqnode] (4) at (1.5,5) {4};
	
	\node[sqnode] (5) at (-1,-3) {5};
	\node[sqnode] (6) at (2.5,-3) {6};
	\node[sqnode] (7) at (2.5,-1.2) {7};
	\node[sqnode] (8) at (-1,-1.2) {8};
	\node[sqnode] (9) at (0.75,1) {9};
	\node[sqnode] (10) at (3.5,-2.3) {10};
	\node[sqnode] (11) at (5,-3) {11};
	
	\node[sqnode] (7') at (2.5,-0.2) {7'}; 
	\node[sqnode] (8') at (-1,-0.2) {8'}; 
	
	\node[blacknode] (b1) at (6,1.5) {$b_1$};
	\node[blacknode] (b2) at (8,0.5) {$b_2$};
	\node[blacknode] (b3) at (8,3) {$b_3$};
	\node[blacknode] (b4) at (6.5,4) {$b_4$};
	\node[blacknode] (b5) at (6.5,-0.5) {$b_5$};
	\node[blacknode] (b6) at (9.5,1.5) {$b_6$};
	
	\node[whitenode] (w1) at (7,1) {$w_1$};
	\node[whitenode] (w2) at (8,1.75) {$w_2$};
	\node[whitenode] (w3) at (7,2.5) {$w_3$};
	
	\node[blacknode] (b7) at (11.5,4) {$b_7$};
	\node[blacknode] (b8) at (14.5,4) {$b_8$};
	\node[blacknode] (b9) at (12.5,1.5) {$b_9$};
	\node[blacknode] (b10) at (11,1.5) {$b_{10}$};
	\node[blacknode] (b11) at (14,1) {$b_{11}$};
	\node[blacknode] (b12) at (15.2,-0.3) {$b_{12}$};	
	\node[blacknode] (b13) at (11,-2.5) {$b_{13}$};
	
	\node[whitenode] (w4) at (13,3.3) {$w_{4}$};
	\node[whitenode] (w5) at (12.7,-0.5) {$w_{5}$};
	\node[whitenode] (w5') at (12,-1.5) {$w_{5'}$}; 
	
	\node[blacknode] (b9') at (12.5,2.4) {$b_{9'}$}; 
	
	\draw
	(1) -- (2) node[midway, above] {$b_5$}
	(2) -- (3) node[midway, above, sloped] {$b_2$}
	(3) -- (1) node[midway, above, sloped] {$b_1$}
	(3) -- (4) node[midway, above, sloped] {$b_3$}
	(4) -- (2) node[midway, above, sloped] {$b_6$}
	(4) -- (1) node[midway, above, sloped] {$b_4$}
	(5) -- (6) node[midway, above, sloped] {$b_{10}$}
	(6) -- (7) node[midway, above, sloped] {$b_{11}$}
	(7) -- (8) node[midway, above, sloped] {$b_{9}$} 
	(7') -- (8') node[midway, above, sloped] {$b_{9'}$} 
	(8) -- (5) node[midway, above, sloped] {$b_{12}$}
	(8') -- (9) node[midway, above, sloped] {$b_7$} 
	(9) -- (7') node[midway, above, sloped] {$b_8$}
	
	(11) -- (10) node[midway, above, sloped] {$b_{13}$}

	(b1) -- (w1)
	(b1) -- (w3)
	(b2) -- (w1)
	(b2) -- (w2)
	(b3) -- (w2)
	(b3) -- (w3)
	(b4) -- (w3)
	(b5) -- (w1)
	(b6) -- (w2)
	
	(b7) -- (w4)
	(b8) -- (w4)
	(b9') -- (w4)
	(b9) -- (w5)
	(b10) -- (w5)
	(b11) -- (w5)
	(b12) -- (w5);
	
	\draw[very thick]
	(b13) -- (w5'); 
	\end{tikzpicture}
    }
\caption{The pair of graph of indices and partition-graph from Figure \ref{fig:loop-graph+G(B,W)}, after the $\circ$-decomposition, and the $\bullet$-decomposition. Note that when we do the $\bullet$-decomposition, $G(B,W)$ is cut along $b_9$, because $w_4$ and $w_5$ are not part of a cycle in $G(B,W)$. The graph now corresponds to $\Graph$ restricted to the four connected components on the right, which is why nodes 7 and 8 were duplicated, and will need to be glued back together later.}
\end{figure}

\begin{prop}\label{prop:cumulant-bullet-dec}
  The leading order term of the cumulant is given by
  \begin{equation*}
    \begin{split}
      \kappa_{l}(\bm{k})
      = N^{\omega^*_{[k]} + 2 - k}\sum_{\substack{B, W \in \Part_{k} \\ {[\bm{k}]} \preceq B \\ {[\bm{k}]}\vee W = 1_{k}}}&\sum_{\substack{R \in \Part_{k}\\R \preceq W\\G(B \vee R, W) \text{ is a tree }\\B \wedge W \preceq R}}2^{\epsilon(B, R)}
      \prod_{w \in W}\fcum_{R\vert_w}(\hat{\mu}_{D_{N}})\\
      \times&\prod_{p_{\bullet} \in \Pi_{\bullet}(B, R)} \# \mathcal{C}(B\vert_{p_{\bullet}}, R\vert_{p_{\bullet}})
      + \order{N^{\omega^*_{[k]} +1 - k}},
    \end{split}
  \end{equation*}
  where $\Pi_{\bullet}(B, R)$ is the $\bullet$-decomposition of $B$ and
  $R$,
  \begin{equation}\label{eq:def-setCombC}
    \mathcal{C}(B, R) = \Biggl\{(\rho, \Graph) \in \CombC^*(B) 
    \colon 
    0_\rho = R\, \Biggr\},
    \end{equation}
    and
    \begin{equation}\label{eq:def-power-2}
    \begin{split}
        \epsilon(B, R) =& \# B \wedge \Pi_{\bullet}(B, R) - \# B\\
        &+ \# \{r \in R \colon \exists b \in B, r \subset b\}- \# \{p_{\bullet} \in \Pi_{\bullet}(B, R) \colon \exists b \in B, p_{\bullet} \subset b\}.
    \end{split}
    \end{equation}
\end{prop}

To prove Proposition \ref{prop:cumulant-bullet-dec}, we make a few
remarks on $\bullet$-decompositions.

\begin{remark}\label{rem:size-Pibullet}
  Let us discuss how big $\Pi_{\bullet}$ can be. A block of
  $\Pi_{\bullet}$ is a union of blocks of $R$ that are necessarily in a
  same connected component of $G(B, R)$. Hence, we get $\Pi_{\bullet} \preceq B \vee R$.
\end{remark}
The $\bullet$-decomposition $\Pi_{\bullet}$ may be characterized using
the fact that $G(B, \Pi_{\bullet})$ is a forest.
\begin{lemma}\label{lem:charac-Pibullet-forest}
  Let $B, R \in \Part(S)$. Then, the $\bullet$-decomposition
  $\Pi_{\bullet}$ of $G(B, R)$ is the finest partition $\Pi$ that satisfies
  \begin{equation*}
    R \preceq \Pi \quad \text{ and } \quad G(B, \Pi) \text{ is a forest. }
  \end{equation*}
\end{lemma}
\begin{proof}
  We first show that $\Pi_{\bullet}$ satisfies the two conditions. It is
  clear by definition that $\Pi_{\bullet}$ is coarser than $R$. Then, we
  notice that if there is a cycle in $G(B, \Pi_{\bullet})$ that contains two
  distinct blocks $p_{1}$ and $p_{2}$, then there exists
  $r_{1}, r_{2} \in R$ such that $r_{1} \subset p_{1}$ and $r_{2} \subset p_{2}$
  with $r_{1}$ and $r_{2}$ part of a same cycle in $G(B, R)$. This
  contradicts the definition of $\Pi_{\bullet}$ as $r_{1}\cup r_{2}$ would then
  be contained in a same block of $\Pi_{\bullet}$. Thus, $G(B, \Pi_{\bullet})$ is a
  forest.

  Assume that there exists $\Pi'$ such that $R \preceq \Pi'$ and
  $G(B, \Pi')$ is a forest. If for all $r_{1}, r_{2} \in R$ and
  $p_{1}, p_{2} \in \Pi'$ with $r_{1} \subset p_{1}$,
  $r_{2} \subset p_{2}$, and $p_{1} \neq p_{2}$ we have that there is
  no cycle in $G(B, R)$ containing both $r_{1}$ and $r_{2}$, then we
  immediately have that $\Pi_{\bullet} \preceq \Pi'$.

  However, if there exists $r_{1}, r_{2} \in R$ and $p_{1}, p_{2} \in \Pi'$
  with $r_{1} \subset p_{1}$, $r_{2} \subset p_{2}$, and
  $p_{1} \neq p_{2}$, with $r_{1}$ and $r_{2}$ contained in a same
  cycle in $G(B, R)$, then this immediately implies that there is a
  cycle in $G(B, \Pi')$ and this contradicts the hypothesis that
  $G(B, \Pi')$ is a forest.

  Hence, any partition $\Pi'$ that satisfies $R \preceq \Pi'$ and such that $G(B, \Pi')$ is a tree is coarser than $\Pi_{\bullet}$. This concludes the proof.
\end{proof}

In the sequel, we consider the $\bullet$-decomposition $\Pi_{\bullet}$
of $G(B, \rho)$. Then, a loop-graph $(\rho, \Graph)$ may be
decomposed into its $\bullet$-irreducible component
$\Bigl((\rho\vert_{C}, \Graph\vert_{C}); C \in \Pi_{\bullet}\Bigr)$.

Let us now discuss how the exponent of a loop-graph
$(\rho, \Graph) \in \CombC(B)$ can be rewritten using the
$\bullet$-decomposition.
\begin{lemma}\label{lem:exp-cc-bullet}
  Let $(\rho, \Graph) \in \CombC(B)$. We have
 \begin{equation}\label{eq:exponent-decomposition}
    \omega(\rho, \Graph) = \sum_{C \in \Pi_{\bullet}}\omega(\rho\vert_{C}, \Graph\vert_{C}).
\end{equation}   
\end{lemma}

\begin{proof}
  First, notice that if $C_{1}$ and $C_{2}$ are two distinct blocks of
  $\Pi_{\bullet}$, then the graphs $\Graph\vert_{C_{1}}$ and
  $\Graph\vert_{C_{2}}$ are subgraphs of $\Graph$ that share at most
  one edge (otherwise $G(B, \Pi_{\bullet})$ would not be a forest, in
  contradiction of Lemma \ref{lem:charac-Pibullet-forest}). Hence,
  $\# V(\Graph\vert_{C_{1}}) + \# V(\Graph\vert_{C_{2}}) = \# V(\Graph\vert_{C_{1}\cup C_{2}}) + 2$
  if there exists $b \in B$ such that $(b, C_{1})$ and $(b, C_{2})$
  are edges of $G(B, \Pi_{\bullet})$, and
  $\# V(\Graph\vert_{C_{1}}) + \# V(\Graph\vert_{C_{2}}) = \# V(\Graph\vert_{C_{1}\cup C_{2}})$
  otherwise. We deduce that
  \begin{equation*}
    \begin{split}
      \# V(\Graph)
      &= \sum_{C \in \Pi_{\bullet}}\# V(\Graph\vert_{C}) - 2 \Bigl( \# (B \wedge \Pi_{\bullet}) - \# B \Bigr)\\
      &= \sum_{C \in \Pi_{\bullet}}\# V(\Graph\vert_{C}) + 2 \Bigl( \# (B \vee \Pi_{\bullet}) - \# \Pi_{\bullet} \Bigr)\\
      &= \sum_{C \in \Pi_{\bullet}}\# V(\Graph\vert_{C}) + 2 \Bigl( \# (B \vee 0_{\rho}) - \# \Pi_{\bullet} \Bigr),
    \end{split}
  \end{equation*}
  where we used Lemma \ref{lem:charac-Pibullet-forest} in the second
  line and Remark \ref{rem:size-Pibullet} in the third line. Plugging
  in Definition \ref{def:exponent}, and using that
    $0_\rho \preceq \Pi_\bullet$, this gives that the exponent of
  $(\rho, \Graph)$ is
  \begin{equation*}
    \begin{split}
      \omega(\rho, \Graph) &= \sum_{C \in \Pi_{\bullet}} \Bigl( \# V(\Graph\vert_{C}) + \# \rho\vert_{C}\Bigr) - 2\# \Pi_{\bullet} = \sum_{C \in \Pi_{\bullet}} \Bigl( \# V(\Graph\vert_{C}) + \# \rho\vert_{C} - 2\Bigr)\\
      &= \sum_{C \in \Pi_{\bullet}}\omega(\rho\vert_{C}, \Graph\vert_{C}).\qedhere
    \end{split}
\end{equation*}
\end{proof}

Lemma \ref{lem:exp-cc-bullet} shows that we may consider only the
$\bullet$-irreducible loop-graphs, i.e.\ the partitions
$B \in \Part(S)$ and the loop-graphs
$(\rho, \Graph) \in \CombC(B)$ such that $G(B, 0_{\rho})$ is
$\bullet$-irreducible.

Conversely, we can glue a family of $\bullet$-irreducible
loop-graphs together to construct a new loop-graph. There are however several ways to do so.
\begin{lemma}\label{lem:suffice-irreducible}
  Let $B, R \in \Part(S)$. Let $\Pi_\bullet$ be the $\bullet$-decomposition of $G(B, R)$ and set
  $c_{\bullet} = \# \Bigl\{ C \in \Pi_\bullet \colon \exists b \in B, C \subset b \Bigr\}$.
  Then, we have
  \begin{equation*}
    \begin{split}
      2^{\# \Pi \wedge B - c_{\bullet}}\prod_{p_\bullet \in \Pi_\bullet} &\# \left\{ (\rho_{p_\bullet}, \Graph_{p_\bullet}) \in \CombC(B\vert_{p_\bullet}) 
      \colon 
        0_{\rho_{p_\bullet}} = R\vert_{p_\bullet} \right\}\\
                                 = &2^{\# B - \# B \cap \Pi_\bullet}\# \Bigl\{(\rho, \Graph) \in \CombC(B) \colon
                                     0_{\rho} = R\Bigr\}.    \end{split}
  \end{equation*}
\end{lemma}
\begin{proof}
  Let us define the loop-graph $(\rho, \Graph)$ from
  $(\rho_{p_\bullet}, \Graph_{p_\bullet}), p_\bullet \in \Pi_\bullet$. We set
  \begin{equation*}
    \rho = \prod_{p_\bullet \in \Pi_\bullet}\rho_{p_\bullet}.
  \end{equation*}
  Note that $0_{\rho} = R$. The graph $\Graph$ is obtained as
  follows. We start by making each of the graph $\Graph_{p_\bullet}$ into a
  graph with oriented edges. To do so, we choose an orientation for
  each edge. Since edges are labelled the number of oritation depends on wether $\Graph_{p_\bullet}$ is reduced to an edge or not. In the particular case where $\Graph_{p_\bullet}$ is
  reduced to a single edge, i.e.\ $\exists b \in B, p_\bullet \subset b$, there is only one choice
  of orientation. Otherwise, there are $2$ choices per edge. We
  construct the graph $\Graph$ by identifying some edges of the graphs
  $\Graph_{p_\bullet}$ in a way that preserves the orientation in the following
  way.

  Let $b \in B$, the partition $(\Pi \wedge B)\vert_{b}$ can be written as
  $(\Pi \wedge B)\vert_{b} = \left\{ b_{1}, \ldots, b_{c} \right\}$ with $c \geq 1$ and such that there exists $p_1, \ldots, p_c \in \Pi_\bullet$ with $b_{i} \subset p_{i} \in \Pi_\bullet$ for all $1 \leq i \leq c$. Then, we identify in
  the orientation-preserving way the edges
  $e_{\Graph_{p_{1}}}(b_{1}), \ldots, e_{\Graph_{p_{c}}}(b_{c})$ and
  label the resulting edge by $b$. In this way, we obtain a graph
  $\Graph$ with oriented edges such that for all $p_\bullet \in \Pi_\bullet$,
  $\Graph_{p_\bullet} = \Graph\vert_{p_\bullet}$. Notice that by Lemma \ref{lem:charac-Pibullet-forest}, $G(B, \Pi_\bullet)$ is a forest and thus two graphs $\Graph_{p_\bullet}$ and $\Graph_{p_\bullet'}$ are glued along at most one edge. This guarantees that the gluing is possible.

  Given $B$ and $R$, and having added orientation of edges, this mapping is a bijection. The inverse of this bijection is
  the restriction of $\Graph$ to the blocks of $\Pi_\bullet$.

  The quantity $c_{\bullet}$ is the number of blocks $p_\bullet \in \Pi$ such that
    $\Graph_{p_\bullet}$ is reduced to an edge: this implies that there are
    $2^{\# B \wedge \Pi_\bullet - c_{\bullet}}$ choices of orientations for the edges of
    the graphs $\Graph_{p_\bullet}$. Furthermore, there are two choice of
    orientation of $\Graph$ for each non isolated edge. The number of
    isolated edges is $\# B \cap \Pi_\bullet$: it is the number of graph
    $\Graph_{p_\bullet}$ reduced to an edge that are not going to be glued to
    any other graph. Hence, we have $2^{\# B - \# B \cap \Pi_\bullet}$ choices of
    orientation for $\Graph$. This gives the equality.
\end{proof}

\begin{proof}[Proof of Proposition \ref{prop:cumulant-bullet-dec}]
  Let us rewrite the expression computed in Proposition \ref{prop:cumulant-circ-dec}. We start by making explicit the power of $2$ appearing in the weight $\frac{\Tr_{\rho\vert_{p_{\circ}}}(\bm{A}^{\Graph})}{\# \Aut(\Graph)}$: by Lemmata \ref{lem:auto-graph} and \ref{lem:compute-trace} we have
  \begin{equation*}
    \frac{\Tr_{\rho\vert_{p_{\circ}}}(\bm{A}^{\Graph \vert_{p_{\circ}}})}{\# \Aut(\Graph \vert_{p_{\circ}})} = 2^{\# \{r \in 0_{\rho}\vert_{p_{\circ}} \colon \exists b \in B, r \subset b\} - \# \{ b \in B \colon p_{\circ} \subset b\}},
  \end{equation*}
    where the restriction of $\Graph$ to a block $p_\circ$ is defined in Definition \ref{def:restriction-graph}.
    
  Note that by Remark
  \ref{rem:size-Pibullet}, $\Pi_{\bullet} \preceq \Pi_{\circ}$, i.e.\ the
  $\bullet$-decomposition is finer than the $\circ$-decomposition. We consider
  the $\bullet$-decomposition $\Pi_{\bullet}$ of $G(B, R)$. Using Lemma \ref{lem:suffice-irreducible} with
  $\Pi = \Pi_{\bullet}(B, R)$, we get
  \begin{equation*}
    \begin{split}
     \prod_{p_{\circ} \in \Pi_{\circ}}\# \Biggl\{(\rho, \Graph) &\in \CombC^{*}(B\vert_{p_{\circ}}) \colon \begin{aligned}
      &0_{\rho} = R\vert_{p_{\circ}}\\
      &\Graph \text{ connected }
    \end{aligned}\Biggr\}\\
    &= 2^{C} \prod_{p_{\bullet} \in \Pi_{\bullet}}\# \Biggl\{(\rho, \Graph) \in \CombC^{*}(B\vert_{p_{\bullet}}) 
    \colon 
    0_{\rho} = R\vert_{p_{\bullet}}\Biggr\}
    \end{split}
  \end{equation*}
  where $C = \# \Pi_{\bullet} \wedge B - \# B - c_{\Pi} + \# \Pi_{\bullet}\cap B$.
  It remains to simplify the powers of $2$: we observe that
  \begin{equation*}
    \# \Pi_{\bullet} \cap B = \# \Pi_{\circ} \cap B
  \end{equation*}
  and thus that
  \begin{equation*}
    \prod_{p_{\circ} \in \Pi_{\circ}}2^{\# \{b \in B \colon b \subset p_{\circ}\}} = 2^{\# R \cap B}.
  \end{equation*}
  The result follows by gathering all of the terms together.
\end{proof}

\section{Characterization of leading loop-graphs}
\label{sec:char-lead-comb}

To find the leading order of the cumulant \eqref{eq:leading-cumulant},
we need to characterize the leading loop-graphs. Using the
$\bullet$-decomposition, we have seen in Section
\ref{sec:bullet-decomposition} that it is sufficient to consider only
$\bullet$-irreducible loop-graphs. Depending on what is more
convenient, we will consider loop-graphs that may or may not
be $\bullet$-irreducible. In this section, $B$ will always be a
partition of a finite set $S$ with blocks of even size.

We will now describe the set $\mathcal{C}(B, R)$ introduced in \eqref{eq:def-setCombC}, which appears as one of the main terms in the leading order of the cumulant given in Proposition \ref{prop:cumulant-bullet-dec}. For this, we will first describe the leading loop-graphs and
compute the leading exponent $\omega^{*}_{[k]}$.

We are going to show that the $\bullet$-irreducible leading
loop-graphs are characterized by three properties, which we
now give.
\begin{definition}\label{def:prop-combinatorial-couples}
  Let $S$ be a finite set of even size and $B \in \Part(S)$ with
  blocks of even size. Let $(\rho, \Graph) \in \CombC(B)$. We define
  three properties
  \begin{enumerate}[label=(\Alph*)]
    \setcounter{enumi}{12}
    \item\label{itm:mult} The edges of $G(B, \rho)$ have multiplicity $1$ or $2$.
    \setcounter{enumi}{3}
    \item\label{itm:black-edges} For all $b \in B$
          \begin{itemize}
            \item either there exists a unique edge $(b, w)$ incident
                  to $b$ and $\#(b, w) = 2$,
            \item or there exists exactly two distinct edges $(b, w_{1})$ and
                  $(b, w_{2})$ incident to $b$ with
                  $\# (b, w_{1}) = \# (b, w_{2}) = 1$.
                \end{itemize}
    \setcounter{enumi}{15}
    \item\label{itm:planar} The graph $\Graph$ admits a structure of a planar maps and the contours of its faces are given by the
          paths $\gamma_{\pi}$ for $\pi \in \Cyc(\rho)$.
  \end{enumerate}
\end{definition}
We are going to show the following result.
\begin{prop}[Characterization of the leading loop-graphs]\label{prop:charac-leading}
  Let $S$ be a finite set of even size and $B \in \Part(S)$ be a
  partition with blocks of even size. A loop-graph
  $(\rho, \Graph) \in \CombC(B)$ is leading if and only if each of its
  $\bullet$-irreducible component satisfies properties
  \ref{itm:black-edges} and \ref{itm:planar}.
  Furthermore, $\omega_{S}^{*} = \frac{\# S}{2}$.
\end{prop}


\begin{remark}[$\bullet$-decomposition and separability]\label{rem:separability}
    When property \ref{itm:black-edges} is satisfied, the notion of $\bullet$-irreducibility is related to the notion of non-separability. Indeed, the graph $G(B, \rho)$ can be seen as a graph $H$ with one color by keeping only the blocks of $0_\rho$ and putting an edge between two of them if and only if there is a block of $B$ that contains an element of each of the blocks. The graph $G(B,\rho)$  
    is $\bullet$-irreducible if and only if any two white vertices (i.e.\ cycles of $\rho$) are in a same cycle of $H$. This is equivalent to $H$ being non-separable.
\end{remark}

\paragraph{Multiplicities in \texorpdfstring{$G(B, \rho)$}{G(B, R)}}

We consider first the multiplicities of the edges in a graph $G(B, \rho)$.
\begin{lemma}\label{lem:mult-012}
  If $(\rho, \Graph) \in \CombC^{*}(B)$ is a loop-graph of
  size $n \geq 1$, then it satisfies \ref{itm:mult}, i.e.\ for all
  $(b, w) \in B \times 0_{\rho}$ we have
  \begin{equation*}
    \# \left( b, w \right) \in \left\{ 0, 1, 2 \right\}.
  \end{equation*}
  Furthermore, if $\# (b, w) = 2$ then the two elements of $b \cap w$ are
  in the support of a same cycle of $\rho$.
\end{lemma}
\begin{proof}
  Let $(\rho, \Graph) \in \CombC^{*}(B)$, and assume that there exists
  an edge $(b, w)$ in $G(B, 0_{\rho})$ such that $\# (b, w) \geq 3$.

  The set $b \cap w$ is contained in the support of a cycle $\pi$ of $\rho$.
  We denote by $u_{1}, \ldots, u_{m}$ the $m = \# (b \cap w)$ elements of
  $b \cap w$. The cycle $\pi$ corresponds to a loop $\gamma_{\pi}$ in $\Graph$.
  Since $m \geq 3$, the edge $b$ is traversed by $\gamma_{\pi}$ twice in a same
  direction by $\gamma_{\pi}$, say at the indices $u_{1}$ and $u_{2}$. The
  cycle $\pi$ can thus be written
  \begin{equation*}
    \pi = \cycle{u_{1}, v_{1,1}, \ldots, v_{1,l_{1}}, u_{2}, v_{2, 1}, \ldots, v_{2, l_{2}}},
  \end{equation*}
  with $l_{1}, l_{2} \geq 0$ and $(v_{i, j})$ elements of $\Supp \pi$.
  Introduce
  \begin{equation*}
    \pi' = \cycle{u_{1}, u_{2}}\cycle{v_{1, 1}, \ldots, v_{1, l_{1}}, v_{2, l_{2}}, \ldots, v_{2, 1}}.
  \end{equation*}
  These two cycles define a pair of loops in $\Graph$. We set
  \begin{equation*}
    \rho' = \pi'\rho\vert_{[n] \setminus \Supp \pi}.
  \end{equation*}
  We obtain a new loop-graph $(\rho', \Graph)$ with $\Graph$
  unchanged and $\#\rho' = \# \rho + 1$
  \begin{equation*}
    \omega(\rho', \Graph) = \omega(\rho, \Graph) + 1.
  \end{equation*}
  This contradicts the fact that $(\rho, \Graph)$ is a leading loop-graph.
  Hence, $\# (b, w) \leq 2$.
\end{proof}

\begin{lemma}\label{lem:black-two-1}
  Let $(\rho, \Graph) \in \CombC(B)$, and assume that the edges of
  $G(B, 0_{\rho})$ are of multiplicity $1$ or $2$. For every black vertex
  $b$,
  \begin{equation*}
    d_{1}(b) \coloneq \# \left\{ w \in 0_{\rho} \colon \#(b, w) = 1 \right\}
  \end{equation*}
  is even.
\end{lemma}
\begin{proof}
  Since the blocks of $B$ are of even size, we have that
  \begin{equation*}
    \sum_{w'} \# (b, w)
  \end{equation*}
  is even. Hence, there cannot be an odd number of white vertices $w$
  with $\#(b, w) = 1$.
\end{proof}

\paragraph{Tree-like and cycle-like edges}

Given $(\rho, \Graph)$ a leading loop-graph, the multiplicity
of an edge of $G(B, \rho)$ tells us about the topological structure of
the graph: that is if the edge is part of a cycle or not. Let us
explain why.

\begin{definition}[Tree-like and cycle-like edges]\label{def:type-edge}
  Let $B$ and $R$ be two partitions of $[n]$. Let $(b, w)$ be an edge
  of $G(B, R)$. We say that $(b, w)$ is tree-like if when it is
  removed from $G(B, R)$, the number of connected components of
  $G(B, R)$ increases. We say that $(b, w)$ is cycle-like if it is
  not tree-like.
\end{definition}

\begin{remark}[The case of $\bullet$-irreducible loop-graphs]\label{rem:irr-tree}
  Let $(\rho, \Graph) \in \CombC(B)$ be $\bullet$-irreducible. Then,
  if an edge $(b, w)$ is tree-like, this means that when removing $b$
  from $G(B, \rho)$ the graph is cut into $c \geq 1$ connected components
  $G_{1}, \ldots, G_{c}$. Denote by $S_{1}, \ldots, S_{m}$ the set of
  indices defined by
  \begin{equation*}
    S_{i} = \bigsqcup_{w \text{ white vertex of } G_{i}}w.
  \end{equation*}
  These sets define a partition
  $\tilde{\Pi} = \left\{ S_{1}, \ldots, S_{c} \right\}$.
  Observe that $0_{\rho} \preceq \tilde{\Pi}$ and that two blocks of $0_{\rho}$ contained in
  different blocks of $\tilde{\Pi}$ cannot be part of a cycle in $G(B,\rho)$. Hence, they are necessarily in different blocks
  of $\Pi_{\bullet}$, the $\bullet$-decomposition of $G(B, \rho)$. Thus we have
  $\Pi_{\bullet} \preceq \tilde{\Pi}$. This implies that $c = 1$ and that
  $b$ is a leaf in $G(B, \rho)$, i.e.\ a vertex of degree $1$.
\end{remark}

\begin{lemma}\label{lem:mult-2-tree}
  Let $(\rho, \Graph) \in \CombC^{*}(B)$. If an edge $(b, w)$ of
  $G(B, 0_{\rho})$ is of multiplicity $2$ then it is tree-like.
\end{lemma}
\begin{proof}
  Assume that $(b, w) \in B \times 0_{\rho}$ is of multiplicity $2$ and
  cycle-like. Let $\left\{ u_{1}, u_{2}\right\} = b \cap w$ and
  $\pi = \rho\vert_{w}$. The latter cycle can be written
  \begin{equation*}
    \pi = \cycle{u_{1}, v_{1, 1}, \ldots, v_{1, l(1)}, u_{2}, v_{2, 1}, \ldots, v_{2, l(2)}},
  \end{equation*}
  with $l(1), l(2) \geq 0$. Since $(b, w)$ is cycle-like, there exists
  $b' \neq b$ such that there is a path in $G(B, \rho)$ between $b$
  and $b'$ that does not go through the edge $(b, w)$. We can assume
  without loss of generality that
  $b' \cap \left\{ v_{2, i} \right\}_{1 \leq i \leq l(2)} \neq \emptyset$.

  We define a new permutation $\rho'$ as follows.
  If $\gamma_{\pi}$ traverses the edge $e(b)$ twice in the same direction, we
  set
  \begin{equation*}
    \rho' = \rho\vert_{[n] \setminus \Supp \pi}\cycle{u_{1}, v_{1, 1}, \ldots, v_{1, l(1)}}\cycle{u_{2}v_{2, 1}, \ldots, v_{2, l(2)}},
  \end{equation*}
  and otherwise, we set
  \begin{equation*}
    \rho' = \rho\vert_{[n] \setminus \Supp \pi}\cycle{u_{2}, u_{1}, v_{1, 1}, \ldots, v_{1, l(1)}}\cycle{v_{2, 1}, \ldots, v_{2, l(2)}}.
  \end{equation*}
  In both cases, the new graph $G(B, \rho')$ has as much connected
  component as $G(B, 0_{\rho})$, i.e.
  $\# \left( B \vee 0_{\rho} \right) = \# \left( B \vee \rho' \right)$.
  In the second case, it follows from the fact that $G(B, \rho')$
  contains a path between
  $\left\{ u_{2}, u_{1}, v_{1, 1}, \ldots, v_{1, l(1)} \right\}$ and
  $\left\{ v_{2, 2}, \ldots, v_{2, l(2)} \right\}$, by our choice of
  cycles. Hence, $(\rho', \Graph) \in \CombC(B)$ with
  \begin{equation*}
    \omega(\rho', \Graph) \geq \omega(\rho, \Graph) + 1.
  \end{equation*}
  This contradicts the fact that $(\rho, \Graph)$ is a leading loop-graph.
\end{proof}
\begin{lemma}\label{lem:tree-implies-2}
  Let $(\rho, \Graph) \in \CombC^{*}(B)$. Let $(b, w) \in B \times 0_{\rho}$
  be a tree-like edge. Then, $\#(b, w) = 2$.
\end{lemma}
\begin{proof}
  Let us assume first that $(\rho, \Graph) \in \CombC^{*}(B)$ is
  $\bullet$-irreducible and satisfies \ref{itm:mult}. In that case,
  Remark \ref{rem:irr-tree} implies that $b$ is a leaf in $G(B, \rho)$
  and thus that $\# (b, w) = \# b$. Since $\# b$ is even and that
  \ref{itm:mult} implies $\# (b, w) \in \left\{ 1, 2 \right\}$, it
  follows that $\# (b, w) = \# b = 2$.

  If $(\rho, \Graph)$ is not $\bullet$-irreducible, we consider its
  $\bullet$-decomposition $\Pi_{\bullet}$. For each $C \in \Pi_{\bullet}$,
  $G(B\vert_{C}, \rho\vert_{C})$ is a subgraph of $G(B, \rho)$ which
  satisfies \ref{itm:mult} by Lemma \ref{lem:mult-012}. Since $(\rho\vert_{C}, \Graph\vert_{C})$ is
  $\bullet$-irreducible, the result follows from the
  $\bullet$-irreducible case.
\end{proof}

\paragraph{Black vertices in leading $\bullet$-irreducible loop-graphs}

\begin{prop}\label{prop:shape-irr-couple}
  Let $(\rho, \Graph) \in \CombC^{*}(B)$ be $\bullet$-irreducible.
  Then, it satisfies \ref{itm:black-edges}, i.e.\ every black vertex
  $b \in B$ in $G(B, \rho)$ is
  \begin{itemize}
    \item either there exists a unique edge $(b, w)$ incident to $b$
    and $\#(b, w) = 2$,
    \item or there exists two distinct edges $(b, w_{1})$ and $(b, w_{2})$ incident to $b$ with $\# (b, w_{1}) = \# (b, w_{2}) = 1$.
  \end{itemize}
  In all cases, we have $\# b = 2$.
\end{prop}
\begin{proof}
  We are going to show that if $(\rho, \Graph) \in \CombC^{*}(B)$ is a
  $\bullet$-irreducible loop-graph, then for all $b \in B$,
  $d_{1}(b) \in \{ 0, 2\}$. The result follows from this and Remark
  \ref{rem:irr-tree}.

  We proceed by contradiction and assume that $d_{1}(b) \geq 4$. Note
  that $d_{1}(b) \neq 3$ since by Lemma \ref{lem:black-two-1},
  $d_{1}(b)$ is even. In that case, Remark \ref{rem:irr-tree} implies
  that there is no edge of multiplicity $2$ connected to $b$ and Lemma
  \ref{lem:mult-012} implies that the edges connected to $b$ are of
  mulitiplicity $1$. Denote by $w_{1}, \ldots, w_{d_{1}(b)}$ the
  vertices that are connected to $b$. Write
  $\pi_{i} = \rho\vert_{w_{i}}$ for $1 \leq i \leq d_{1}(b)$. In cycle
  notation, we write
  \begin{equation*}
    \pi_{i} = \cycle{u_{i}, v_{i, 1}, \ldots, v_{i, l(i)}},
  \end{equation*}
  for $l(i) \geq 2$ and $v_{i, 1}, \ldots, v_{i, l(i)} \in w_{i}$.

  We construct a new loop-graph $(\rho', \Graph')$. We set
  \begin{equation*}
    \rho' = \rho\vert_{[n]\setminus \bigcup_{i}\Supp \pi_{i}} \prod_{i=1}^{d_{1}(b)}\cycle{v_{i, 1}, \ldots, v_{i, l(i)}} \prod_{i=1}^{d_{1}(b)/2}\cycle{u_{2i-1}, u_{2i}},
  \end{equation*}
  and we modify the graph $\Graph$ into the graph $\Graph'$ as
  follows. Let $v_{1}$ and $v_{2}$ be the two vertices connected to
  $e(b)$ in $\Graph$. We may choose that $v_{1} = v_{1}'$. We contract
  $v_{1}$ and $v_{2}$ so as to remove the edge $e(b)$ from $\Graph$.

  We add a three new new vertices $v, v_{+}, v_{-} \notin V(\Graph)$
  and define the map
  \begin{equation*}
    {\rm contr}_{v_{1},v_{2} \to v}\colon \tilde{v} \mapsto
    \begin{cases}
      v & \text{ if } \tilde{v} \in \left\{ v_{1}, v_{2} \right\}\\
      \tilde{v} & \text{ otherwise. }
    \end{cases}
  \end{equation*}
  We extend this map to elements of $E(\Graph)$ by
  \begin{equation*}
    {\rm contr}_{v_{1},v_{2} \to v}(\{\tilde{v}, \tilde{v}'\}) = \left\{ {\rm contr}_{v_{1},v_{2} \to v}(\tilde{v}), {\rm contr}_{v_{1},v_{2} \to v}(\tilde{v}') \right\}.
  \end{equation*}
  Note that for all edge $e \neq e_{\Graph}(b)$,
  ${\rm contr}_{v_{1},v_{2} \to v}(e)$ is a set of size two, and thus
  a well-defined edge. The graph $\Graph'$ is defined as follows. We
  set
  \begin{equation*}
    \begin{split}
      V(\Graph') &\coloneq V(\Graph) \sqcup \left\{ v, v^{+}, v^{-}\right\}\\
      E(\Graph') &\coloneq {\rm contr}_{v_{1},v_{2} \to v}\Bigl(E(\Graph)\Bigr) \sqcup \left\{ \left\{ v_{-}, v_{+} \right\} \right\}.
    \end{split}
  \end{equation*}
  Let us discuss the labelling of the edges of $\Graph'$. We label the
  edge $\left\{ v_{-}, v_{+} \right\}$ by $b$. Then, for each
  $e' \in {\rm contr}_{v_{1},v_{2} \to v}\Bigl(E(\Graph)\Bigr)$, there
  exists $b_{1}, \ldots, b_{k}, k \geq 1$ blocks of $B$ such that
  \begin{equation*}
    {\rm contr}_{v_{1},v_{2} \to v}^{-1}(e') = \{e_{\Graph}(b_{1}), \ldots, e_{\Graph}(b_{k})\}.
  \end{equation*}
  We label $e'$ by $b_{1} \cup \cdots \cp b_{k}$. Hence, the edges of
  $\Graph'$ are labelled by the blocks of a partition $B'$ that is
  coarser than $B$.

  The resulting loop-graph $(\rho', \Graph')$ is a loop-graph such
  that $\#\rho' = \# \rho + d_{1}(b)/2$,
  $\# V(\Graph') = \# V(\Graph) + 1$, and $\Graph'$ has one more
  connected component than $\Graph$. Hence,
  \begin{equation*}
    \omega(\rho', \Graph') = \omega(\rho, \Graph) + d_{1}(b)/2 - 1.
  \end{equation*}
  Since $d_{1}(b) \geq 4$, this contradicts the fact that $(\rho, \Graph)$
  is a leading loop-graph. Hence, $d_{1}(b) \in \{0, 2\}$.
\end{proof}

\paragraph{The exponent of $\bullet$-irreducible loop-graphs}
\begin{lemma}\label{lem:lower-bound-vertices}
  Let $n \geq 2$ be even and $B$ be a partition of a finite set $S$
  with blocks of size $2$. There exists a $\bullet$-irreducible loop-graph
  $(\rho, \Graph) \in \CombC(B)$ with
  \begin{equation*}
    \omega(\rho, \Graph) = \frac{\# S}{2}.
  \end{equation*}
  In particular, $\omega^{*}_{S} \geq \frac{\# S}{2}$.
\end{lemma}
\begin{proof}
  Assume for simplicity that $S = [n]$ (otherwise take any bijection
  $S \to [\# S]$) the blocks of $B$ are $\{2i-1, 2i\}$ for
  $1 \leq i \leq n/2$. We choose $\rho = \cycle{1, \ldots, n}$, and
  $\Graph$ to be the star graph with $n/2 + 1$ vertices and $n/2$
  edges. We thus have
  \begin{equation*}
    \omega(\rho, \Graph) = (n/2 + 1) + 1 - 2 = \frac{n}{2}.\qedhere
  \end{equation*}
\end{proof}

\begin{lemma}\label{lem:exp-bullet-irr}
  Let $(\rho, \Graph) \in \CombC(B)$ be a $\bullet$-irreducible loop-graph that satisfies \ref{itm:black-edges}.
  Then, in satisfies  $\Graph$ can be embedded in a closed orientable surface of
  genus $g \geq 0$, i.e.\ can be given the structure of a map of genus
  $g$. Furthermore, we have
  \begin{equation*}
    \omega(\rho, \Graph) = \frac{\# S}{2} - 2g.
  \end{equation*}
\end{lemma}
\begin{proof}
        Let us explain how $\Graph$ may be given a structure of map. We construct the underlying topological surface by gluing together polygons corresponding to the cycles of $\rho$ as we now explain. To each cycle of $\rho$, say of length $l$, we associate a polygon with $l$ edges. The edges of this polygon inherit a labelling by blocks of $B$, and each vertex of the polygon corresponds to a vertex in $\Graph$. Given a block $b \in B$, condition \ref{itm:black-edges} implies that there are exactly two edges of polygons that are labelled by $b$.

        To construct the surface, we glue polygons along edges corresponding to the same block of $b$, in such a way that the corresponding vertices in $\Graph$ match. This construction yields a well-defined surface, see \cite[Section 3.1]{mohar_graphs_2001} for more details.

  This shows that $\Graph$ can be embedded in a surface, and hence can
  be given the structure of a map with $\# V(\Graph)$ vertices,
  $\# E(\Graph) = \# B$ edges, and $\# \rho$ faces. Euler formula \eqref{eq:euler} entails
  \begin{equation*}
    \# V(\Graph) - \# B + \# \rho = 2 - 2g
  \end{equation*}
  where $g$ is the genus of the surface $\Graph$ is embedded in.
  Finally, since $(\rho, \Graph)$ satisfies \ref{itm:black-edges}, we
  have $\# B = \# S / 2$. This means that
  \begin{equation*}
    \omega^{*}_{S} = \omega(\rho, \Graph) = \# V(\Graph) + \# \rho - 2 = \frac{\# S}{2} - 2g\qedhere
  \end{equation*}
\end{proof}

\begin{prop}\label{prop:leading-exponent}
  We have for all finite set $S$ of even size that
  \begin{equation*}
    \omega^{*}_{S} = \frac{\# S}{2}.
  \end{equation*}
\end{prop}
\begin{proof}
  Let $B$ be a partition of $S$ with blocks of even size and
  $(\rho, \Graph) \in \CombC^{*}(B)$. Let $\Pi_{\bullet}$ the
  $\bullet$-decomposition of $G(B, 0_{\rho})$. By Lemma \ref{lem:mult-012}, each $\bullet$-irreducible
  component $(\rho\vert_{C}, \Graph\vert_{C})$ satisfies \ref{itm:black-edges}.
  Hence, by Lemma \ref{lem:exp-bullet-irr} we have for all
  $C \in \Pi_{\bullet}$
  \begin{equation*}
    \omega(\rho\vert_{C}, \Graph\vert_{C}) \leq \frac{\# C}{2} \quad \text{for all } C \in \Pi_{\bullet}.
  \end{equation*}
  Hence, we have one the one hand that using
  \eqref{eq:exponent-decomposition}
  \begin{equation*}
    \omega^{*}_{S} = \omega(\rho, \Graph) \leq \sum_{C \in \Pi_{\bullet}}\omega(\rho\vert_{C}, \Graph\vert_{C}) \leq \frac{\# S}{2},
  \end{equation*}
  with equality if and only if $G(B, \Pi_{\bullet})$ is a tree.
  On the other hand, Lemma \ref{lem:lower-bound-vertices} implies
  \begin{equation*}
    \omega^{*}_{S} \geq \frac{\# S}{2}.
  \end{equation*}
  This gives the result.
\end{proof}
We can finally prove Proposition \ref{prop:charac-leading}.
\begin{proof}[Proof of Proposition \ref{prop:charac-leading}]
  Let $(\rho, \Graph) \in \CombC^{*}(B)$. Let $\Pi_{\bullet}$ be its
  $\bullet$-decomposition. Recall that we have by
  \eqref{eq:exponent-decomposition} that
  \begin{equation*}
    \omega_{S}^{*} = \omega(\rho, \Graph) = \sum_{C \in \Pi_{\bullet}} \omega(\rho\vert_{C}, \Graph\vert_{C}).
  \end{equation*}
  By Lemma \ref{lem:exp-bullet-irr}, each $\bullet$-irreducible
  component $(\rho\vert_{C}, \Graph\vert_{C})$ of $(\rho, \Graph)$ can be
  given a structure of map of a given genus $g_{C}$. The contour of
  the faces of this map are given by the paths
  $\gamma_{\pi}, \pi \in \Cyc(\rho\vert_{C})$. We get
  \begin{equation*}
    \omega_{S}^{*} = \omega(\rho, \Graph) = \sum_{C \in \Pi_{\bullet}} \frac{\# C}{2} - 2g_{C} = \frac{\# S}{2} - 2\sum_{C \in \Pi_{\bullet}} g_{C}.
  \end{equation*}
  Proposition \ref{prop:leading-exponent} then gives
  \begin{equation*}
    \omega_{S}^{*} = \frac{\# S}{2} = \frac{\# S}{2} - 2\sum_{C \in \Pi_{\bullet}} g_{C}.
  \end{equation*}
  This implies that $g_{C} = 0$ for all $C \in \Pi_{\bullet}$. Hence, each
  $\bullet$-irreducible component of $(\rho, \Graph)$ satisfies \ref{itm:planar}. 
  Finally, by Proposition \ref{prop:shape-irr-couple} each of these component
  satisfy \ref{itm:black-edges}.

  Conversely, if the $\bullet$-irreducible components of
  $(\rho, \Graph)$ satisfy \ref{itm:black-edges} and \ref{itm:planar},
  we get using \eqref{eq:exponent-decomposition} and Lemma
  \ref{lem:exp-bullet-irr}
  \begin{equation*}
    \omega(\rho, \Graph) = \sum_{C \in \Pi_{\bullet}} \omega(\rho\vert_{C}, \Graph\vert_{C}) = \sum_{C \in \Pi_{\bullet}} \frac{\# C}{2} = \frac{\# S}{2}.
  \end{equation*}
  By Proposition \ref{prop:leading-exponent}, we get that
  $(\rho, \Graph) \in \CombC^{*}(B)$.
\end{proof}

\section{Proof of Theorem \ref{thm:formal-exp}}
\label{sec:proof-theor-refthm}

In this Section, we compute the leading order of the cumulant and give
a proof of Theorem \ref{thm:formal-exp}. Let us start by giving a precise statement of Theorem \ref{thm:formal-exp}. To state it, we define the functions $\Phi_l \colon \N^l \times \Part_l \times \Pm(\Real) \to \Real$ for $l \geq 1$. This function is a sum over bicolored trees, i.e.\ trees with vertices colored black and white in an alternating manner (see Section \ref{sec:partitions-trees}). Each white vertex will appear with a weight $\phi_\circ$ and each black vertex with a weight $\phi_\bullet$. These weights are functions $\phi_{\circ}: \Pm(\Real) \times \N \times \N \to \Real$ and $\phi_{\bullet}: \Part_l \times \N^l \times \N \times \N \to \Real$ defined by
  \begin{equation}\label{eq:def-phi-circ-bullet}
      \begin{split}
          \phi_{\circ}(\mu, m, m_{c})
          &= \sum_{\lambda \vdash 2m} \ 
        \sum_{\substack{\Pi, W \in \Part_{\ell(\lambda)}\\G(W, \Pi) \text{ tree }\\\Pi \wedge W = 0_{\ell(\lambda)}}} \ 
         \prod_{w \in W}2\fcum_{\lambda_{w}}(\mu) \\
        &\qquad\qquad\times \sum_{\substack{\{m_{c,p} \colon p \in \Pi\} \\ \sum_{p \in \Pi}m_{c, p} = m_{c}}} \ \prod_{p \in \Pi} \Bigl(\frac{|\lambda_{p}|}{2}-1\Bigr)!\ \Maps_{c}(\lambda_{p}, m_{c,p}),\\
        \phi_{\bullet}\Bigl(B, \bm{k^{(\mathfrak{i})}}, m_{f}, m_{c}\Bigr) &= \sum_{\substack{\bm{k^{(\mathfrak{i}f)}} + \bm{k^{(\mathfrak{i}c)}} = \bm{k^{(\mathfrak{i})}}\\2m_{f} = k^{(\mathfrak{i}f)}\\2m_{c} = k^{(\mathfrak{i}c)}}} \frac{m_{f}!m_{c}!2^{m_{f}}}{\prod_{j}k^{(\mathfrak{i}f)}_{j}!(k^{(\mathfrak{i}c)}_{j}/2)!} \varpi([\bm{k^{(\mathfrak{i}f)}}], B^{\downarrow}).
      \end{split}
  \end{equation}
In the definition of $\phi_{\circ}$, we use a partition $\lambda$ of the integer $2m$ (defined in Section \ref{sec:partition-integer}), the notation $\lambda_{b} = (\lambda_{i} \colon i \in b)$, and the set of maps $\Maps_c$ is introduced in \eqref{eq:def-special-maps}. In the definition of $\phi_{\bullet}$, we use the 
number of "special" matchings $\varpi$ introduced in \eqref{eq:def-sp-matching}. The first sum is on families of integers $\bm{k^{(\mathfrak{i}c)}}, \bm{k^{(\mathfrak{i}f)}} \in \N^l$. The upperscript $\mathfrak{i}$ is chosen to mean "internal vertex", $f$ means "frustrated" and $c$ means "colored". The partition $B \in \Part_l$ is seen as a partition in $\Part([\bm{k^{(\mathfrak{i}f)}}])$ when using $B^{\downarrow}$ (see Remark \ref{rem:partitions-of-partition}).
 The definition of  $\Phi_l$ is given in terms of  the notation in Definition \ref{def:trees-labellings}. It is defined by 
  \begin{equation*}
      \begin{split}
     \Phi_l(\bm{k}, B, \mu) \coloneq \frac{1}{4}\sum_{\substack{\tree \in \Trees_{c,l}^{*}\\\beta \in \PartMap(\Black(\tree), [l])\\B \preceq \beta(\Black(\tree))}}'
     &\prod_{b \in \Black(\tree)}\phi_{\bullet}\Bigl(B\vert_{\beta(b)}, (\bm{k})_{\beta(b)}, \# \Edge_{f}(\tree, b), \# \Edge_{c}(\tree, b)\Bigr)\\
     \times&\prod_{w \in \White(\tree)} \phi_{\circ}\Bigl(\mu, \# \Edge(\tree, w), \# \Edge_{c}(\tree, w)\Bigr).
   \end{split}
  \end{equation*}
  In the above expression, $(\bm{k})_{\beta(b)} = (k_i; i \in \beta(b)$ and $\sum'$ means that we sum on partition-mappings $\beta$ such that if $k_j = 0$ then $\{j\} \in \beta(\Black(\tree))$.
  Our main result is then the following.
\begin{theorem} \label{thm:formal_expansion_precise} Let $N \in \N^*$, $D$ be a diagonal $N \times N$ matrix. Assume that the moments of $\hat{\mu}_{D_{N}}$ converge to the moments
  of a probability measure $\mu$. Let
  $\sigma_\mu^2 := \int x^2 d\mu(x) - (\int x d\mu(x) )^2$. Let $\Lambda \colon \Real_+ \times \Real \to \Real$ be a function such that for all $k \geq 0$,
  $\partial_1^k\Lambda(0, x)$ is an even polynomial of degree at most $k$. Write $\delta\Lambda(x, t) = \Lambda(x, t) - \Lambda(x, 0)$. Finally, let
  $U$ be a unitary matrix of dimension $N \times N$, that
  is distributed according to the Haar measure, and $\varepsilon \in \R_+$.
  Recall that
  \begin{equation*}
     F_N(\varepsilon, \Lambda, D) 
     \coloneq \frac{1}{N^2} \ln \E_U \left [ \exp \bigg ( \sum_{i < j} \Lambda \left ( \varepsilon, 2\sqrt{N} \Re(UDU^*)_{ij}\right ) \bigg ) \right ].
  \end{equation*}
Then, for all $m \geq 1$,
\begin{align*}
    &\lim_{N \to \infty}\frac{\partial^m}{\partial \varepsilon^m}\vert_{\varepsilon = 0} F_N(\varepsilon, \Lambda, D_N)\\
    &\,=\frac{\partial^m}{\partial \varepsilon^m}\vert_{\varepsilon = 0}\Biggl(\frac{\Lambda(\varepsilon, 0)}{2} + \sum_{l = 1}^{m} 
    \sum_{\mathbf{k} \in \N^l}{\sum_{B \in \Part_l}} 
    \frac{\Phi_l( \mathbf{k},B, \mu)}{l!}  
    \prod_{b\in B} \kappa_{\#b} \Bigl( \bigotimes_{i=1}^l \partial_2^{k_i}\delta\Lambda(\varepsilon, 2 \sigma_\mu g)\Bigr)\Biggr),
\end{align*}
where $g$ is a standard Gaussian random variable and  $\kappa_l$ is the $l$-th cumulant?
\end{theorem}

We proceed in several steps. First, we isolate the leading order of
$\kappa_{l}(\bm{k})$. We showed in Proposition \ref{prop:cumulant-bullet-dec}
that
\begin{equation*}
    \begin{split}
      \kappa_{l}(\bm{k})
      = N^{\omega^*_{[k]} + 2 - k}\sum_{\substack{B, W \in \Part_{k} \\ {[\bm{k}]} \preceq B \\ {[\bm{k}]}\vee W = 1_{k}}}&\sum_{\substack{R \in \Part_{k}\\R \preceq W\\G(B \vee R, W) \text{ is a tree }\\B \wedge W \preceq R}}2^{\epsilon(B, R)}\prod_{w \in W}\fcum_{R\vert_w}(\hat{\mu}_{D_{N}})\\
      &\times\prod_{p_{\bullet} \in \Pi_{\bullet}(B, R)} \# \mathcal{C}(B\vert_{p_{\bullet}}, R\vert_{p_{\bullet}})+ \order{N^{\omega^*_{[k]} +1 - k}}.
    \end{split}
  \end{equation*}
In the sequel, we shall only consider the leading order of $\kappa_{l}(\bm{k})$. Hence, we set
\begin{equation*}
  \hat{\kappa}_{l}(\bm{k}) \coloneq
\sum_{\substack{B, W \in \Part_{k} \\ {[\bm{k}]} \preceq B \\ {[\bm{k}]}\vee W = 1_{k}}}\sum_{\substack{R \in \Part_{k}\\R \preceq W\\G(B \vee R, W) \text{ is a tree }\\B \wedge W \preceq R}} \! 2^{\epsilon(B, R)}\prod_{w \in W}\fcum_{R\vert_w}(\mu)\prod_{p_{\bullet} \in \Pi_{\bullet}(B, R)} \# \mathcal{C}(B\vert_{p_{\bullet}}, R\vert_{p_{\bullet}})
\end{equation*}
and will only consider this quantity until the end of the section.
Recall that $\mu$ is the limit in moments of $\hat{\mu}_{D_{N}}$. We start
the computation by showing the following Proposition.
\begin{prop}\label{prop:k-phi}
  Let $l \in \N^{*}$ and $\bm{k} \in (2\N^*)^{l}$. We have
  \begin{equation*}
    \hat{\kappa}_{l}(\bm{k}) =
    \frac{2^{k/2}}{4}\sum_{\substack{B, \hat{W} \in \Part_{k}\\G(B, \hat{W}) \text{ is a tree }}} \
    \sum_{\substack{\alpha \in \Part_{k}\\\text{matching}}}  \ \delta_{B, \alpha \vee [\bm{k}]} \ \delta_{\alpha, B \wedge \hat{W}} \
    \prod_{\hat{w} \in \hat{W}} \phi_{\circ}(\mu, \#_{2}\alpha\vert_{\hat{w}}, \#_{2}\alpha \wedge [\bm{k}]\vert_{\hat{w}}),
  \end{equation*}
  where $\phi_{\circ}$ is defined in \eqref{eq:def-phi-circ-bullet}. Recall that $\#_{2}$ denotes the number of blocks of size $2$ of a partition.
\end{prop}

 The expression obtained in Proposition \ref{prop:k-phi} can then be
 further simplified by introducing appropriate trees.
 \begin{prop}\label{prop:extract-white-leaves}
   Let $l \in \N^{*}$ and $\bm{k} \in (2\N^*)^{l}$. We have
   \begin{equation*}
     \begin{split}
       \hat{\kappa}_{l}&(\bm{k}) = \frac{1}{4}
       \sum_{B \in \Part_{l}}\sum_{\substack{\bm{k^{(l)}}, \bm{k^{(\mathfrak{i})}}\in \N^{l}\\\bm{k^{(\mathfrak{l})}} + \bm{k^{(\mathfrak{i})} = \bm{k}}}}\Bigl(\prod_{j = 1}^{l}\frac{k_{j}!}{k_{j}^{(\mathfrak{l})}!}\Bigr)\Bigl(\prod_{b \in B}\kappa_{\# b}(\bigotimes_{j \in b} (2\sigma_{\mu}g)^{k_{j}^{(\mathfrak{l})}})\Bigr)\\
       &\times \sum_{\substack{\tree \in \Trees_{l}^{*}\\\beta \in \PartMap(\Black(\tree), [l])\\B \preceq \beta(\Black(\tree))}}'
       \prod_{b \in \Black(\tree)}\phi_{\bullet}\Bigl(B\vert_{\beta(b)}, (\bm{k^{(\mathfrak{i})}})_{\beta(b)}, \# \Edge_{f}(\tree, b), \# \Edge_{c}(\tree, b)\Bigr)\\
       &\qquad\qquad\times \prod_{w \in \White(\tree)} \phi_{\circ}\Bigl(\mu, \# \Edge(\tree, w), \# \Edge_{c}(\tree, w)\Bigr),
     \end{split}
   \end{equation*}
   where $g$ is a standard Gaussian random variable and $\phi_{\circ}(m, m_{c})$ is as in Proposition \ref{prop:k-phi}, and $\phi_{\bullet}$ is defined in \eqref{eq:def-phi-circ-bullet}. Recall that $\sum'$ means that we sum on partition-mappings $\beta$ such that if $k_j = 0$ then $\{j\} \in \beta(\Black(\tree))$.
 \end{prop}

 Using Propositions \ref{prop:k-phi} and \ref{prop:extract-white-leaves}, we can prove Theorem \ref{thm:formal-exp}. Set $a_{ij} = \partial_1^i \partial_2^j \Lambda(0, 0)$. We start
 from Proposition \ref{prop:full-derivative-free-energy}, which gives
 \begin{equation*}
    \begin{split}
        \frac{\partial^{k}}{\partial \varepsilon^{k}} F_{N}( \varepsilon, \Lambda, D_{N})\vert_{\varepsilon = 0}
   = 
   &\frac{a_{k, 0}}{2}\frac{N-1}{N}\\
   + &\sum_{l \geq 1} \frac{k!}{l!}\sum_{\substack{\bm{k} \in (\N^{*})^{l}\\\sum_{i}k_{i} = k}}
   \sum_{\substack{\bm{k'} \in (2\N^*)^l\\\forall p, k'_p \leq k_p}}\Biggl(\prod_{p=1}^l\frac{a_{k_p, k'_p}}{k_p!k'_p!}\Biggr)N^{k'/2 - 2} \kappa_{l}(\bm{k'}).
    \end{split}
 \end{equation*}
Using the family of functions $(\Phi_{l})_{l}$, we can  write the cumulant $\kappa_{l}(\bm{k})$ as
 \begin{equation*}
   \begin{split}
     \kappa_{l}(\bm{k'})
     &= N^{2-k'/2}\hat{\kappa}_{l}(\bm{k'}) + \order{N^{1-k'/2}}\\
     &= N^{2-k'/2}\sum_{B \in \Part_{l}}\sum_{\bm{k^{(\mathfrak{l})}} + \bm{k^{(\mathfrak{i})} = \bm{k'}}}\Bigl(\prod_{j = 1}^{l}\frac{k'_{j}!}{k_{j}^{(\mathfrak{l})}!}\Bigr)\Phi_{l}(\mu, B, \bm{k^{(\mathfrak{i})}})\\
     &\qquad\qquad\qquad\times\Bigl(\prod_{b \in B}\kappa_{\# b}(\bigotimes_{j \in b} (2\sigma_{\mu}g)^{k_{j}^{(\mathfrak{l})}})\Bigr) + \order{N^{1-k'/2}}.
   \end{split}
 \end{equation*}

 Hence, after simplifying the factorials and sums and taking the $N \to \infty$ limit, we have
 \begin{equation*}
   \begin{split}
     \lim_{N \to \infty}&\frac{\partial^{k}}{\partial \varepsilon^{k}} F_{N}(\varepsilon, \Lambda, D_{N})\vert_{\varepsilon = 0}\\
     = &\frac{a_{k, 0}}{2} + \sum_{l \geq 1} \sum_{B \in \Part_{l}}\sum_{\bm{k^{(\mathfrak{i})}} \in \N^{l}}\frac{k! \cdot \Phi_{l}(\mu, B,  \bm{k^{(\mathfrak{i})}})}{l!}\\
     &\times\sum_{\substack{\bm{k} \in (\N^{*})^{l}\\\sum_{j}k_{j} = k}}\sum_{\substack{\bm{k'} \in (\N^*)^l\\\forall p, k^{(\mathfrak{i})}_p \leq k'_p \leq k_p}}\Biggl(\prod_{p=1}^l\frac{a_{k_p, k'_p}}{k_p!(k'_{p} - k^{(\mathfrak{i})}_{p})!}\Biggr)\prod_{b \in B}\kappa_{\# b}\Bigl(\bigotimes_{p \in b} (2\sigma_{\mu}g)^{k'_{p}-k_{p}^{(\mathfrak{i})}}\Bigr).
   \end{split}
 \end{equation*}
 At this point, we observe that 
 \begin{equation*}
     \partial_1^{k_p}\partial_2^{k_p^{(\mathfrak{i})}}\delta\Lambda(0, 2\sigma_{\mu}g)
     = \sum_{k'_p = \max(k_p^{(\mathfrak{i})}, 1)}^{k_p} \frac{a_{k_{p}k'_{p}}}{(k'_p - k_p^{(\mathfrak{i})})!}(2\sigma_{\mu}g)^{k'_{p}-k_{p}^{(\mathfrak{i})}}.
 \end{equation*}
 Hence, we get
 \begin{equation*}
   \begin{split}
     \lim_{N \to \infty}&\frac{\partial^{k}}{\partial \varepsilon^{k}} F_{N}(\varepsilon, \Lambda, D_{N})\vert_{\varepsilon = 0}\\
     &= \frac{a_{k, 0}}{2 }+ \sum_{l \geq 1} \sum_{B \in \Part_{l}}\sum_{\bm{k^{(\mathfrak{i})}} \in \N^{l}}\frac{k! \cdot \Phi_{l}(\mu, B,  \bm{k^{(\mathfrak{i})}})}{l!}\\
     &\qquad\qquad\times
     \sum_{\substack{\bm{k} \in (\N^{*})^{l}\\\sum_{j}k_{j} = k}}\prod_{b \in B}\kappa_{\# b}\Bigl(\bigotimes_{p \in b} \frac{1}{k_p!}\partial_1^{k_p}\partial_2^{k^{(\mathfrak{i})}_p}\delta\Lambda(0, 2\sigma_{\mu}g)\Bigr).
   \end{split}
 \end{equation*}
 This can be rewritten as
 \begin{equation*}
   \begin{split}
     &\lim_{N \to \infty}\frac{\partial^{k}}{\partial \varepsilon^{k}} F_{N}(\varepsilon, \Lambda, D_{N})\vert_{\varepsilon = 0}\\
     &\,= \frac{a_{k, 0}}{2} + \sum_{l \geq 1} \sum_{B \in \Part_{l}}\sum_{\bm{k^{(\mathfrak{i})}} \in \N^{l}}\frac{\Phi_{l}(\mu, B,  \bm{k^{(\mathfrak{i})}})}{l!}\partial_1^k\vert_{\varepsilon = 0}\prod_{b \in B}\kappa_{\# b}\Bigl(\bigotimes_{p \in b} \partial_2^{k^{(\mathfrak{i})}_p}\delta\Lambda(\varepsilon, 2\sigma_{\mu}g)\Bigr).
   \end{split}
 \end{equation*}
 This concludes the proof of Theorem \ref{thm:formal-exp}.

 It only remains to prove Corollary \ref{corol:first-terms}.
 \begin{proof}[Proof of Corollary \ref{corol:first-terms}]
     We start with the first derivative. When $l = 1$, there is only one possible partition $1_1 = \{\{1\}\}$ and one possible tree: the tree reduced to a single black vertex. In this case, we observe that we only have to compute $\phi_{\bullet}(1_1, k, 0, 0)$. Since we took the convention that there is one empty matching, we get $\phi_{\bullet}(1_1, k, 0, 0) = \delta_{k, 0}$.
    Then, we get
    \begin{equation*}
    \lim_{N \to \infty}\frac{\partial}{\partial \varepsilon}\vert_{\varepsilon = 0}F_N(\varepsilon, \Lambda, D_N)
    =\frac{1}{2}\partial_1\Lambda(0, 0) + \frac{1}{4}
    \kappa_{1} \left ( \partial_1\Lambda(0, 2 \sigma_\mu g) - \partial_1\Lambda(0, 0) \right).
    \end{equation*}
    By noticing that $\partial_1\Lambda(0, t) = 0$ we get the first result.

    For the second result, we must consider the contribution comings from trees in $\Trees_2^*$. Up to labelling the edges as colored or frustrated, there are two of them: a unique black vertex, or two black vertices connected to a same white vertex. Consider first the case of a unique black vertex $b$. In this case, there are two choices for $B \in \Part_2$ and we must take $\beta(b) = \{1, 2\}$. By considering the expression of $\phi_\bullet$, we see that the fact that there are no edges forces that $\bm{k} = \bm{0}$. Hence, we must take $B = 0_2$. The contribution of this partition is thus
    \begin{equation*}
        \frac{1}{4}\partial_1^2\vert_{\varepsilon = 0}\E\Bigl[ \Lambda(\varepsilon, 2 \sigma_\mu g)\Bigr]^2
        =\frac{1}{2}E\Bigl[ \partial_1\Lambda(0, 2 \sigma_\mu g) - \partial_1\Lambda(0, 0)\Bigr]^2
        = 0.
    \end{equation*}

    Let us now consider the contribution of the tree with two black vertices. The only choice for $B$ is $B = \beta(\Black(\tree^*)) = 0_2$. The expression of $\phi_\bullet$ enforces that $k_1 = k_2 = 2$. We thus compute
    \begin{equation*}
        \partial_1^2\vert_{\varepsilon = 0}\E\Bigl[ \partial_2^2\Lambda(\varepsilon, 2 \sigma_\mu g)\Bigr]^2
        =\frac{1}{2}E\Bigl[ \partial_1\partial_2^2\Lambda(0, 2 \sigma_\mu g) - \partial_1\Lambda(0, 0)\Bigr]^2
        = 0.
    \end{equation*}
    This exhausts all the terms with partitions of $[2]$. It only remains to consider the terms corresponding to partitions of $[1]$ that may contribute to the second derivative. There is only one tree (the lone black vertex), which gives a term
    \begin{equation*}
    \lim_{N \to \infty}\frac{\partial^2}{\partial \varepsilon^2}\vert_{\varepsilon = 0}F_N(\varepsilon, \Lambda, D_N)
    =\frac{1}{2} \partial_1^2\Lambda(0, 0) + \frac{1}{4}
    \kappa_{1} \Bigl( \partial_1^2\delta\Lambda(0, 2 \sigma_\mu g)\Bigr)
    = \sigma_{\mu}^2 - 1.
    \end{equation*}
    since $\E[w_{12}^2] = 1$ and 
    \begin{equation*}
        \partial_1^2\Lambda(0, t)
        = \E\Bigl[ t^2 w_{12}^2 \Bigr] - \E\Bigl[f''(0)w_{12}^2\Bigr]
        = t^2 - 2.\qedhere
    \end{equation*}
 \end{proof}

\subsection{Proof of Proposition \ref{prop:k-phi}: extracting the numbers of maps}
\label{sec:proof-prop-refpr}

We start by considering the powers of $2$. Now that we know how to
characterize the leading loop-graphs (recall Proposition
\ref{prop:charac-leading}), we may use this to simplify $\epsilon$. Let $(\rho, \Graph) \in \mathcal{C}(B\vert_{p_{\bullet}}, R\vert_{p_{\bullet}})$ (see equation \eqref{eq:def-setCombC} for the definition of $\mathcal{C}$). We have
thanks to Proposition \ref{prop:charac-leading} that a $r \in R\vert_{p_{\bullet}}$ that
is contained in a block of $B$ necessarily satisfies
$r \in \Pi_\bullet$. Conversely, if a block $p \in \Pi_\bullet$ is of
size $2$ and is contained in a unique block of $B$, then it contains a
unique block of $R$. This means
\begin{equation*}
  \#\{r \in R \colon \exists b \in B, r \subset b\} = \#\{p \in \Pi_\bullet \colon \exists b \in B, p \subset b\}.
\end{equation*}
Furthermore, the blocks of $B \wedge \Pi_{\bullet}(B, R)$ are
necessarily of size $2$. This means that
$\# B \wedge \Pi_{\bullet}(B, R) = k/2$. Thus, we get that
\begin{equation}\label{eq:leading-simple-pow2}
  \hat{\kappa}_{l}(\bm{k}) =
  \sum_{\substack{B, W \in \Part_{k} \\ {[\bm{k}]} \preceq B \\ {[\bm{k}]}\vee W = 1_{k}}}\sum_{\substack{R \in \Part_{k}\\R \preceq W\\G(B \vee R, W) \text{ is a tree }\\B \wedge W \preceq R}}2^{k/2 - \# B}\prod_{w \in W}\fcum_{R\vert_w}(\mu)\prod_{p_{\bullet} \in \Pi_{\bullet}(B, R)} \# \mathcal{C}(B\vert_{p_{\bullet}}, R\vert_{p_{\bullet}})
\end{equation}

We can now turn to the term
$\mathcal{C}(B\vert_{p_{\bullet}}, R\vert_{p_{\bullet}})$, defined in \eqref{eq:def-setCombC}. It
  can be computed using Lemma \ref{lem:count-CombC} below, by applying it to the
  $\bullet$-irreducible leading loop-graph $(\rho\vert_{p_{\bullet}}, \Graph\vert_{p_{\bullet}})$. It is then expressed in terms of maps, which were introduced in Section \ref{sec:maps-cell-complexes}.
\begin{lemma}\label{lem:count-CombC}
  Let $S$ be a finite set, and $R, B \in \Part(S)$. Introduce the number of non-separable planar maps
  \begin{equation*}
    \Maps(B, R) = \left\{(\sigma, \alpha) \in \Sym(S) \colon
      \qquad\begin{aligned}
        &0_{\sigma} = R, 0_{\alpha} = B,\\
        &\alpha \text{ is a matching },\\
        &g(\sigma, \alpha) = 0 \text{ and } 0_{\sigma} \vee 0_{\alpha} = 1_{S },\\
        &\map(\sigma, \alpha) \text{ is non-separable }
      \end{aligned}\right\}.
  \end{equation*}
  Then, if $G(B, R)$ is $\bullet$-irreducible
  \begin{equation*}
    \# \mathcal{C}(B, R) = 2^{\# R - 1} \# \Maps(B, R).
  \end{equation*}
  When $G(B,R)$ is not $\bullet$-irreducible, $\Maps(B,R) = \emptyset.$
\end{lemma}
    \begin{figure}[ht]
\begin{minipage}{0.45\textwidth}
\begin{tikzpicture}[
sqnode/.style={rectangle, fill=black, text =black, node font = \tiny, minimum size = 0.3cm}
]
	\node[sqnode] (a) at (-1,1.75) {a};
	\node[sqnode] (b) at (4,1.75) {b};
	\node[sqnode] (c) at (1.5,5) {c};
	\node[sqnode] (d) at (1.5,-1.5) {d};
	
	\draw
	(a) -- (c) node[midway, above,sloped] {$\{2,7\}$}
	(b) -- (c) node[midway, above, sloped] {$\{3,8\}$}
	(a) -- (d) node[midway, above, sloped] {$\{6,10\}$}
	(b) -- (d) node[midway, above, sloped] {$\{5,9\}$}
	(a) -- (b) node[midway, above, sloped] {$\{1,4\}$};

\end{tikzpicture}
\end{minipage}
$\longrightarrow$
\hfill
\begin{minipage}{0.45\textwidth}
\begin{tikzpicture}[
sqnode/.style={circle, fill=black, text = black, node font = \tiny, minimum size = 0.3cm}
]
	\node[sqnode] (a) at (-1,3) {a};
	\node[sqnode] (b) at (4,3) {b};
	\node[sqnode] (c) at (1.5,5) {c};
	\node[sqnode] (d) at (1.5,1) {d};
	
	\draw
	(a) -- (c) 
	node[near start, above,sloped] {$7$}
	node[near end, below, sloped] {$2$}
	(b) -- (c) 
	node[near end, above, sloped] {$8$}
	node[near start, below, sloped] {$3$}
	(a) -- (d) 
	node[near start, above, sloped] {$6$}
	node[near end, below, sloped] {$10$}
	(d) -- (b) 
	node[near start, above, sloped] {$5$}
	node[near end, below, sloped] {$9$}
	(a) -- (b) 
	node[near start, above, sloped] {$1$}
	node[near end, below, sloped] {$4$};

	\node[sqnode] (b) at (-1,-2) {b};
	\node[sqnode] (a) at (4,-2) {a};
	\node[sqnode] (c) at (1.5,0) {c};
	\node[sqnode] (d) at (1.5,-4) {d};
	
	\draw
	(a) -- (c) 
	node[near start, above,sloped] {$7$}
	node[near end, below, sloped] {$2$}
	(b) -- (c) 
	node[near end, above, sloped] {$8$}
	node[near start, below, sloped] {$3$}
	(a) -- (d) 
	node[near start, above, sloped] {$6$}
	node[near end, below, sloped] {$10$}
	(d) -- (b) 
	node[near start, above, sloped] {$5$}
	node[near end, below, sloped] {$9$}
	(a) -- (b) 
	node[near start, above, sloped] {$1$}
	node[near end, below, sloped] {$4$};

\end{tikzpicture}
\end{minipage}

\caption{Take $k = 10$, $B = \{ \{1,4\}, \{2,7 \}, \{ 3,8 \}, \{ 5, 9 \}, \{6, 10\} \}$ and $R = \{ \{1,2,3 \}, \{4,5,6\}, \{7, 8, 9, 10 \} \}$. Any permutation $\rho \in \{\pi_1^{\pm 1}\pi_2^{\pm 1}\pi_3^{\pm 1} \colon \pi_1 = \cycle{1, 2, 3}, \pi_2 = \cycle{4, 5, 6}, \pi_3 = \cycle{7, 8, 9, 10}\}$
together with the graph on the left side above (which is not considered to be embedded in space), is in $\mathcal{C}(B, R)$. Through the mapping from Lemma \ref{lem:count-CombC} they all have as image one of the maps on the right side, which are identical up to the global orientation: either $(\tilde{\sigma}, \alpha)$ (on top) and $(\tilde{\sigma}^{-1}, \alpha)$ (on the bottom), where $\tilde{\sigma} = (1\,6\,7)(2\,8)(3\,9\,4)(5\,10)$ and $\alpha = (1\,4)(2\,7)(3\,8)(5\,9)(6\, 10)$.}
\label{fig:map_C_to_M}
\end{figure}
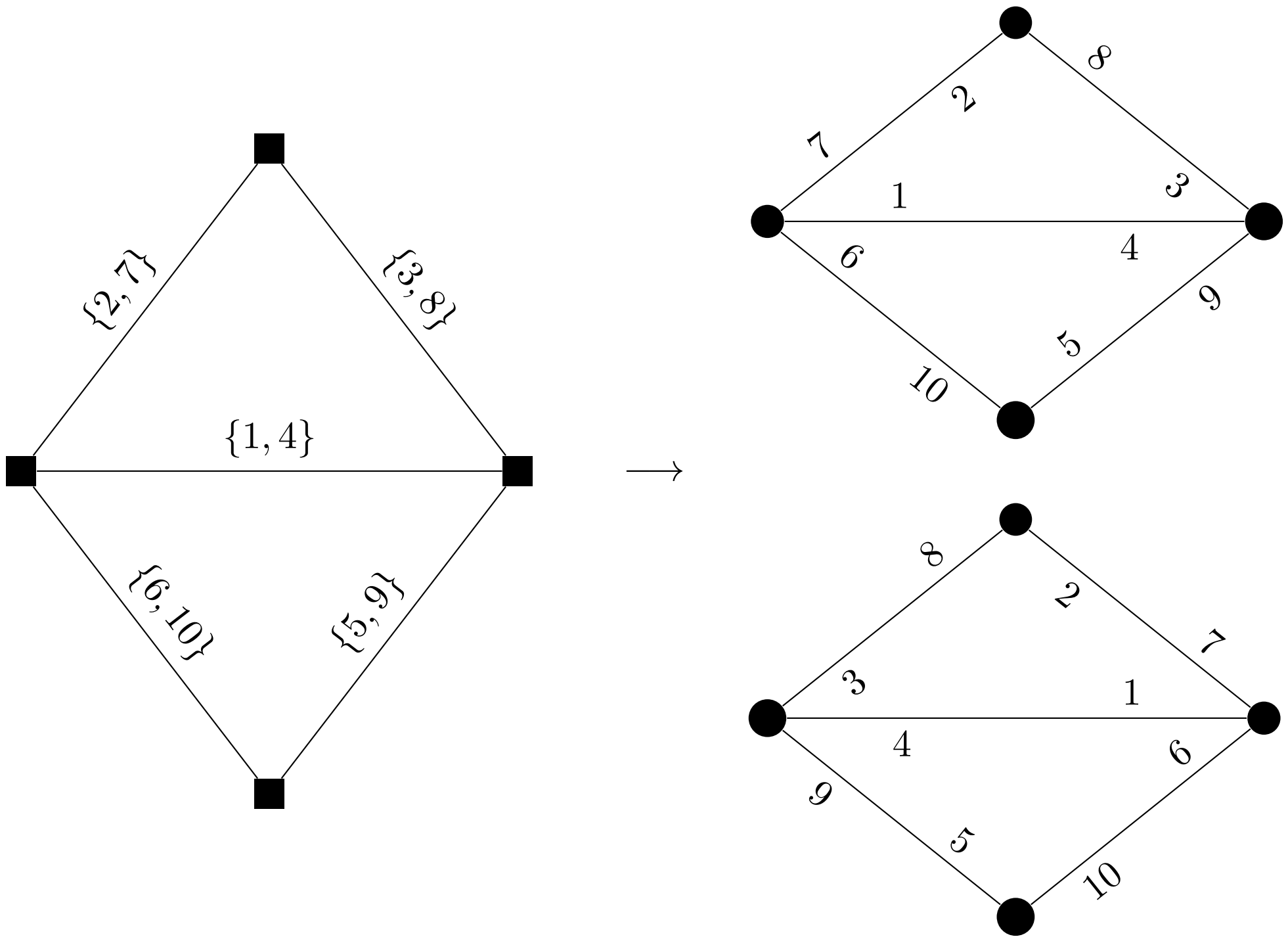
\begin{proof}
  Let us construct a $2^{\# R - 1}$-to-one mapping from
  $\mathcal{C}(B, R)$ to $\Maps(B, R)$.
  If $R$ is reduced to a block
  of size $2$ then both $\mathcal{C}(B, R)$ and $\Maps(B, R)$ are of
  size one, 
  namely, denoting $R$ by $(12)$, the pairs are $\{ ( (1)(2), (12)) \}$ for $\Maps(B, R)$ and $(12)$ with a the graph consisting of a single edge for $\mathcal{C}(B,R)$.
  Thus the claim is immediately proved in this case.
  
  Let us
  assume from now on that $R$ is not reduced to a block of size $2$.
  Let $(\rho, \Graph) \in \mathcal{C}(B, R)$. Then, by Proposition \ref{prop:charac-leading} it
  satisfies \ref{itm:black-edges} and \ref{itm:planar}. Firstly, this implies that $B$ is a matching,
  and that there exists a unique permutation $\alpha$ which is a matching
  and satisfies $0_{\alpha} = B$. Secondly, $R$ cannot have blocks of size
  $1$ or $2$, as otherwise $G(B, \rho)$ would have white leaves, and
  since $G(B, \rho)$ is $\bullet$-irreducible, $R$ would be reduced to a
  single block of size $2$, a case we treated above. Thirdly, the
  graph $\Graph$ admits a structure of a planar map $\map$ with the
  contour of its faces described by $\gamma_{\pi}, \pi\in\Cyc(\rho)$. Note that
  there are exactly two such structures, obtained by gluing together
  $\# \rho$ polygons along their edges according to the matching $\alpha$, and
  making a choice of global orientation, since $\Graph$ is connected. We denote the vertex
  permutation by $\tilde{\sigma}$ and the corresponding face permutation by
  $\varphi = (\tilde{\sigma}\alpha)^{-1}$. The cycles of $\varphi$ describe the contours of the
  faces of $\map$. Hence, we have that for all $\pi \in \Cyc(\rho)$,
  $\pi \in \Cyc(\varphi)$ or $\pi^{-1} \in \Cyc(\varphi)$, and $R = 0_{\rho} = 0_{\varphi}$. Note
  that since $R$ has no block of size $1$ or $2$, we have
  $\pi \neq \pi^{-1}$. Hence, there are $2^{\# R}$ permutations $\rho$ that
  correspond to a given $\varphi$, and by inverting the orientation (and
  considering the map $(\tilde{\sigma}^{-1}, \alpha^{-1})$), we obtain a different map. See Figure \ref{fig:map_C_to_M} for an illustration of this mapping.

 Finally, the $\bullet$-irreducibility is better understood by going to the dual map, encoded by $(\varphi, \alpha)$. Observe that $(\varphi, \alpha)$ is also a map, whose underlying graph can be seen to be $G(B, R)$ with its black vertices (which are all of degree $2$) made into an edge between white vertices, as in Remark \ref{rem:separability}. By Remark \ref{rem:separability}, this map is non-separable.
  
  Hence, we have described a mapping $(\rho, \Graph) \in \mathcal{C}(B, R) \mapsto (\sigma, \alpha) = (\varphi, \alpha) \in \Maps(B, R)$ that is $2^{\# R - 1}$-to-one. 

  When $G(B,R)$ is not $\bullet-$irreducible, then by Remark \ref{rem:separability} there are no such non-separable maps, and $\Maps(B, R) = \emptyset$.
 \end{proof}

Using Lemma \ref{lem:count-CombC} in \eqref{eq:leading-simple-pow2}, we get
\begin{equation}\label{eq:intermediate-1}
\begin{split}
  \hat{\kappa}_{l}(\bm{k}) =
  \sum_{\substack{B, W \in \Part_{k} \\ {[\bm{k}]} \preceq B \\ {[\bm{k}]}\vee W = 1_{k}}}\sum_{\substack{R \in \Part_{k}\\R \preceq W\\G(B \vee R, W) \text{ is a tree }\\B \wedge W \preceq R}}2^{k/2 + \# R - 1 - \# B} \ \prod_{w \in W}&\fcum_{R\vert_w}(\mu)\\
  \times\prod_{p_{\bullet} \in \Pi_{\bullet}(B, R)} &\# \Maps\Bigl(B\vert_{p_{\bullet}}, R\vert_{p_{\bullet}}\Bigr).
  \end{split}
\end{equation}
\begin{lemma}\label{lem:partition-kW}
  Assume that $[\bm{k}] \preceq B$, that $B \wedge W \preceq R \preceq W$,
  and that $G(B\vee R, W)$ is a tree. Then, the following are equivalent
  \begin{enumerate}
    \item\label{itm:cond-W} $[\bm{k}]\vee W = 1_{k}$,
    \item\label{itm:cond-R} $R \vee [\bm{k}] = R \vee B$,
    \item\label{itm:cond-Pi} $\Pi_{\bullet} = R \vee \bigl([\bm{k}] \wedge \alpha\bigr)$ and
          $B = [\bm{k}] \vee \alpha$, where
          $\Pi_{\bullet}$ is the $\bullet$-decomposition of $B$ and $R$ and $\alpha = B \wedge \Pi_{\bullet}$.
  \end{enumerate}
\end{lemma}

Using Lemma \ref{lem:partition-kW}, we get the following equality of subset of $\Part_k^3$
\begin{equation*}
    \left\{ B, W, R  \colon \
      \begin{aligned}
        &[\bm{k}] \preceq B\\
        &W \vee [\bm{k}] = 1_{k}\\
        &B \wedge W \preceq R \preceq W\\
        &G(B \vee R, W) \text{ is a tree}
      \end{aligned}\right\}
    = \left\{ B, W, R \colon \
      \begin{aligned}
        &\Pi_{\bullet}(B, R) = R \vee ([\bm{k}]\wedge \alpha)\\
        &B = \alpha \vee [\bm{k}]\\
        &B \wedge W \preceq R \preceq W\\
        &G(B \vee R, W) \text{ is a tree},\\
        &\text{where } \alpha = B \wedge \Pi_{\bullet}(B, R)
      \end{aligned}\right\}.
\end{equation*}
After those modifications, it is not clear that we have
simplified our expression. We have replaced the condition
$W \vee [\bm{k}] = 1_{k}$ by two conditions, one of which,
$\Pi_{\bullet}(B, R) = R \vee ([\bm{k}] \wedge \alpha)$ seems unwieldy. It
turns out it has an interpretation in terms of maps. In the cumulant
\eqref{eq:intermediate-1}, the partition $\alpha = B \wedge \Pi_{\bullet}(B, R)$ will always be a
matching, otherwise the maps factor
$\prod_{p_{\bullet} \in \Pi_{\bullet}(B, R)}\# \Maps(B\vert_{p_{\bullet}}, R\vert_{p_{\bullet }})$
is zero. Each block of the partition $\alpha$ then corresponds to an edge
of a map appearing in $\Maps(B, R)$. Let $\{i, j\}$ be such a block. The
partition $[\bm{k}]$ gives it some structure: if both $i$ and $j$ are
in the same block of $[\bm{k}]$, we will say that the edge is \emph{colored},
and otherwise that it is \emph{frustrated}. This means that the colored edges correspond to the blocks of size two in $[\bm{k}] \wedge \alpha$.

Recall that the blocks of $R$ correspond to the cycles of $\rho$, that $\Graph$ is obtained by gluing those cycles along edges, and that the blocks of $\Pi_\bullet$ correspond to special subgraphs of the connected components of $\Graph$.
The condition $\Pi_{\bullet}(B, R) = R \vee ([\bm{k}] \wedge \alpha)$ thus
means that each map we considered must be connected when considering
colored edges only. We are ready to introduce the set of colored maps: given $B, B_c, R \in \Part(S)$ with $B_c \preceq B$, we set
\begin{equation}\label{eq:def-maps-colored}
  \Maps_{c}(B, B_{c}, R) = \left\{(\sigma, \alpha, \alpha_{c}) \in \Sym(S) \colon
    \qquad\begin{aligned}
      &0_{\sigma} = R, 0_{\alpha} = B, 0_{\alpha_{c}} = B_{c}\\
      &\alpha \text{ is a matching}\\
      &g(\sigma, \alpha) = 0 \text{ and } 0_{\sigma} \vee 0_{\alpha_{c}} = 1_{S}\\
      &\map(\sigma, \alpha) \text{ is non-separable}
    \end{aligned}\right\}.
\end{equation}

We can rewrite \eqref{eq:intermediate-1} as
\begin{equation*}
  \begin{split}
    \hat{\kappa}_{l}(\bm{k}) =
    \sum_{\substack{B, W \in \Part_{k}}}
    &\sum_{\substack{R \in \Part_{k}\\B \wedge W \preceq R \preceq W\\G(B \vee R, W) \text{ is a tree}}}
    2^{k/2 + \# R - 1 - \# B}\delta_{B, \alpha \vee [\bm{k}]}\\\times&\prod_{w \in W}\fcum_{R\vert_w}(\mu)\prod_{p_{\bullet} \in \Pi_{\bullet}(B, R)} \# \Maps_{c}\Bigl(\alpha\vert_{p_{\bullet}}, \alpha\wedge [\bm{k}]\vert_{p_{\bullet}}, R\vert_{p_{\bullet}}\Bigr),
  \end{split}
\end{equation*}
where in the above expression $\alpha = B \wedge \Pi_{\bullet}(B, R)$. 
We now
explicit the $\bullet$-decomposition partition $\Pi_{\bullet}$ using
Lemma \ref{lem:charac-Pibullet-forest}. We introduce a sum over
$\Pi \in \Part_{k}$, with the conditions of the sum being such that the only non-zero term is when $\Pi = \Pi_\bullet(B, R)$. Note that the condition $R \preceq W$ is replaced by $R \preceq W \wedge \Pi,$ because this is satisfied for $\Pi = \Pi_\bullet(B, R)$. Thus we get
\begin{equation}\label{eq:intermediate-2}
  \begin{split}
    \hat{\kappa}_{l}(\bm{k}) =
                               \sum_{\substack{B \in \Part_{k}}}\sum_{\substack{\Pi, W \in \Part_{k}\\G(B, \Pi) \text{ is a forest }}}&\sum_{\substack{R \in \Part_{k}\\B \wedge W \preceq R \preceq W \wedge \Pi\\G(B \vee R, W) \text{ is a tree }}}\delta_{B, \alpha \vee [\bm{k}]} \ 2^{k/2 + \# R - 1 - \# B}\\
    \times&\prod_{w \in W}\fcum_{R\vert_w}(\mu)\prod_{p \in \Pi} \# \Maps_{c}\Bigl(\alpha\vert_{p}, \alpha\wedge [\bm{k}]\vert_{p}, R\vert_{p}\Bigr),
  \end{split}
\end{equation}
where in the above expression $\alpha = B \wedge \Pi$. Note that we
could remove the mention that $\Pi$ is the $\bullet$-decomposition
$\Pi_{\bullet}$ of $G(B, R)$ since the term
$\prod_{p \in \Pi} \# \Maps_{c}(\alpha\vert_{p}, \alpha \wedge [\bm{k}]\vert_{p}, R\vert_{p})$
is non-zero if and only if $G(B\vert_{p}, R\vert_{p}), p \in \Pi$ are
$\bullet$-irreducible --- recall that by Remark
\ref{rem:separability}, this is equivalent to the
non-separability condition. This gives that
$\Pi \preceq \Pi_{\bullet}$, together with Lemma
\ref{lem:charac-Pibullet-forest} it means that $\Pi = \Pi_{\bullet}$.

We are going to rewrite the tree conditions in the sum \eqref{eq:intermediate-2} using the following Lemma.
\begin{lemma}\label{lem:equiv-big-tree}
  Let $B, W, \Pi, R \in \Part_{k}$ satisfy
  \begin{equation*}
    R \preceq W \wedge \Pi \preceq \Pi \preceq B \vee R.
  \end{equation*}
  Then, the following are equivalent:
  \begin{enumerate}
    \item \label{itm:first-tree-cond} $B \wedge W \preceq R$, $G(B, \Pi)$ is a forest and $G(B \vee R, W)$ is a tree;
    \item \label{itm:second-tree-cond} $R = W \wedge \Pi$,
          $B \wedge (W \vee \Pi) = B \wedge \Pi$, $G(W, \Pi)$ is a
          forest, and $G(B, W\vee \Pi)$ is a tree.
  \end{enumerate}
\end{lemma}
Using Lemma \ref{lem:equiv-big-tree} and introducing a partition $\hat{W} = W \vee \Pi$, we get
\begin{equation}\label{eq:intermediate-3}
  \begin{split}
    \hat{\kappa}_{l}(\bm{k}) =
    \sum_{\substack{B, \hat{W} \in \Part_{k}\\G(B, \hat{W}) \text{ is a tree}\\\alpha = B \wedge \hat{W}}}\sum_{\substack{\Pi, W \in \Part_{k}\\\Pi \vee W = \hat{W}\\G(\Pi, W) \text{ is a forest }}}
    &\sum_{\substack{R \in \Part_{k}\\R = \Pi \wedge W}}\delta_{B, \alpha \vee [\bm{k}]} \ 2^{k/2 + \# R - 1 - \# B}\\
    \times\prod_{w \in W}&\fcum_{R\vert_w}(\mu)\prod_{p \in \Pi} \# \Maps_{c}\Bigl(\alpha\vert_{p}, \alpha\wedge [\bm{k}]\vert_{p}, R\vert_{p}\Bigr).
  \end{split}
\end{equation}
Note that Lemma \ref{lem:equiv-big-tree} allowed us to introduce the condition $\alpha = B \wedge (W \vee \Pi) = B \wedge \hat{W}$,  and we omitted the conditions $\alpha = B \wedge \Pi$ and $\Pi \preceq B \vee R$, since they are  consequences of the other conditions. Indeed,  
if the product
on the blocks of $\Pi$ is non-zero, we have that $\alpha \vee R = \Pi \preceq B \vee R$. This
implies that
\begin{equation*}
  B \wedge \Pi = B \wedge (\alpha \vee R) = \alpha \vee (B \wedge R) \succeq \alpha  = B \wedge \hat{W} \succeq B \wedge \Pi,
\end{equation*}
and thus $B\wedge \Pi = \alpha$, as wanted. Note that it also implies that $\alpha$ is a matching. In particular, $\# B \wedge \hat{W} = \frac{k}{2}$. 
Together with  Lemma \ref{lem:edges-partition-graph}, the fact that $G(B, \hat{W})$ is a tree, which implies $\# (B \vee \hat{W}) = 1$, and the fact that $G(\Pi, W)$ is a forest, this gives
\begin{equation*}
  k/2 - \# B + \# R - 1 = (\# \hat{W} - 1) + (\# W + \# \Pi - \# \hat{W}) - 1 = \# W + \# \Pi - 2.
\end{equation*}
This allows to rewrite the powers of $2$ in the expression:
\begin{equation}\label{eq:intermediate-4}
  \begin{split}
    \hat{\kappa}_{l}(\bm{k}) =
    \frac{1}{4}\sum_{\substack{B, \hat{W} \in \Part_{k}\\G(B, \hat{W}) \text{ is a tree}}}\sum_{\substack{\Pi, W \in \Part_{k}\\\Pi \vee W = \hat{W}\\G(\Pi, W) \text{ is a forest }}}
    &\sum_{\substack{R \in \Part_{k}\\R = \Pi \wedge W}}\sum_{\substack{\alpha \text{ matching}\\\alpha = B \wedge \hat{W}}}\delta_{B, \alpha \vee [\bm{k}]}\\
    \times\prod_{w \in W}2\fcum_{R\vert_w}&(\mu)\prod_{p \in \Pi} 2\# \Maps_{c}\Bigl(\alpha\vert_{p}, \alpha\wedge [\bm{k}]\vert_{p}, R\vert_{p}\Bigr),
  \end{split}
\end{equation}

Note that the partitions $R$, $\alpha$, $\Pi$, and $W$ are sub-partitions of $\hat{W}$. The introduction of $\hat{W}$ thus allows us to factorize the cumulant as
\begin{equation*}
  \hat{\kappa}_{l}(\bm{k}) =
  \frac{1}{4}\sum_{\substack{B, \hat{W} \in \Part_{k}\\G(B, \hat{W}) \text{ is a tree }}} \
  \sum_{\substack{\alpha \in \Part_{k}\\\text{matching}}}  \ \delta_{B, \alpha \vee [\bm{k}]} \ \delta_{\alpha, B \wedge \hat{W}} \
  \prod_{\hat{w} \in \hat{W}} \hat{\phi}_{\circ}(\alpha\vert_{\hat{w}}, \alpha \wedge [\bm{k}]\vert_{\hat{w}}, \hat{w})
  \end{equation*}
  where
  \begin{equation*}
    \hat{\phi}_{\circ}(\alpha, \alpha_{c}, S) \coloneq \sum_{\substack{\Pi, W \in \Part(S)\\G(W, \Pi) \text{ is a tree}}} \ \sum_{\substack{R \in \Part(S)\\R = \Pi \wedge W}}
    \
    \prod_{w \in W}2\fcum_{R\vert_w}(\mu)\prod_{p \in \Pi}2\# \Maps_{c}\Bigl(\alpha\vert_{p}, \alpha_{c}\vert_{p}, R\vert_{p}\Bigr).
  \end{equation*}

  Let us concentrate on $\hat{\phi}_{\circ}$. We notice that the summand in
  the above expression are left unchanged upon applying a bijection to
  all the blocks of $R, \alpha$, and $\alpha_{c}$. We choose a bijection
  $f \colon S \to [\# S]$ with a particular structure. Write for convenience
  $m = \#_{2}\alpha$ and $m_{c} = \#_{2}\alpha_{c}$. We choose $f$ such that
  \begin{equation*}
    \begin{split}
      f(\alpha_{c}) &= \alpha_{m_{c}, m} \coloneq \Bigl\{\{1, 2\}, \ldots, \{2m_{c}-1, 2m_{c}\}, \{2m_{c} + 1\}, \ldots, \{\# S\}\Bigr\}\\
      f(\alpha) &= \alpha_{m,m} \coloneq \Bigl\{\{1, 2\}, \ldots, \{2m-1, 2m\}\Bigr\}.
    \end{split}
  \end{equation*}
  Notice that $\# S = 2m$. We end up with
  \begin{equation*}
  \begin{split}
      \hat{\phi}_{\circ}(\alpha, \alpha_{c}, S) = \sum_{R \in \Part_{2m}}\sum_{\substack{\Pi, W \in \Part_{2m}\\G(W, \Pi) \text{ is a tree }\\W \wedge \Pi = R}} \
    &\prod_{w \in W}2\fcum_{R\vert_w}(\mu)\\ \times&\prod_{p \in \Pi}2 \#\Maps_{c}\Bigl(\alpha_{m, m}\vert_{p}, \alpha_{m_{c}, m}\vert_{p}, R\vert_{p}\Bigr).
  \end{split}
  \end{equation*}
  We may then replace the sum on $R$ by a sum over the integer partitions of $2m$ rather than partitions of the set $[2m]$.
  Given a partition $\lambda$ of an integer $2q$ and $q_{c} \leq q$, we recall the notation introduced in \eqref{eq:def-special-maps}
  \begin{equation*}
    \Maps_{c}(\lambda, q_{c}) = \Biggl\{ \map \colon
    \begin{aligned}
      &\map \text{ a rooted color-connected non-separable planar map}\\
      &\text{ of vertex profile $\lambda$ with $q_{c}$ colored edges }
    \end{aligned}\Biggr\},
  \end{equation*}
  and abuse notation and write $\fcum_{\lambda}(\mu) = \fcum_{R}(\mu)$ where $R$
  is any partition of $[2m]$ whose blocks have size
  $\lambda_{1}, \ldots, \lambda_{\ell(\lambda)}$, where we remind the reader that $\ell( \lambda)$ designates the number of parts of $\lambda$. Note that $\Maps_c(\lambda, q_c) = 0$ whenever $\lambda$ contains parts of size 1 or $|\lambda |$ is odd.

  We have by the orbit-stabilizer theorem and \eqref{eq:size-conjugacy} (recall that $(2^{m})$ is the partition of $2m$ with $m$ parts of size $2$)
  \begin{equation*}
    \begin{split}
      \sum_{\substack{R \in \Part_{2q}\\R \sim \lambda}}& \# \Maps_{c}(\alpha_{q, q}, \alpha_{q_{c}, q}, R)
      = \sum_{\substack{\sigma \in \Sym_{2q}\\\sigma \sim \lambda}} \delta_{0_{\sigma} \vee 0_{\alpha_{q_{c}, q}}, 1_{2q}} \ \delta_{g(\sigma, \alpha_{q, q}), 0} \ \ind_{\map(\sigma, \alpha_{q, q}) \text{ is non-separable }}\\
      &= \frac{1}{\# \{\tilde{\alpha} \sim (2^{q})\}}\sum_{\substack{\sigma \in \Sym_{2q}\\\sigma \sim \lambda}}\sum_{\substack{\alpha, \alpha_{c} \in \Sym_{2q}\\ \alpha \text{ matching }\\0_{\alpha_{c}} \preceq 0_{\alpha}\\\#_2 \alpha_c = q_c}} \delta_{0_{\sigma} \vee 0_{\alpha_{c}}, 1_{2q}} \ \delta_{g(\sigma, \alpha), 0} \ \ind_{\map(\sigma, \alpha) \text{ is non-separable }}\\
      &= \frac{1}{\# \{\tilde{\alpha} \sim (2^{q})\}}\# \Biggl\{ \map \colon
        \begin{aligned}
          &\map \text{ a labelled color-connected non-separable planar}\\
          &\text{ map of vertex profile $\lambda$ with $q_{c}$ colored edges }
        \end{aligned}\Biggr\}\\
      &= (q-1)!2^{q-1}\# \Biggl\{ \map \colon
        \begin{aligned}
          &\map \text{ a rooted color-connected non-separable planar}\\
          &\text{ map of vertex profile $\lambda$ with $q_{c}$ colored edges }
        \end{aligned}\Biggr\}.
    \end{split}
  \end{equation*}
  Note that in the last line, we go from the set of labelled maps to the set of rooted maps by deleting all but one label, which amounts to multiplying by $(2q-1)!$.
  This gives us
  \begin{equation*}
    \sum_{\substack{R \in \Part_{2q}\\R \sim \lambda}} \# \Maps_{c}(\alpha_{q, q}, \alpha_{q_{c}, q}, R)
    = (q-1)!2^{q-1} \# \Maps_{c}(\lambda, q_{c}).
  \end{equation*}

  We can finally introduce $\phi_{\circ}(\mu, m, m_{c}) \coloneq 2^{-m}\hat{\phi}_{\circ}(\alpha_{m, m}, \alpha_{m_{c}, m}, [2m])$. Since $R = W \wedge \Pi$, we can consider $W$ and $\Pi$ as partitions of $\# R$, rather than $2m$, and $\# R = \ell(\lambda)$. We can introduce a sum over all integer partitions $\lambda$, and group all partitions $R \sim \lambda$. Given $p \in \Pi$, recall that $\lambda_p = (\lambda_i)_{i \in p}$. Since $R \preceq \Pi$, we can factorize by the blocks of $\Pi$ and apply the equality above to $R \vert_{p}, p \in \Pi$. This allows us to write
  \begin{equation*}
    \begin{split}
        \phi_{\circ}(\mu, m, m_{c})= \sum_{\lambda \vdash 2m}\sum_{\substack{\Pi, W \in \Part_{\ell(\lambda)}\\G(W, \Pi) \text{ tree }\\\Pi \wedge W = 0_{\ell(\lambda)}}}\sum_{\substack{\{m_{c,p} \colon p \in \Pi\}\\\sum_{p \in \Pi}m_{c, p} = m_{c}}} \ &\prod_{w \in W}2\fcum_{\lambda_{w}}(\mu)\\
        \times&\prod_{p \in \Pi} \Bigl(\frac{|\lambda_{p}|}{2}-1\Bigr)! \ \# \Maps_{c}(\lambda_{p}, m_{c,p}).
    \end{split}
  \end{equation*}
  To finish the proof of \ref{prop:k-phi}, it suffices to notice that we evaluate $\phi_\circ$ at a value $m = \# \alpha\vert_{\hat{w}}, \hat{w} \in \hat{W}$, and that $\sum_{\hat{w} \in W} \alpha\vert_{\hat{w}} = \frac{k}{2}$. This explains the prefactor of $2^{k/2}$.
  
  We now end the section by giving
  the proofs of Lemmata \ref{lem:partition-kW} and
  \ref{lem:equiv-big-tree} used above.
  \begin{proof}[Proof of Lemma \ref{lem:partition-kW}]
    Let us show that \ref{itm:cond-W} and \ref{itm:cond-R} are
    equivalent. First, notice that if $R \vee [\bm{k}] = R \vee B$,
    the fact that $R \preceq W$ implies
  \begin{equation*}
    [\bm{k}] \vee W = [\bm{k}] \vee R \vee W = B \vee R \vee W = 1_{k}
  \end{equation*}
  since $G(B\vee R, W)$ is a tree. Reciprocally, if $[\bm{k}] \vee W = 1_{k}$, 
 \begin{equation*}
    B = B \wedge \Bigl( [\bm{k}] \vee W \Bigr) = [\bm{k}] \vee \Bigl(B \wedge W\Bigr) \preceq [\bm{k}] \vee R.
  \end{equation*}
  since $B \wedge W \preceq R$ and $[k] \preceq B$. This implies that $B \vee R = [\bm{k}] \vee R$.

  Let us show that \ref{itm:cond-R} is equivalent to
  \ref{itm:cond-Pi}. Assuming \ref{itm:cond-R}, we immediately have
  \begin{equation*}
    \Pi_{\bullet} = \bigl(B \vee R\bigr) \wedge \Pi_{\bullet} = \bigl([\bm{k}] \vee R\bigr) \wedge \Pi_{\bullet} = \bigl([\bm{k}]  \wedge\Pi_{\bullet}\bigr) \vee R = \bigl([\bm{k}] \wedge \alpha\bigr) \vee R,
  \end{equation*}
  where we first used that $\Pi_\bullet \preceq B \vee R$ by Remark \ref{rem:size-Pibullet}, then assumption \ref{itm:cond-R}, then $R \preceq \Pi_\bullet$, and finally $[\bm{k}] = [\bm{k}] \wedge B$, a consequence of $[\bm{k}] \preceq B$.
  Furthermore, we have on the one hand:
  \begin{equation*}
    [\bm{k}] \vee \alpha = [\bm{k}] \vee \bigl( B \wedge \Pi_{\bullet} \bigr) \preceq [\bm{k}] \vee B \preceq B,
  \end{equation*}
  since $[\bm{k}] \preceq B$. On the other hand, we have using \ref{itm:cond-R},
  \begin{equation*}
    [\bm{k}] \vee \alpha = [\bm{k}] \vee \bigl( B \wedge \Pi_{\bullet} \bigr)
    \succeq [\bm{k}] \vee \bigl(B \wedge R\bigr) = B \wedge \bigl([\bm{k}] \vee R \bigr) = B \wedge \bigl( B \vee R \bigr) = B.
  \end{equation*}
  This gives that \ref{itm:cond-R} implies \ref{itm:cond-Pi}.
  Conversely, we observe that $\alpha \vee [k] \preceq B$ since $[k] \preceq B$ and by definition $\alpha \preceq B$. Hence, assuming \ref{itm:cond-Pi} we get
  \begin{equation*}
    R \vee B = R \vee [\bm{k}] \vee \bigl( B \wedge \Pi_{\bullet} \bigr) = \bigl(R\vee [\bm{k}] \vee B\bigr) \wedge \bigl(R \vee [\bm{k}] \vee \Pi_{\bullet}\bigr) = R \vee [\bm{k}],
  \end{equation*}
  where the last equality comes from
  $\Pi_{\bullet} = R \vee \bigl([\bm{k}] \wedge \Pi_{\bullet}\bigr) = \bigl([\bm{k}] \vee R\bigr) \wedge \Pi_{\bullet}\preceq [\bm{k}] \vee R$.
  This gives the second implication.
\end{proof}

\begin{proof}[Proof of Lemma \ref{lem:equiv-big-tree}]
  We first notice that the hypothesis implies
  \begin{equation*}
    B \vee \Pi = B \vee R \quad \text{ and } \quad B \vee W \vee \Pi = B \vee W.
  \end{equation*}
  Indeed, we have $B \vee R \preceq B \vee \Pi \preceq B \vee R$, hence
  $B \vee \Pi = B \vee R$. The second claim follows from the fact that
  $W = W \vee R$ and $B \vee R \vee \Pi = B \vee R$:
  \begin{equation*}
    B \vee W \vee \Pi = B \vee R \vee \Pi \vee W = B \vee R \vee W = B \vee W.
  \end{equation*}

  Let us now consider the two partition-graphs $G(B, \Pi)$ and
  $G(B\vee R, W)$. By Lemma, we have
  \begin{equation*}
    \begin{cases}
      \# B + \# \Pi &\leq \# \Bigl(B \wedge \Pi\Bigr) + \# \Bigl(B \vee \Pi\Bigr)\\
      \# \Bigl(B \vee R\Bigr) + \# W &\leq \# \Bigl((B\vee R) \wedge W\Bigr) + \# \Bigl(B \vee R \vee W\Bigr),
    \end{cases}
  \end{equation*}
  and the two inequalities are equalities if and only if $G(B, \Pi)$ is
  a forest and $G(B \vee R, \Pi)$ is a tree. This implies
  \begin{equation}\label{eq:first-tree-cond}
  \begin{split}
      \# B + \# W + \# \Pi
    &\leq \# W + \# \Bigl(B \wedge \Pi\Bigr) + \# \Bigl(B \vee R\Bigr)\\
    &\leq \# \Bigl( B \vee W \Bigr) + \# R + \# \Bigl(B \wedge \Pi\Bigr).
  \end{split}
  \end{equation}
  In \eqref{eq:first-tree-cond}, we used our remark that
  $B\vee \Pi = B \vee R$, and  that
  $R \preceq (B\vee R) \wedge W$ implies
  $\# ((B\vee R) \wedge W) \leq \# R$.

  There is equality in \eqref{eq:first-tree-cond} if and only if
  $R = (B\vee R) \wedge W$, $G(B, \Pi)$ is a forest and
  $G(B \vee R, \Pi)$ is a tree. Notice that $R = (B\vee R) \wedge W$
  is equivalent to $B \wedge W \preceq R$.

  By proceeding similarly on the graphs $G(B, W \vee \Pi)$ and
  $G(W, \Pi)$, we get
  \begin{equation*}
    \begin{cases}
      \# B + \# \Bigl( W \vee \Pi \Bigr) &\leq \# \Bigl(B \wedge (W \vee \Pi)\Bigr) + \# \Bigl( B \vee W \vee \Pi \Bigr)\\
      \# W + \# \Pi &\leq \# \Bigl(W \wedge \Pi\Bigr) + \# \Bigl( W \vee \Pi\Bigr),
    \end{cases}
  \end{equation*}
  which implies
  \begin{equation}\label{eq:second-tree-cond}
  \begin{split}
     \# B + \# W + \# \Pi
    &\leq \# B + \# \Bigl(W \wedge \Pi\Bigr) + \# \Bigl(W \vee \Pi\Bigr)\\
    &\leq \# \Bigl(B \wedge \Pi\Bigr) + \# \Bigl( B \vee W \Bigr) + \# R. 
  \end{split}
  \end{equation}
  In \eqref{eq:second-tree-cond}, we used our remark that
  $B \vee W = B \vee W \vee \Pi$, that $R \preceq W \wedge \Pi$ so that
  $\# (W \wedge \Pi) \leq \# R$, and
  $B \wedge \Pi \preceq B \wedge (W \vee \Pi)$ so that
  $\# (B \wedge (W \vee \Pi)) \leq \# (B \wedge \Pi)$.

  There is equality in \eqref{eq:second-tree-cond} if and only if
  $R = W \wedge \Pi$, $B \wedge \Pi = B \wedge (W \vee \Pi)$, $G(W, \Pi)$ is a tree, and
  $G(B, W \vee \Pi)$ is a forest.

  We see that if there is equality in one of
  \eqref{eq:first-tree-cond} or \eqref{eq:second-tree-cond}, there is
  immediately equality in the other one. This yields the equivalence
  between the two claims.
\end{proof}

\subsection{Proof of Proposition \ref{prop:extract-white-leaves}: pruning the tree}
\label{sec:proof-pruning}

We showed in Proposition \ref{prop:k-phi} that
\begin{equation*}
  \hat{\kappa}_{l}(\bm{k}) =
  2^{k/2-2}\sum_{\substack{B, \hat{W} \in \Part_{k}\\G(B, \hat{W}) \text{ is a tree }}} \
  \sum_{\substack{\alpha \in \Part_{k}\\\text{matching}}}  \ \delta_{B, \alpha \vee [\bm{k}]} \ \delta_{\alpha, B \wedge \hat{W}} \
  \prod_{\hat{w} \in \hat{W}} \phi_{\circ}(\mu, \#\alpha\vert_{\hat{w}}, \#_{2}\alpha \wedge [\bm{k}]\vert_{\hat{w}}).
\end{equation*}
Observe that in the sum, $\alpha \vee [\bm{k}] = B$ so that $[\bm{k}] \preceq B$, and hence $\# B \leq \# [\bm{k}] = l$.
We remarked in Section \ref{sec:partition-graphs} that there is a bijection
between the set of pairs of partitions $B, \hat{W}$ such that
$G(B, \hat{W})$ is a tree and $\# B \leq l$, and quadruplets
$(\tree, \beta, \omega, \eta)$ where $\tree \in \Trees_{l}$ and
$(\beta, \omega, \eta) \in \LTrees(\tree, [k])$. 
Through this bijection, we replace $B$ by $\beta(\Black(\tree))$, $\hat{W}$ by $\omega (\White(\tree)$, and the edge labels $\eta(\Edge(\tree))$ are by definition equal to $\beta(\Black(\tree)) \wedge \omega (\White(\tree))$.
This allows us to rewrite the cumulant as
\begin{equation*}
  \hat{\kappa}_{l}(\bm{k}) = 2^{k/2 - 2}
  \sum_{\substack{\tree \in \Trees_{l}\\(\beta, \omega, \eta) \in \LTrees(\tree, [k])\\\eta(\Edge(\tree)) \text{ matching }\\\beta(\Black(\tree)) = \eta(\Edge(\tree)) \vee [\bm{k}]}} \
  \prod_{w \in \White(\tree)} \phi_{\circ}\Bigl(\mu, \# \Edge(\tree, w), \ \#_{2}\eta(\Edge(\tree, w)) \wedge [\bm{k}]\vert_{\omega(w)}\Bigr).
\end{equation*}

At this point, we may distinguish the white leaves of $\tree$. Indeed,
if $w$ is a white leaf of $\tree$, then  $\# \Edge(\tree, w) = 1$. Recalling the definition of $\phi_\circ$ from equation \eqref{eq:def-phi-circ-bullet}, and noticing that $\Maps_c(\lambda,q) = 0$ whenever $\lambda$ has a part of size one, we get 
\begin{equation*}
  \phi_{\circ}\Bigl(\mu, \# \Edge(\tree, w), \ \#_{2}\eta(\Edge(\tree, w)) \wedge [\bm{k}]\vert_{\omega(w)}\Bigr)
  = 2\fcum_{(2^{1})}(\mu) = 2\Bigl(\mu(x^{2}) - \mu(x)^{2}\Bigr).
\end{equation*}
We introduce for convenience $\sigma_{\mu}^{2} = \mu(x^{2}) - \mu(x)^{2}$. A
tree $\tree$ corresponds bijectively to a tree without white leaves
$\tree^{*}$ and a number $l_{b}$ of white leaves to be attached to
each black vertex $b \in \Black(\tree^{*})$. The edges of these added
leaves get labelled by an unordered couple by the partition-mapping
$\eta$. 
Let us introduce
\begin{equation*}
    S = \bigcup_{\substack{w \text{ white leaf}\\ \Edge(\tree, w) = \{e\}}} \eta(e) \subset [k].
\end{equation*}
The partition $\alpha^{(\mathfrak{l})} \coloneq \eta(\Edge(\tree))\vert_S$ encodes the couples on the leaf edges. If we fix the sizes of the blocks of $[\bm{k}]\vert_S$ to be given by $\bm{k}^{(\mathfrak{l})}$, there are $\prod_{j = 1}^{l}\binom{k_{j}}{k_{j}^{(\mathfrak{l})}}$ ways to choose the set $S$.

Finally, 
we introduce $\hat{B} = \alpha^{(\mathfrak{l})} \vee [\bm{k}]\vert_S$ and define
$\check{B} \in \Part([\bm{k}]\vert_S)$, the partition such that
$\hat{B} = \check{B}^{\downarrow}$. We then set $\tilde{B} \in \Part_l$ to be the partition such that $i_1$ and $i_2$ are in a same block if $[\bm{k}]_{i_1} \cap S$ and $[\bm{k}]_{i_2} \cap S$ are in a same block in $\check{B}$. If $k^{(\mathfrak{l})}_j = 0$ we let $\{j\}$ be a singleton of $\tilde{B}$. 

Following the discussion around \eqref{eq:matching-connected}, we get a factor
\begin{equation*}
  \# \Bigl\{\alpha^{(\mathfrak{l})} \in \Part_{|\bm{k^{(\mathfrak{l})}}|} \colon \alpha^{(\mathfrak{l})} \text{ is a matching }, \alpha^{(\mathfrak{l})} \vee [\bm{k^{(\mathfrak{l})}}] = \hat{B}\Bigr\} = \prod_{b \in \tilde{B}}\kappa_{\# b}\Bigl(\bigotimes_{j \in b}g^{k_{j}^{(\mathfrak{l})}}\Bigr),
\end{equation*}
where $\kappa$ is the joint cumulant of the power of Gaussian standard
variable $g$. Notice that the condition
$\beta(\Black(\tree)) = \eta(\Edge(\tree)) \vee [\bm{k}]$ can then be rewritten in terms of the pruned tree as $\beta(\Black(\tree^{*})) = \eta(\Edge(\tree^{*})) \vee \tilde{B}^{\downarrow}$. Putting everything together, we get the
following formula in terms of pruned trees
\begin{equation*}
  \begin{split}
    \hat{\kappa}_{l}(\bm{k}) &= 
    \sum_{\bm{k^{(\mathfrak{i})}} + \bm{k^{(\mathfrak{l})}} = \bm{k}}2^{k^{(\mathfrak{i})}/2 - 2}\Bigl(\prod_{j = 1}^{l}\binom{k_{j}}{k_{j}^{(\mathfrak{l})}}\Bigr)\sum_{\tilde{B} \in \Part_{l}}\prod_{b \in \tilde{B}}\kappa_{\# b}\Bigl(\bigotimes_{j \in b}(2\sigma_{\mu}g)^{k_{j}^{(\mathfrak{l})}}\Bigr)\\
    &\times\sum_{\substack{\tree^{*} \in \Trees^{*}_{l}\\(\beta, \omega, \eta) \in \LTrees(\tree^*, [|\bm{k^{(\mathfrak{i})}}|])\\\eta(\Edge(\tree^{*})) \text{ matching }\\\beta(\Black(\tree^{*}))=\eta(\Edge(\tree^{*})) \vee \tilde{B}^{\downarrow}}} \ 
    \prod_{w \in \White(\tree^{*})} \phi_{\circ}\Bigl(\mu, \# \Edge(\tree^{*}, w), \ \#_{2}\eta(\Edge(\tree^{*}, w)) \wedge [\bm{k^{(\mathfrak{i})}}]\vert_{\omega(w)}\Bigr).
  \end{split}
\end{equation*}
In the expression above, we use the convention that if $|\bm{k^{(\mathfrak{i})}}| = 0$ then the sum on $\tree^*$ is equal to one. The preceding discussion would require that if $k^{(\mathfrak{l})}_p = 0$ for some $1 \leq p \leq l$, then any term with $\{p\} \notin \tilde{B}$ is omitted. In fact, a term with $k^{(\mathfrak{l})}_j = 0$ and $\{j\} \notin \tilde{B}$ would be weighted by a cumulant of the form $\kappa_q(1, g^{m_2}, \ldots, g^{m_{q}})$ which is zero as soon as $q > 1$. We can thus omit this condition on the blocks of $\tilde{B}$.
Note that the exponent $i$ in $\bm{k}^{(\mathfrak{i})}$ stands for \emph{internal} vertices. 

Let us simplify the cumbersome term
$\eta(\Edge(\tree, w)) \wedge [\bm{k^{(\mathfrak{i})}}]$ appearing above. The
edges of $\tree^{*}$ are naturally marked using $\eta$: an edge $e$ is \emph{colored}
if $\eta(e)$ is contained in a block of $[\bm{k^{(\mathfrak{i})}}]$, and \emph{frustrated}
otherwise. Denote by $\Trees_{c, l}^{*}$ the set of bipartite trees
without white leaves and such that its edges are either frustrated or
colored. Denote by $\Edge_{c}(\tree^{*}, v)$ and
$\Edge_{f}(\tree^{*}, v)$ the set of colored or frustrated edges
incident to a vertex $v$. 

We are going to replace $\beta \in \PartMap(\Black(\tree), [|\bm{k^{(\mathfrak{i})}}|])$ by $\tilde{\beta} \in \PartMap(\Black(\tree), [l])$ by doing as before: we can naturally associate $\beta$ to a partition-mapping $\check{\beta}\in \PartMap(\Black(\tree), [\bm{k^{(\mathfrak{i})}}])$, and upgrade it to an element $\tilde{\beta} \in \PartMap(\Black(\tree), [l])$ by adding the constraint that if $k_j^{(\mathfrak{i})} = 0$ then $\{j\}$ is a singleton of $\tilde{\beta}(\Black(\tree^*))$.

After rewriting $\tilde{B}$ as $B$ and $\tilde{\beta}$ as $\beta$, we can write
\begin{equation*}
  \begin{split}
    \hat{\kappa}_{l}(\bm{k}) =
    \sum_{\bm{k^{(\mathfrak{i})}} + \bm{k^{(\mathfrak{l})}} = \bm{k}}2^{k^{(\mathfrak{i})}/2 - 2}&\Bigl(\prod_{j = 1}^{l}\binom{k_{j}}{k_{j}^{(\mathfrak{l})}}\Bigr)\sum_{B \in \Part_{l}}\prod_{b \in B}\kappa_{\# b}\Bigl(\bigotimes_{j \in b}(2\sigma_{\mu}g)^{k_{j}^{(\mathfrak{l})}}\Bigr)\\
    \times\sum_{\substack{\tree^{*} \in \Trees^{*}_{c, l}\\ \#\Edge(\tree^*) = k^{(\mathfrak{i})}/2\\\beta\in \PartMap(\Black(\tree^*)), [l])\\B \preceq \beta(\Black(\tree^*))}}' \ &\prod_{b \in \Black(\tree^{*})}\hat{\phi}_{\bullet}(\tree^{*}, b, \beta(b), B\vert_{\beta(b)}, \bm{k^{(\mathfrak{i})}}) \\
    \times&\prod_{w \in \White(\tree^{*})} \phi_{\circ}\Bigl(\mu, \# \Edge(\tree^{*}, w), \#\Edge_{c}(\tree^{*}, w))\Bigr),
  \end{split}
\end{equation*}
where $\sum'$ means that if $k^{(\mathfrak{i})}_j = 0$ then $j$ is a singleton of $\beta(\Black(\tree^*))$, and $\hat{\phi}_{\bullet}(\tree^{*}, b, S, B, \bm{k^{(\mathfrak{i})}})$ is a factor counting the number of possible $\eta$'s given by
\begin{equation*}
  \hat{\phi}_{\bullet}(\tree^{*}, b,  S, B, \bm{k^{(\mathfrak{i})}}) = \# \left\{ \eta \in \PartMap(\Edge(b, \tree^{*}), \cup [\bm{k}]_S) \colon \quad
  \begin{aligned}
    &\eta(\Edge_{c}(b, \tree^{*})) \preceq [\bm{k^{(\mathfrak{i})}}]_{S},\\
    &\eta(\Edge_{f}(b, \tree)) \wedge [\bm{k^{(\mathfrak{i})}}]_{S} = 0,\\
    &\eta(\Edge(b, \tree^{*})) \text{ matching },\\
    & \eta(\Edge_{f}(b, \tree^{*})) \vee B\vert_S^{\downarrow} = 1
  \end{aligned} \ \right\}
\end{equation*}
and we use the notation $[\bm{k^{(\mathfrak{i})}}]_{S} = \Bigl\{ [\bm{k^{(\mathfrak{i})}}]_{p} \colon p \in S\Bigr\}$ where $[\bm{k^{(\mathfrak{i})}}]_{p}$ is the $p$-th block of $[\bm{k^{(\mathfrak{i})}}]$, and $\cup [\bm{k^{(\mathfrak{i})}}]_S = \bigcup_{p \in S}[\bm{k^{(\mathfrak{i})}}]_p$. In this sense, $B\vert_S$ can be seen as a partition in $\Part([\bm{k^{(\mathfrak{i})}}]_S)$.
Notice that we could remove the sum on $\omega$ as $\omega$ is determined by
$\eta$ and $\tree$. The sum on $\eta$ is then part of the definition of
$\hat{\phi}_{\bullet}$.

To finish the proof, we show that $\hat{\phi}_{\bullet}$ can be expressed more simply. First, notice that the labels in $\bm{k^{(\mathfrak{i})}}$ must be
shared between the matchings corresponding to colored or frustrated
edges. We thus introduce a sum on $\bm{k^{(\mathfrak{i}f)}}$ corresponding to the
number of labels for frustrated edges. Note that there are then
$\prod_{j=1}^{l}\binom{k^{(\mathfrak{i})}_{j}}{k^{(\mathfrak{i}f)}_{j}}$ choice of such
number of labels. Using the notation $\varpi$ introduced in \eqref{eq:def-sp-matching}, we get
\begin{equation*}
  \begin{split}
    \hat{\phi}_{\bullet}(\tree^{*},b, S, B, \bm{k^{(\mathfrak{i})}})
    = &\sum_{\substack{\bm{k^{(\mathfrak{i}f)}} + \bm{k^{(\mathfrak{i}c)}} = \bm{k^{(\mathfrak{i})}\vert_{S}}\\ \sum_{j \in S}k^{(\mathfrak{i}f)}_{j} = 2 \#\Edge_{f}(\tree^{*}, b)}}\prod_{j\in S}\binom{k^{(\mathfrak{i})}_{j}}{k^{(\mathfrak{i}f)}_{j}}(\# \Edge_{f}(\tree^{*}, b))!(\#\Edge_{c}(\tree^{*}, b))!\\
    &\times\# \left\{\alpha_{c} \in \Part_{k^{(\mathfrak{i}c)}} \colon \begin{aligned}
        &\alpha_{c} \text{ matching },\\
        &\alpha_{c} \preceq [\bm{k^{(\mathfrak{i}c)}}]_{S}
\end{aligned}\right\} \ \varpi([\bm{k^{(\mathfrak{i}f)}}]_{S},B\vert_S^\downarrow).
  \end{split}
\end{equation*}
In the above expression, $B\vert_S$ is seen as a partition in $\Part([\bm{k^{(\mathfrak{i}f)}}]_{S})$.

If we introduce
\begin{equation*}
  \begin{split}
    \phi_{\bullet}(B, \bm{k^{(\mathfrak{i})}}, m_{c}, m_{f})
    \coloneq 2^{m_{c}+m_{f}}\frac{m_{c}!m_{f}!}{\prod_{j}k^{(\mathfrak{i})}_{j}!}&\sum_{\substack{\bm{k^{(\mathfrak{i}f)}} + \bm{k^{(\mathfrak{i}c)}} = \bm{k^{(\mathfrak{i})}}\\ k^{(\mathfrak{i}f)} = 2m_{f}}}\prod_{j=1}^{l}\binom{k^{(\mathfrak{i})}_{j}}{k^{(\mathfrak{i}f)}_{j}}(k^{(\mathfrak{i}c)}_{j} - 1)!!\\
    &\times\varpi([\bm{k^{(\mathfrak{i}f)}}], B^{\downarrow}),
  \end{split}
\end{equation*}
then we get
\begin{equation*}
\begin{split}
    \hat{\phi}_{\bullet}(\tree^{*},b, S, B, \bm{k^{(\mathfrak{i})}}) = \prod_{j\in S}k^{(\mathfrak{i})}_{j}!  \ &2^{-\# \Edge_{c}(\tree^{*}, b)-\#\Edge_{f}(\tree^{*}, b)}\\
    &\times\phi_{\bullet}(B\vert_{S}, (\bm{k^{(\mathfrak{i})}})_{S}, \# \Edge_{c}(\tree^{*}, b), \#\Edge_{f}(\tree^{*}, b)).
\end{split}
\end{equation*}
This finally yields
\begin{equation*}
  \begin{split}
    \hat{\kappa}_{l}(\bm{k}) = \frac{1}{4}&
    \sum_{\bm{k^{(\mathfrak{i})}} + \bm{k^{(\mathfrak{l})}} = \bm{k}}\Bigl(\prod_{j = 1}^{l}\frac{k_{j}!}{k_{j}^{(\mathfrak{l})}!}\Bigr)\sum_{B \in \Part_{l}}\prod_{b \in B}\kappa_{\# b}\Bigl(\bigotimes_{j \in b}(2\sigma_{\mu}g)^{k_{j}^{(\mathfrak{l})}}\Bigr)\\
    \times \sum_{\substack{\tree^{*} \in \Trees^{*}_{c, l}\\\beta\in \PartMap(\tree^{*}, [l])\\B \preceq \beta(\Black(\tree^*))}}'&\prod_{b\in\Black(\tree^{*})}\phi_{\bullet}\Bigl(B\vert_{\beta(b)}, (\bm{k^{(\mathfrak{i})}})_{\beta(b)}, \# \Edge_{c}(\tree^{*}, b), \#\Edge_{f}(\tree^{*}, b)\Bigr)\\
    \times&\prod_{w \in \White(\tree^{*})} \phi_{\circ}\Bigl(\mu, \# \Edge(\tree^{*}, w), \#\Edge_{c}(\tree^{*}, w))\Bigr),
  \end{split}
\end{equation*}
as wanted.

\bibliography{pert_gau}

\end{document}